\documentclass[12pt,a4paper]{amsart}
\usepackage[T1]{fontenc}
\usepackage[utf8]{inputenc}
\usepackage{lmodern}
\usepackage{amsmath,amssymb,amsthm,mathtools}
\usepackage[margin=28mm]{geometry}
\usepackage{microtype}
\usepackage[hypertexnames=false]{hyperref}
\hypersetup{hidelinks,pdftitle={Peak functions on finite type domains},pdfauthor={Armen Edigarian}}

\newcommand{\C}{\mathbb C}
\newcommand{\D}{\mathbb D}
\newcommand{\R}{\mathbb R}
\newcommand{\N}{\mathbb N}
\newcommand{\Ocal}{\mathcal O}
\newcommand{\Lcal}{\mathcal L}
\newcommand{\Ree}{\operatorname{Re}}
\newcommand{\Imm}{\operatorname{Im}}
\newcommand{\eps}{\varepsilon}
\newcommand{\Ecal}{\mathcal E}

\newcommand{\cl}{\overline}
\DeclareMathOperator{\ord}{ord}
\newtheorem{theorem}{Theorem}[section]
\newtheorem{proposition}[theorem]{Proposition}
\newtheorem{lemma}[theorem]{Lemma}
\newtheorem{corollary}[theorem]{Corollary}
\theoremstyle{definition}
\newtheorem{definition}[theorem]{Definition}

\theoremstyle{remark}

\numberwithin{equation}{section}
\allowdisplaybreaks[1]
\title{Peak functions on finite type domains}
\author{Armen Edigarian}
\address{Institute of Mathematics, Jagiellonian University,\newline
  ul. Prof. Stanis\l awa \L ojasiewicza 6, 30-348 Krak\'ow, Poland}
\email{armen.edigarian@uj.edu.pl}

\urladdr{\href{https://orcid.org/0000-0003-1789-1287}{0000-0003-1789-1287}}
\subjclass[2020]{Primary 32T40; Secondary 32T25, 32T27, 32F45, 32H35}
\keywords{Peak functions, H\"older continuity, pseudoconvex domains, finite D'Angelo type, Carath\'eodory distance, real-algebraic boundary, proper holomorphic mappings}
\date{}

\begin{document}
\begin{abstract}
We show that every boundary point of finite D'Angelo type of a bounded
smooth pseudoconvex domain in $\C^3$ admits a holomorphic peak function
of class $C^{0,\alpha}$ on the closure, for some $\alpha>0$. The proof uses
finite holomorphic correspondences, the sector method of Bedford and
Forn{\ae}ss, and quantitative holomorphic extension across the punctured
boundary. For every $n\ge4$ we
construct a bounded pseudoconvex domain in $\C^n$ defined by a real
plurisubharmonic polynomial of degree $22$, with nonsingular real-algebraic
boundary of finite type, incomplete Carath\'eodory distance and complete
Kobayashi distance. No continuous local holomorphic peak exists at
certain boundary points. Thus Noell's question about H\"older peak
functions at finite-type points has an affirmative answer precisely
in dimensions at most three. These examples admit no proper holomorphic
map into any bounded convex domain, in any finite dimension. This gives a
negative answer to the question of proper holomorphic maps from
bounded pseudoconvex domains with real-analytic boundary into balls posed by
Forstneri\v{c} in 1993. Carath\'eodory completeness of smooth bounded
pseudoconvex domains of finite type has the same critical dimension
as the peak-function problem. The examples
are $B$-regular and Bergman complete; their squeezing function tends
to zero along the inward normals at the nonpeak points. The normal
limits of all bounded holomorphic functions give characters in the
Gleason part of the bounded holomorphic function algebra containing
the interior evaluations.
\end{abstract}
\maketitle
\setcounter{tocdepth}{1}
\tableofcontents

\section{Introduction}
\label{sec:introduction}

In 1978, Bedford and Forn{\ae}ss \cite{BF78} proved that every boundary
point of a bounded pseudoconvex domain in $\C^2$ with smooth real-analytic
boundary is a peak point. Their construction gives H\"older continuous
peak functions more generally at smooth boundary points of finite type.
Noell \cite[Introduction]{Noell08} asked whether such peaking holds in
higher dimensions. We show that the answer is yes in $\C^3$ and no
in $\C^n$, $n\ge4$, where even continuous local peaking can fail.

Let $\Omega$ be a bounded domain in $\C^n$. Set
\[
 A(\Omega)=\Ocal(\Omega)\cap C(\overline\Omega),\qquad
 A^\alpha(\Omega)=\Ocal(\Omega)\cap C^{0,\alpha}(\overline\Omega)
 \quad(0<\alpha<1).
\]
Here $C^{0,\alpha}(\overline\Omega)$ denotes H\"older continuity on
all of $\overline\Omega$: there is a constant $C$ such that
$|f(x)-f(x')|\le C\|x-x'\|^\alpha$ for every $x,x'\in\overline\Omega$.
A point $p\in\partial\Omega$ is a \emph{peak point} for $A(\Omega)$ if
there is a function $f\in A(\Omega)$ with
\[
 f(p)=1,\qquad |f(z)|<1\quad(z\in\overline\Omega\setminus\{p\}).
\]
We call $f$ a peak function at $p$; if $f\in A^\alpha(\Omega)$,
we call $p$ a peak point for $A^\alpha(\Omega)$. Equivalently, one
can seek a function $h$ in the same class with $h(p)=0$ and positive
real part elsewhere on $\overline\Omega$; see \cite[Section~1]{Noell08}.
A local peak
function has the analogous properties on the intersection of the
closed domain with a neighborhood of $p$. A holomorphic support
function defined on a full neighborhood of $p$ is a stronger
requirement. In our positive result the local support is H\"older
continuous on the local closed domain and extends holomorphically
through the nearby boundary away from $p$; it need not extend through
$p$ itself.

We use finite type in the sense of D'Angelo \cite{DA82}. If $r$ is a
smooth defining function near $p$, set
\[
 \Delta_1(\partial\Omega,p)
 =\sup_{\gamma}\frac{\ord_0(r\circ\gamma)}{\ord_0(\gamma-p)},
\]
where $\gamma:(\C,0)\to(\C^n,p)$ ranges over nonconstant holomorphic
curve germs. The order of a smooth germ is the order of its first
nonzero Taylor term, with value $+\infty$ for a flat germ; the order
of a holomorphic vector is the minimum of the orders of its components.
The point $p$ is of finite type if $\Delta_1(\partial\Omega,p)<\infty$.
A hypersurface is of finite type if all its points are of finite type.
Here and throughout the paper, smooth means $C^\infty$.

Our first result is local in its hypothesis.

\begin{theorem}\label{thm:peak-C3}
Let $\Omega\Subset\C^3$ be a pseudoconvex domain with $C^\infty$
boundary, and let $p\in\partial\Omega$ be of finite D'Angelo type.
There exist $\alpha\in(0,1)$ and a function $f\in A^\alpha(\Omega)$
such that
\[
 f(p)=1,\qquad |f(x)|<1\quad(x\in\overline\Omega\setminus\{p\}).
\]
\end{theorem}

In particular, no assumption on the type at the other boundary points
is necessary. The exponent $\alpha$ may depend on the domain and the
point; we do not claim an optimal exponent or a bound depending only
on the type. The theorem includes bounded pseudoconvex domains in
$\C^3$ with smooth real-analytic boundary. Indeed, the theorem of
Diederich and Forn{\ae}ss \cite{DF78}, published in the May 1978 issue of
the \emph{Annals of Mathematics} alongside \cite{BF78}, excludes positive-dimensional
complex varieties in such a compact boundary. D'Angelo's real-analytic
finite-type criterion \cite{DA82} then applies.

In higher dimensions a different picture emerges. Recall the
Carath\'eodory distance
\[
 c_\Omega(z,\zeta)=\sup\{\rho_{\D}(f(z),f(\zeta)):
 f\in\Ocal(\Omega,\D)\},
\]
where $\rho_{\D}$ is the Poincar\'e distance on the unit disc. We use its
normalization with length element $|dw|/(1-|w|^2)$.
For the invariant distances and their infinitesimal forms, see
\cite{JP13}.

\begin{samepage}
\begin{theorem}\label{thm:counterexample}
For every $n\geq4$ there exists a real plurisubharmonic polynomial
$r$ of degree $22$ on $\C^n$ such that $\Omega=\{r<0\}$ is a bounded
pseudoconvex domain with nonsingular real-algebraic boundary of finite
D'Angelo type. The Carath\'eodory distance of $\Omega$ is incomplete, whereas its
Kobayashi distance is complete. There is no proper holomorphic map
from $\Omega$ into any bounded convex domain in any finite dimension.
\end{theorem}
\end{samepage}

If every boundary point of a bounded domain admits a peak function,
then the domain is Carath\'eodory finitely compact. Indeed, if
$a\in\Omega$ and $z_j\to p\in\partial\Omega$, a peak function $f$ at $p$
gives
\[
 c_\Omega(a,z_j)\ge\rho_{\D}(f(a),f(z_j))\longrightarrow+\infty.
\]
Every closed Carath\'eodory ball is therefore compact in $\Omega$.
In particular, the Carath\'eodory distance is complete. Thus
Theorem~\ref{thm:counterexample} entails a failure of holomorphic
peaking. More precisely, the examples in Section~\ref{ce:sec:domains}
have a sphere of real dimension $2n-7$ on the boundary on which even
local peaking fails. The type is $22$ on this sphere; all other boundary
points are strictly pseudoconvex. The polynomial in the three base
variables is independent of $n$.

\begin{corollary}\label{cor:dimension}
Let $n\geq1$. The following property holds if and only if $n\leq3$:
every bounded pseudoconvex domain in $\C^n$ with smooth boundary of
finite D'Angelo type has, at each boundary point $p$, a peak function
in $A^{\alpha_p}(\Omega)$ for some $\alpha_p>0$. The same dimension
criterion holds for the weaker property of peaking in $A(\Omega)$.
\end{corollary}
\begin{proof}
In dimension one a sufficiently small exterior tangent disc meeting
$\overline\Omega$ only at the given point $p$ has center $a$; then
$(p-a)/(z-a)$ is a peak function holomorphic on a neighborhood of
$\overline\Omega$. In dimension two use Bedford and Forn{\ae}ss
\cite{BF78} (see also \cite[Theorem~4.1]{Noell08}), and in dimension
three Theorem~\ref{thm:peak-C3}.
For $n\ge4$ use Theorem~\ref{thm:counterexample} and the preceding
Carath\'eodory argument.
\end{proof}

The same characterization holds for smooth real-analytic boundaries,
and even for smooth real-algebraic boundaries. The implications for the
Carath\'eodory distance give a second dimension-dependent statement.

\begin{corollary}\label{cor:car-dimension}
Let $n\ge1$. For each of the following classes of bounded pseudoconvex
domains in $\C^n$,
\begin{enumerate}
\item smooth boundary of finite D'Angelo type;
\item smooth real-analytic boundary;
\item nonsingular real-algebraic boundary,
\end{enumerate}
every member is Carath\'eodory complete if and only if $n\le3$.
The same assertion holds with completeness replaced by Carath\'eodory
finite compactness.
\end{corollary}
\begin{proof}
For $n\le3$, Corollary~\ref{cor:dimension} and the preceding peak-function
argument give finite compactness, hence completeness. For $n\ge4$,
Theorem~\ref{thm:counterexample} supplies a counterexample belonging to
all three classes.
\end{proof}

There is an analogous dimension-dependent conclusion for continuous
local weak peak functions (where equality in modulus is allowed at
other boundary points) and for singletons that are local zero sets
of continuous holomorphic functions. The negative statements are
proved in Subsection~\ref{ce:sec:algebras}.

The assertion about proper maps follows from a general fact: a bounded
domain admitting a proper holomorphic map into a Carath\'eodory complete
domain (with the distance inducing its usual topology) is itself
Carath\'eodory complete. If the target is Carath\'eodory
finitely compact, so is the source. These implications use neither
pseudoconvexity nor regularity of the source boundary. In fact,
Theorem~\ref{thm:counterexample} rules out proper maps into any
$\C$-convex domain containing no complex affine line, whether bounded
or not; see Subsection~\ref{ce:sec:proper}. The obstruction is stronger
than the nonexistence of a biholomorphic convex realization or of a
proper holomorphic embedding: it does not require the map to be
injective, immersive, or continuous up to the boundary.

\smallskip
\noindent\textbf{History.}
The distinction between smooth and continuous peak functions is
fundamental. At a strictly pseudoconvex point the quadratic part of a
defining function yields a local holomorphic support; a solution of
the $\bar\partial$-equation gives a global peak on a smoothly bounded
pseudoconvex domain (see \cite{HS77,Noell08}). In contrast, the example
of Kohn and Nirenberg \cite{KN73} in 1973 showed that a holomorphic
support defined in a full neighborhood of a finite-type point need
not exist. In 1977, Forn{\ae}ss \cite{F77} exhibited an obstruction to
$C^1$ peak functions. Neither obstruction rules out peaking by a
continuous function. Bedford and Forn{\ae}ss \cite{BF78} in fact
obtained H\"older continuous peak functions at finite-type points in
$\C^2$; cf. \cite[Section~4]{Noell08}.

Two other methods grew out of this problem. Forn{\ae}ss and Sibony
\cite{FS89} in 1989 used weighted $L^2$ estimates and arguments from
uniform algebra theory to obtain another proof in dimension two.
They also constructed families of plurisubharmonic peak functions
with quantitative estimates in dimension two and for convex finite-type
domains in higher dimensions. Forn{\ae}ss and McNeal \cite{FM94} in
1994 obtained holomorphic peak functions using the Bergman kernel and
the $\bar\partial$-Neumann operator. Their method works also for decoupled
finite-type domains in arbitrary dimension. Cho \cite{Cho95}
combined estimates for the Bergman kernel with bumping to treat
locally convex domains of finite type. See \cite[Sections~5--6]{Noell08}
for a comparison of these approaches.

There is a complementary geometric approach. One deforms the boundary
outwards, preserving pseudoconvexity, and constructs the peak on the
larger domain. The work of Diederich and Forn{\ae}ss \cite{DF77Stein}
on Stein neighborhoods provided methods for such deformations.
Catlin's multitype \cite{Cat84} organizes the leading terms by weights.
Noell \cite{Noell93} extended the homogeneous method to polynomials
whose restrictions to all complex lines through the origin are
nonharmonic. The theory of Diederich--Herbort \cite{DH94} and Yu
\cite{Yu94} treats semiregular, or $h$-extendible, boundary points.
The argument of Bedford and Forn{\ae}ss \cite{BF78} also applies at
finite-type points at which the Levi form has precisely one zero
eigenvalue on the complex tangent space (see \cite[Section~6]{Noell08}).
Together with the strictly pseudoconvex case, this gives peaking at
finite-type points of Levi corank at most one. In arbitrary dimension,
strong holomorphic support functions are also available for convex
and lineally convex finite-type domains by Diederich and Forn{\ae}ss
\cite{DF99,DF03}. Bharali and Stens\o nes \cite{BS09} and Bharali
\cite{Bharali12} developed bumping constructions in dimension three
for classes beyond the semiregular case.

The problem of continuous peaking at finite-type points has several
explicit formulations in the literature. In 1978 Siu
\cite[Question~7.7, p.~505]{Siu78} asked whether there is always a
continuous local weak peak function at a weakly pseudoconvex boundary
point. Here a weak peak is a nonconstant holomorphic function, continuous
up to the point, whose modulus attains its maximum there, without a
strict inequality at the other boundary points. Problem~5.4.1 of the
1995 problem list of Buzzard, Forn{\ae}ss, Gavosto and Krantz
\cite[p.~10]{BFGK95} asks whether all boundary points of bounded
pseudoconvex domains of finite type are peak points for $A(\Omega)$.
Corollary~\ref{cor:dimension} answers this question in the smooth
category, in every dimension. The examples also answer Siu's question
negatively even at finite-type points (see Subsection~\ref{ce:sec:algebras});
restricted to finite D'Angelo type, the answer is affirmative in dimensions
at most three. We do not address the classification of arbitrary peak
sets asked for in Problem~5.4.2 of \cite{BFGK95}.

Noell \cite[Introduction]{Noell08} formulates the stronger question
whether a finite-type point of a smooth bounded pseudoconvex domain
is a peak point for $A^\alpha(\Omega)$ for some $\alpha>0$. He also
records the weaker question for $A(\Omega)$ in dimensions greater
than two. Theorem~\ref{thm:peak-C3} answers the stronger question in
dimension three, and Theorem~\ref{thm:counterexample} gives a negative
answer even to the weaker question in dimensions at least four.
Together with the dimension-two result of Bedford and Forn{\ae}ss,
this resolves the dimension-dependent question in its H\"older
formulation. The regularity assertion concerns differences of values
at arbitrary pairs of points of the closed domain, not merely the
rate of convergence to the value at the peak point. It follows from
quantitative extension of the finite trace and Cauchy estimates.
As recently as 2023, Forn{\ae}ss \cite[Remark~11.3]{F23}
distinguished the peak-function problem from the problem of obtaining
sup-norm estimates for $\bar\partial$, despite the work in $\C^3$ of
Grundmeier, Simon and Stens\o nes \cite{GSS22}. The present paper does
not resolve the general regularity problem or construct integral kernels.

The absence of analytic discs in the boundary is not, on its own,
sufficient for holomorphic peaking. Yu \cite{Yu97} constructed a
smooth bounded pseudoconvex $B$-regular domain in $\C^3$ with a point
admitting no local holomorphic peak function. Our counterexamples
strengthen this phenomenon to the finite-type and real-algebraic
setting. Unlike the obstruction in Yu's example, the one here occurs
at points of finite D'Angelo type; the distinction between
plurisubharmonic and holomorphic peaking persists even when every
boundary point admits a plurisubharmonic polynomial peak function.
We give these polynomials explicitly in Subsection~\ref{ce:sec:pluri}.

A related question concerns the existence of a function in $A(\Omega)$
with zero set precisely a prescribed boundary singleton. Verdera
\cite{Verdera84} proved that a zero set contained in the boundary of a
smooth bounded pseudoconvex domain is a peak set. For the local
version at a singleton see \cite[Section~7, following Theorem~7.2]{Noell08}.
Consequently our results give the same dimension threshold for the
existence of such local zero sets at every finite-type point.
The failure in higher dimensions is stronger than the failure of smooth
support functions in the examples of Kohn--Nirenberg and Forn{\ae}ss.

\smallskip
\noindent\textbf{Invariant distances and bounded holomorphic functions.}
In 1991 Jarnicki and Pflug \cite[Problem~2.3, p.~182]{JP91} asked
for a smooth bounded pseudoconvex domain that is not Carath\'eodory
finitely compact, or even not Kobayashi complete. The questions of
Carath\'eodory completeness and the comparability of the Carath\'eodory
and Kobayashi metrics appear as Problems~7.3.1 and~7.3.2 in the 1995
problem list \cite[p.~13]{BFGK95}. The finite compactness question
was also recorded in \cite[Remark~3.6(e)]{JP22}. In the general smooth
category a negative answer to completeness follows from any bounded
smooth pseudoconvex counterexample to Kobayashi completeness, since
$c_\Omega\le k_\Omega$ and both distances induce the usual topology on
a bounded domain (see \cite{Ed}). Our Theorem~\ref{thm:counterexample}
provides a negative answer with a stronger boundary hypothesis and
with Kobayashi completeness retained. Corollary~\ref{cor:car-dimension}
identifies exactly the dimensions in which completeness and finite
compactness hold throughout the finite-type, real-analytic and
real-algebraic classes.

For the explicit examples we also obtain a quantitative failure of
comparability of the two infinitesimal metrics in the inward normal
direction. Forn{\ae}ss and Rong \cite[Theorem~1 and Remark~1]{FR18}
had already shown that the squeezing function need not be uniformly
bounded below near a smooth finite-type point, even in dimension three.
Our examples yield a bound tending to zero along the whole inward
normal at each point of the sphere $\Gamma_n$, by comparing the
Carath\'eodory--Reiffen and Kobayashi--Royden metrics. In addition,
they are hyperconvex, $B$-regular, Bergman exhaustive and Bergman
complete, but incomplete even for the inner Carath\'eodory distance.
Finally, the normal limits of bounded holomorphic functions produce
characters over $\Gamma_n$ which belong to the same Gleason part of
$H^\infty(\Omega_n)$ as the interior point evaluations. The proofs
are given at the end of Section~\ref{ce:sec:domains}.

\smallskip
\noindent\textbf{Proper holomorphic mappings into convex domains.}
The embedding problem provides another perspective on the negative
result. Forn{\ae}ss \cite{F76} proved in 1976 that smoothly bounded
strictly pseudoconvex domains admit proper holomorphic embeddings into
bounded strictly convex domains in higher dimensions. L\o w \cite{Low85}
and Forstneri\v{c} \cite{Forstneric86} obtained proper holomorphic
embeddings of strictly pseudoconvex domains into balls of sufficiently
large dimension.

In 1986 Sibony \cite{Sibony86} constructed a smoothly bounded
pseudoconvex domain in $\C^2$ that admits no proper holomorphic mapping
into a bounded convex domain of any dimension. His example has
boundary of infinite type at some points, with a portion of the
boundary foliated by complex analytic curves; see also
\cite[Theorem~4.12, p.~337]{Forstneric93}. On the other hand, Noell
and Stens\o nes \cite{NS90} showed that a bounded pseudoconvex domain
in $\C^2$ with smooth real-analytic boundary admits a proper
holomorphic map into the unit polydisc in $\C^3$ and a proper
holomorphic map into the unit ball in $\C^3$ continuous on the closure
(see \cite[Theorem~4.11, p.~337]{Forstneric93}). These results led
Forstneri\v{c} \cite[p.~337, question~(1) following Theorem~4.12]{Forstneric93}
to ask whether every bounded pseudoconvex domain with real-analytic
boundary in $\C^n$ admits a proper holomorphic map into a ball of
some finite dimension.

Theorem~\ref{thm:counterexample} gives a negative answer for every
$n\ge4$. In comparison with Sibony's example, the new obstruction
occurs in the more restrictive category of smooth real-algebraic
boundaries, of finite D'Angelo type at every point. It therefore does
not depend on the presence of complex analytic curves in the
boundary. The examples are even Kobayashi complete. The obstruction
comes instead from the incomplete Carath\'eodory distance, and applies
without any assumption of boundary regularity on the proposed map.
The positive result in dimension three implies Carath\'eodory finite
compactness in that dimension, but does not by itself establish the
existence of a proper holomorphic map into a ball.

\smallskip
\noindent\textbf{Outline of the proof.}
Write a local defining function near a finite-type point in the form
\[
 r(z,w)=\Ree w+A(z)+R(z,w),\qquad
 z\in\C^2,\quad w\in\C,\quad R=o(|w|).
\]
If the leading homogeneous term $P$ of $A$ is strictly plurisubharmonic
away from the origin, the sector construction of Bedford and
Forn{\ae}ss can be applied after a small enlargement of the model.
Noell's work shows that it suffices, for a homogeneous polynomial,
to exclude harmonic restrictions to complex lines. The difficulty
is that finite type of $r$ does not imply finite type of its first
homogeneous model. For instance, $A(z)=|z_1|^2+|z_2|^4$ has a
leading term which vanishes on the line $z_1=0$. In this elementary
case a single choice of weights removes the degeneracy; see
\cite[Section~6]{Noell08}. In general
one must use several successive choices of weights near different
exceptional directions.

The first part of the proof amounts to putting these weighted models
in a common space. Section~\ref{sp:descent-section} states the precise
comparison theorem needed for this purpose. In
Section~\ref{sp:preparation} we arrange the successive models in a
finite tree, using a bound on the sum of transverse multiplicities.
The multiplicity bound uses the fact that the projective space of
tangential directions is a projective line. Section~\ref{sg:section} realizes the models as
homogeneous functions on algebraic surface cones by means of finite
holomorphic correspondences. A single sufficiently divisible degree
is chosen before the induction. The coordinates on the finite fibers retain the phases needed for
compatibility of the limiting functions. A linear projection after each
relative construction reduces its target to at most five complex
coordinates, of which at most two are transverse to the lines of
attachment. At the final vertex four coordinates suffice. The projections
preserve the functions on the cones, the required orders of vanishing,
and the comparisons on the finite correspondence.

Section~\ref{sg:ambient-section} constructs one strictly
plurisubharmonic homogeneous function below the functions on these
cones. A single smooth correction makes the functions on all components
strictly plurisubharmonic, without changing their agreement on the intersections. The extension
theorems of Forn{\ae}ss--Narasimhan and Col\c{t}oiu, followed by a
homogeneous approximation, give the desired ambient function. The strict comparison
with $A$ permits the sector construction in
Section~\ref{sa:foundation:section-support}. We obtain a support
function on an enlarged model and average its pullbacks over the
finite fibers. The analytic Nullstellensatz gives two-sided power
bounds relating the size of the finite-coordinate vector to that of
the source. In combination with the strict comparison, these bounds
give a ball of holomorphic extension at every point of the punctured
local closed domain, of radius bounded below by a power of its
distance to the peak point. Cauchy estimates then give a two-point
H\"older inequality for the trace. One solution of $\bar\partial$ of
class $C^1$ suffices for globalization without loss of this regularity.

The examples in Section~\ref{ce:sec:domains} use a different idea.
They have the form
\[
 \|w\|^2+P(z)<1,\qquad (z,w)\in\C^3\times\C^{n-3}.
\]
Fifteen complex lines in the base determine the polynomial $P$.
A small displacement of one of these lines forces a relation among
the Taylor coefficients of every bounded holomorphic function.
This relation gives an integrable upper bound for the Carath\'eodory
metric along an inward normal. In contrast, plurisubharmonicity and
the polynomial character of the defining function yield a direct
lower estimate for the Kobayashi metric and hence completeness.
In Subsection~\ref{ce:sec:proper} we deduce both global and local
obstructions to proper holomorphic mappings from the Carath\'eodory
estimate. Subsections~\ref{ce:sec:pluri}--\ref{ce:sec:algebras} treat
plurisubharmonic peaking, the comparison of invariant metrics and
the consequences for function algebras.

\section{Reduction to finite comparison}
\label{sp:descent-section}

We begin by separating the local problem from the passage to a global peak.
A local peak function at $p$ means a function holomorphic
on $\Omega\cap U$ and continuous on $\overline{\Omega}\cap U$,
for a neighborhood $U$ of $p$, with value $1$ at $p$ and modulus
strictly less than $1$ at every other point of $\overline{\Omega}\cap U$.

\begin{theorem}
\label{sp:local-peak}
Let $\Omega$ be a domain germ in $\C^3$ with $C^\infty$
boundary, pseudoconvex in a neighborhood of $p\in\partial\Omega$.
If $\Delta_1(\partial\Omega,p)<\infty$, then there exist a neighborhood
$U$ of $p$, an exponent $\alpha\in(0,1)$ and a local peak function at $p$
which is H\"older continuous of exponent $\alpha$ on $\overline\Omega\cap U$.
The peak extends holomorphically through every sufficiently near
boundary point other than $p$.
\end{theorem}

\subsection{Finite comparison}

Put $p=0$, with tangential coordinates $z\in\C^2$ and normal
coordinate $w$. A homogeneous leading term may be harmonic along
complex lines even when the complete germ has finite type.
The higher terms along those lines determine successive weighted
models, with further exceptional directions. The following theorem expresses the geometric assertion needed in
the proof. Its point is to replace weighted homogeneity in two
variables by ordinary homogeneity, possibly in a larger space.
The use of a finite correspondence is important: holomorphic functions
with positive real part can be averaged over its fibers.

\begin{theorem}[Finite comparison]
\label{sp:finite-comparison}
Let $r$ define a $C^\infty$ hypersurface germ in $\C^3$,
pseudoconvex near zero and of finite D'Angelo type at zero.
After a holomorphic change of coordinates fixing zero, write
\[
 a(z)=r(z,0),\qquad r(z,w)=\Ree w+a(z)+R(z,w).
\]
There are a finite surjective holomorphic map
\[
 \pi:Y\longrightarrow U\subset\C^2,
\]
from a reduced irreducible complex space, a holomorphic map
$F:Y\to\C^{N_F}$, and a real function $B\in C^2(\C^{N_F})$,
positively homogeneous of an even degree $D>2$, with $N_F\le4$,
such that
\begin{align}
 F^{-1}(0)&=\pi^{-1}(0),
 \label{sp:comparison-zero-fiber}\\
 \Lcal_B(Z;V)&\ge c_1\|Z\|^{D-2}\|V\|^2,
 \label{sp:comparison-levi}\\
 a\circ\pi-B(F)&\ge c_2\|F\|^D,
 \label{sp:comparison-gap}
\end{align}
where $c_1,c_2>0$. The Levi bound holds for every $Z,V\in\C^{N_F}$,
and the last inequality holds on every sheet over a full
neighborhood of zero. The normal remainder satisfies
\begin{equation}
 R(z,w)=O(|w|\|z\|+|w|^2)=o(|w|).
 \label{sp:comparison-remainders}
\end{equation}
\end{theorem}

The three conditions have distinct roles. The first ensures that
the support vanishes only over the origin. The second allows us
to apply the sector method on a slightly larger model
\[
 \Ree w+B(Z)<\delta\bigl(|w|+\|Z\|^D\bigr).
\]
The third, together with $R=o(|w|)$, puts all points over the punctured
local closure in the interior of this enlarged domain. Notice that
it is the strict inclusion, not just containment of the open domain,
which gives holomorphic extension across the punctured boundary.
Section~\ref{sa:foundation:section-support} uses power bounds for the
finite map to quantify this extension and deduce H\"older continuity.
The proof of finite comparison is completed in Section~\ref{sp:completion-section}.

\subsection{Conventions}

A function $Q$ is positively homogeneous of degree $d$ if
$Q(tZ)=t^dQ(Z)$ for $t>0$; no invariance under complex rotations
is implied. A complex algebraic cone is invariant under all
complex scalar multiplications, and its link is its intersection
with the Euclidean unit sphere. We write $U\asymp V$ for two
nonnegative quantities bounded above and below by fixed positive
multiples of one another in the indicated region. For a real $C^2$ function $u$
we use the Hermitian form
\[
 \Lcal_u(Z;v,\overline{\eta})=
 \sum_{j,k}u_{Z_j\bar Z_k}(Z)v_j\overline{\eta_k},
 \qquad \Lcal_u(Z;v)=\Lcal_u(Z;v,\overline v).
\]
In local holomorphic coordinates on a complex manifold this denotes
its intrinsic Levi form; the tangent norm is always the induced
Euclidean norm. We use $D$ for the common ordinary homogeneous degree
and $n$ for the ambient complex dimension. The symbol $F$ denotes a
map in ordinary coordinates, whereas $F_\nu$ denotes a fixed
holomorphic source function with $x_\nu^{D/2}=F_\nu$ when such a
power presentation is used. In particular $\sum_\nu |F_\nu|^2$
is the energy of the coordinate vector $(x_\nu)_\nu$, not its
Euclidean squared norm.

Finite holomorphic correspondences are finite surjective maps from
reduced pure-dimensional spaces, with only components dominating
the base retained. They need not be smooth or Galois. A fractional
holomorphic power denotes a specified finite integral adjunction.
Rational parameter exponents are cleared by finite covers,
and simultaneous phase relations are imposed before taking the closures of the graphs.

\section{Preparation and finite continuation}
\label{sp:preparation}

The starting point is a smooth defining germ. We first remove the
pure holomorphic and antiholomorphic tangential terms formally. Only a
finite jet will be used in the construction; a single polynomial change
of the normal coordinate will realize it at the end. This distinction
between formal series and convergent changes of coordinates avoids any
assumption of real analyticity. For the use of weighted Taylor terms in
boundary geometry, see Catlin \cite{Cat84}.

\begin{lemma}[Normal remainder]
\label{sp:normal-remainder}
After a linear change of coordinates and multiplication of the defining
function by a positive constant, a smooth hypersurface through zero
with nonzero defining differential has the form
\[
 r(z,w)=\Ree w+A(z)+R(z,w),\qquad z\in\C^2,
\]
where \(A(z)=r(z,0)\) and
\[
 R(z,w)=O(|w|\|z\|+|w|^2).
\]
Writing \(w=x+iy\), the remainder has a smooth decomposition
\[
 R=xB_1(z)+yB_2(z)
   +x^2C_{11}(z,w)+xyC_{12}(z,w)+y^2C_{22}(z,w),
 \qquad B_1(0)=B_2(0)=0.
\]
The same assertion holds after a holomorphic triangular change
\(w_{\rm old}=w_{\rm new}+h(z)\), where \(h\) has order at least two.
\end{lemma}

\begin{proof}
Choose the linear coordinates so that
\(r(z,w)=\Ree w+O(\|(z,w)\|^2)\).
Taylor's formula in the real variables \((x,y)\), with smooth integral
remainder, gives the displayed decomposition. Its two linear
coefficients vanish at \(z=0\) by the chosen differential.
The triangular change leaves this differential unchanged, so the same
argument applies in the new coordinates.
\end{proof}

The weighted leading terms are plurisubharmonic even though the
restriction $A=r(\cdot,0)$ need not be plurisubharmonic. This follows
by rescaling the hypersurface, not by assuming positivity of the full
ambient Levi form of $r$.

\begin{lemma}[Weighted initial polynomial]
\label{sp:weighted-initial}
Let \(r\) define a smooth pseudoconvex hypersurface germ and have
the decomposition of Lemma~\ref{sp:normal-remainder}. Give the two
tangential variables positive integer weights \(\lambda_1,\lambda_2\).
If the first nonzero weighted term of \(A\) is a polynomial \(P\)
of weight \(d\), then \(P\) is plurisubharmonic on \(\C^2\).
\end{lemma}

\begin{proof}
Take an ordinary Taylor expansion through degree \(N>d\) and use
the holomorphic dilations
\[
 \delta_\epsilon(z,w)
 =
 (\epsilon^{\lambda_1}z_1,\epsilon^{\lambda_2}z_2,\epsilon^d w).
\]
Then
\[
 \epsilon^{-d}r\circ\delta_\epsilon
 \longrightarrow \Ree w+P(z)
\]
in \(C^2\) on compact sets as \(\epsilon\downarrow0\).
For the tangential Taylor remainder, a derivative of order
\(\ell\le2\) is \(O(\|z\|^{N+1-\ell})\), and differentiation in
the rescaled variables contributes at least \(\epsilon^\ell\).
After division by \(\epsilon^d\), the resulting bound is
\(O(\epsilon^{N+1-d})\). The smooth normal decomposition gives
the same convergence for the normal terms: the linear coefficients
vanish at zero, and the quadratic normal terms have weight at least
\(2d\).

The rescaled hypersurfaces are pseudoconvex. Their defining functions
converge in \(C^2\), and the limiting normal derivative is nonzero.
By the implicit function theorem, every point of the limiting
hypersurface is a limit of points on the rescaled hypersurfaces,
obtained by adjusting the real normal coordinate. Their complex
tangent spaces converge as well. Passing to the limit in the
nonnegative tangent Levi forms shows that the Levi form of
\(\Ree w+P(z)\) is nonnegative on its complex tangent space.
Every tangential vector \(\xi\in\C^2\) has the complex tangent lift
\[
 \left(\xi,-2\sum_jP_{z_j}\xi_j\right),
\]
whose Levi value is \(\Lcal_P(z;\xi)\). Thus \(P\) is
plurisubharmonic. Every fixed compact set is reached by sufficiently
small dilations, so this holds on all of \(\C^2\).
\end{proof}

\begin{lemma}[Formal preparation and finite type]
\label{sp:formal-preparation}
Let \(r\) be a smooth defining germ with
\[
 r(z,w)=\Ree w+O(\|(z,w)\|^2)
\]
and finite D'Angelo type \(\Delta\) at zero. There is a unique formal
holomorphic series \(h(z)\), of order at least two, such that
\[
 \widehat A(z)=\widehat r(z,h(z))
\]
contains no pluriharmonic monomials. For each integer \(N\), an
actual triangular polynomial coordinate change realizes its
tangential jet through order \(N\).

Every nonconstant formal holomorphic curve \(\Gamma\) through zero
satisfies
\[
 \ord(\widehat r\circ\Gamma)\le\Delta\,\ord\Gamma.
\]
In particular, no nonconstant formal curve has infinite contact.
These assertions remain true after a formal biholomorphic change
of coordinates.
\end{lemma}

\begin{proof}
Suppose the homogeneous terms \(h_2,\ldots,h_{n-1}\) have been
chosen. Adding a homogeneous holomorphic term \(h_n\) changes the
tangential degree-\(n\) part by exactly \(\Ree h_n\). All other
changes have higher degree, since the normal differential is fixed.
Choose \(h_n\) to cancel the pluriharmonic degree-\(n\) part.
This defines the formal series recursively and proves uniqueness:
at the first degree where two choices differ, the real part of their
difference would be both mixed and pluriharmonic, hence zero.
For each $N$, the polynomial $h_N=j_Nh$ realizes
$j_N\widehat A$ in the actual tangential function $r(z,h_N(z))$.

For the curve assertion put \(m=\ord\Gamma\). If
\(\widehat r\circ\Gamma\) has finite order \(L\), a sufficiently
long polynomial truncation of \(\Gamma\) has multiplicity \(m\)
and the same contact order \(L\). Taylor's theorem identifies the
formal and actual orders. Therefore \(L/m\le\Delta\).
If the formal composition vanishes identically, these truncations
have fixed multiplicity and arbitrarily large contact, a
contradiction. A formal biholomorphic map preserves multiplicity
and bijectively transports formal curves, proving the final assertion.
\end{proof}

The prepared formal tangential series is nonzero: otherwise a
tangential formal line in the slice \(w=0\) would have infinite
contact. Its first ordinary homogeneous term is plurisubharmonic
by Lemma~\ref{sp:weighted-initial}, applied to an actual finite
preparation realizing that term. Its degree is even. Indeed, the
Levi form of an odd homogeneous polynomial changes sign under
\(z\mapsto-z\); positivity would force that polynomial to be
pluriharmonic, hence zero by the preparation. We denote the
first term by \(P_{2m}\).

\subsection{Weighted polynomials and exceptional curves}
\label{sc:classification-section}

A real polynomial is called mixed if each of its monomials contains
both a holomorphic and an antiholomorphic factor of positive degree.
All the tangential polynomials below are mixed.  For positive integral
weights $(p,q)$, write
\[
 \Phi_\theta(s,t)=(e^{ip\theta}s,e^{iq\theta}t),\qquad
 P^\circ=\frac1{2\pi}\int_0^{2\pi}P\circ\Phi_\theta\,d\theta.
\]
An exceptional weighted orbit is a nonzero orbit of
$(s,t)\mapsto(\lambda^p s,\lambda^q t)$ on which $P$ is
harmonic.  With $g=\gcd(p,q)$, the closure of a nonaxis orbit has
equation $s^{q/g}=c t^{p/g}$, where $c\ne0$; the other orbit
closures are the coordinate axes.  Bharali and Stens\o nes \cite[Proposition~2.2]{BS09} established the
finiteness of the exceptional lines for homogeneous polynomials in
$\C^2$. We need in addition a bound on their transverse multiplicities,
including a description of the case of equality. Taking the circular
mean reduces the problem to one-variable potential theory.

\begin{lemma}[The weighted circular mean]
\label{sc:circular-mean}
Let $P\ne0$ be mixed, plurisubharmonic and homogeneous for positive
integral weights. Its weighted degree is $2M$ for an integer $M\ge1$,
and its circular mean $C=P^\circ$ satisfies
\[
 C\not\equiv0,\qquad C\ge0,\qquad
 \log C\in\operatorname{PSH},\qquad
 |P|\le M^2C.
\]
The logarithm has value $-\infty$ at the zeros of $C$.
An orbit is exceptional if and only if $C$ vanishes on it;
then $P$ vanishes identically on that orbit.
\end{lemma}

\begin{proof}
Let $d$ be the weighted degree and write
\[
 P=\sum_{h=1}^{d-1}P_h,
 \qquad \deg_{\mathrm{hol}}P_h=h,
 \quad \deg_{\mathrm{anti}}P_h=d-h.
\]
Here both degrees are weighted; the endpoint groups are absent by
mixedness. For the weighted Euler field
$E=ps\partial_s+qt\partial_t$, plurisubharmonicity gives the
nonnegative trigonometric polynomial
\[
 \mathcal L_P(\Phi_\theta z;E(\Phi_\theta z))
 =\sum_{h=1}^{d-1}h(d-h)e^{i(2h-d)\theta}P_h(z)\ge0.
\]
If $d$ were odd, its mean would be zero, so all its Fourier
coefficients would vanish and $P=0$. Hence $d=2M$.
Its mean is $M^2C(z)$, which is nonnegative and cannot vanish
identically for the same reason. Every Fourier coefficient of a
nonnegative function has modulus at most its mean. Thus
\[
 |P_h(z)|\le\frac{M^2}{h(2M-h)}C(z).
\]
Since $h(2M-h)\ge2M-1$, summing the $2M-1$ coefficient
bounds gives $|P|\le M^2C$.

The mean $C$ is plurisubharmonic and weighted bihomogeneous of
bidegree $(M,M)$. Therefore
\[
 \mathcal L_C(E,\overline E)=M^2C,
 \qquad \mathcal L_C(v,\overline E)=M\,\partial C[v].
\]
Levi Cauchy--Schwarz gives
$|\partial C[v]|^2\le C\mathcal L_C(v,\bar v)$.
It follows that $\log(C+\epsilon)$ is plurisubharmonic for
$\epsilon>0$. Its decreasing limit is $\log C$, which is not
identically $-\infty$.

Along a weighted orbit, $C$ transforms by $|\lambda|^{2M}$.
The pointwise bound therefore makes $P$ identically zero on every
orbit where $C$ vanishes. Conversely, the pullback of $P$ to an
exceptional orbit is a mixed homogeneous harmonic polynomial in
$\lambda,\bar\lambda$, and hence is zero. Its circular mean
vanishes as well.
\end{proof}

In a projective chart the circular mean becomes a polynomial in
one complex variable with subharmonic logarithm. Its total Riesz mass
is determined by its growth at infinity. The exceptional points
consume part of this mass, as the following lemma shows.

\begin{lemma}[The logarithmic multiplicity bound]
\label{sc:logarithmic-budget}
Let $F\ge0$ be a polynomial on $\C$ with subharmonic logarithm
and leading term
\[
 F(u)=a|u|^{2k}+O(|u|^{2k-1}),\qquad a>0,\quad k\ge0.
\]
At every zero $c$, its first nonzero homogeneous Taylor term is
$a_c|u-c|^{2e_c}$, where $a_c>0$ and $e_c$ is a positive integer.
The zeros are finite in number and $\sum_c e_c\le k$.
Equality implies
\[
 F=a\prod_c|u-c|^{2e_c},
\]
with the empty product understood when $F$ is constant.
\end{lemma}

\begin{proof}
At a zero $c$, let $p_d$ be the first nonzero homogeneous Taylor
term. It is nonnegative. Dilations toward $c$ show that
$\log p_d$ is subharmonic wherever $p_d>0$. Write
$p_d(re^{i\theta})=r^d b(\theta)$. On an interval of positivity,
$(\log b)''\ge0$. If such an interval were proper, its logarithm
would tend to $-\infty$ at its endpoints, contradicting convexity.
Thus $b>0$ on the whole circle and its periodic convex logarithm
is constant. A radial homogeneous polynomial has even degree,
so $d=2e_c$ and there are no other zeros in a sufficiently small neighborhood.

All the zeros lie in a bounded set by the assumed leading term,
and each zero is isolated by the preceding argument. Thus there are
finitely many. At a zero $c$, the Taylor expansion just obtained gives
$F(c+re^{i\theta})=a_c r^{2e_c}(1+O(r))$, with the corresponding
uniform differentiated expansion. In particular
$\partial_r\log F(c+re^{i\theta})=2e_c/r+O(1)$.
The function $\log F$ is locally integrable there. Integration
by parts on the complement of a disc of radius $r$ about $c$,
and then passage to the limit as $r\to0$, show that the measure
$(4\pi)^{-1}\Delta\log F$ has an atom of mass $e_c$ at $c$:
the integral of the normal derivative is $4\pi e_c+O(r)$, while
the boundary term containing $\log F$ and a derivative of a test
function is $O(r|\log r|)$. Its remaining part is nonnegative by
subharmonicity. The assumed leading term at infinity gives
\[
 \partial_r\log F(re^{i\theta})=\frac{2k}{r}+O(r^{-2})
\]
uniformly on large circles. Green's formula gives total mass $k$,
proving finiteness and the multiplicity bound. In the equality case
\[
 \log F-2\sum_c e_c\log|u-c|
\]
has zero Riesz measure, removable singularities at the zeros,
and bounded growth at infinity. It is constant, with value
$\log a$, which proves the factorization.
\end{proof}

\begin{corollary}[Inheritance of the full transverse order]
\label{sc:full-transverse-inheritance}
Let $P$ be mixed, plurisubharmonic and homogeneous for positive
integral weights. If its circular mean vanishes to transverse order
at least $2e$ on $f=0$, then $P$ has no transverse terms of
degree less than $2e$. Their first transverse orders agree.
These assertions remain true after a weighted shear
$f\mapsto f+ct^a$ for integral weights $(a,1)$.
\end{corollary}

\begin{proof}
On a compact annulus in $t$, the hypothesis gives
$P^\circ(f,t)=O(|f|^{2e})$. The pointwise bound in
Lemma~\ref{sc:circular-mean} gives the same estimate for $P$,
so all its lower transverse Taylor groups vanish. A strictly
higher transverse order of $P$ would give that higher order
for its average as well.

The shear $S(f,t)=(f+ct^a,t)$ commutes with the weighted circle,
so $(P\circ S)^\circ=P^\circ\circ S$. It preserves
plurisubharmonicity and mixedness, since it is holomorphic and
fixes zero. The preceding argument therefore applies after
centering. The finite parameter covers used to realize exceptional
graphs also intertwine the corresponding weighted circles.
\end{proof}

\begin{proposition}[Exceptional directions and their multiplicities]
\label{sc:weighted-face-classification}
Let $a>0$ be integral and let $Q(f,t)$ be a mixed plurisubharmonic
polynomial of weight $2M=2(ka+K)$ for weights $(a,1)$, where
$k\ge1$, $K\ge0$.  Suppose its largest total degree in
$f,\bar f$ is $2k$ and the circular part of that group is
$c|f|^{2k}|t|^{2K}$, $c>0$.  Its finite exceptional graphs
are precisely
\[
                  f=c_i t^a,\qquad 1\le i\le r,
\]
for finitely many distinct numbers $c_i$.  Their first transverse
degrees are even, say $2e_i$, and
\[
                      e_i\ge1,\qquad \lambda:=\sum_i e_i\le k.
\]
If $\lambda=k$, then
\[
 Q^\circ=c\left|t^K\prod_i(f-c_it^a)^{e_i}\right|^2.
\]
For an ordinary homogeneous mixed plurisubharmonic polynomial
$P_{2m}$ of degree $2m$,
the exceptional complex lines are finite and their half-orders satisfy
$\sum_i k_i\le m$; equality gives the analogous squared-product
factorization of its circular mean.
\end{proposition}

\begin{proof}
For $t\ne0$, weighted bihomogeneity gives
\[
 Q^\circ(f,t)=|t|^{2M}F(f/t^a).
\]
The function $F$ is a polynomial, its logarithm is subharmonic,
and its leading term is $c|u|^{2k}$.  Lemmas
\ref{sc:circular-mean} and \ref{sc:logarithmic-budget} identify
the exceptional graphs, their circular half-orders, the multiplicity bound and
the equality case.  Corollary~\ref{sc:full-transverse-inheritance}
shows that these are also the first transverse orders of $Q$.

In the ordinary case put $C=P_{2m}^\circ$ and choose linear
coordinates with $C(1,0)>0$. The point at infinity is then
nonexceptional. Bihomogeneity gives
\[
 C(u,1)=C(1,0)|u|^{2m}+O(|u|^{2m-1}).
\]
Every exceptional direction is a finite zero in this chart.
The same logarithmic lemma gives the projective multiplicity
bound and its equality case.
\end{proof}

\subsection{A quadratic normalization of the initial model}

The following finite cover supplies the strict initial cofactor
inequality needed by every relative construction.

\begin{lemma}[Quadratic normalization]
\label{sp:quadratic-normalization}
Let $P_{2m}\ne0$ be mixed, plurisubharmonic, and ordinary homogeneous
on $\C^2$. There is an invertible complex linear map $L$ such that
\[
 G(u_1,u_2)=L(u_1^2,u_2^2),\qquad
 \widetilde P=P_{2m}\circ G
\]
is mixed and plurisubharmonic of degree $4m>2$, neither coordinate
axis is exceptional, and every exceptional half-order satisfies
\[
 k_i\le m,\qquad K_i=2m-k_i\ge m>0.
\]
The map $G$ is finite of degree four and $G^{-1}(0)=\{0\}$.

If $r$ is a smooth pseudoconvex defining germ of type $\Delta$,
normalized as above, then
\[
 r_G(u,w)=r(G(u),w)
\]
defines a smooth pseudoconvex germ of type at most $2\Delta$.
If $h$ is the formal normal preparation of $r$, that of $r_G$
is $h\circ G$. In particular,
\[
 j_{2N}(h\circ G)=(j_Nh)\circ G.
\]
\end{lemma}

\begin{proof}
Put $C=P_{2m}^\circ$ and choose independent vectors $v_1,v_2$
with $C(v_j)>0$. This is possible because $\{C>0\}$ is nonempty
and open. Let $L$ have these columns. Finiteness and the zero-fiber
assertion follow from $(u_1,u_2)\mapsto(u_1^2,u_2^2)$.
Holomorphic substitution preserves mixedness and plurisubharmonicity
and doubles the degree. Moreover
\[
 \widetilde P^\circ=C\circ G,\qquad
 \widetilde P^\circ(u_1,0)=C(v_1)|u_1|^{4m},\quad
 \widetilde P^\circ(0,u_2)=C(v_2)|u_2|^{4m}.
\]
Thus neither axis is exceptional. The involution
$(u_1,u_2)\mapsto(-u_1,u_2)$ preserves $\widetilde P$ and has no
other invariant complex line. It pairs every exceptional line
with a distinct line of equal half-order. The multiplicity bound
of Proposition~\ref{sc:weighted-face-classification} gives
$2k_i\le\sum_jk_j\le2m$, as required.

The normal derivative of $r_G$ is unchanged. The differential of
$(u,w)\mapsto(G(u),w)$ sends complex tangent vectors for $r_G=0$
to tangent vectors for $r=0$, and the holomorphic pullback identity
for Levi forms proves pseudoconvexity, also at ramification points.
For a nonconstant curve $\gamma=(\gamma_1,\gamma_2,\gamma_3)$,
invertibility of $L$ gives
\[
 \ord(G(\gamma_1,\gamma_2),\gamma_3)
 =\min(2\ord\gamma_1,2\ord\gamma_2,\ord\gamma_3)
 \le2\ord\gamma.
\]
Its image is nonconstant because the zero fiber is a point.
The definition of type now gives the bound $2\Delta$.

Finally,
$\widehat r_G(u,h(G(u)))=\widehat A(G(u))$ is mixed.
Uniqueness in Lemma~\ref{sp:formal-preparation} identifies the
covered preparation as $h\circ G$. Every monomial doubles its
ordinary degree under $G$, which proves the truncation identity.
\end{proof}

We apply finite continuation to this covered germ. Saturation of the
multiplicity bound can still occur: $|s|^{2m}$ becomes
$|u_1^2+u_2^2|^{2m}$ for a suitable $L$, with two exceptional
lines of half-order $m$. The strict individual cofactors and
saturation of their sum are distinct issues.

\subsection{Primitive factors and continuation}

The equality case of the multiplicity bound leads to a scalar
holomorphic polynomial. It is necessary to distinguish a power of
such a polynomial from its underlying primitive factor. This is why
the greatest common divisor occurs in the next lemma.

\begin{lemma}[A primitive factorization]
\label{sc:primitive-factorization}
Let the circular mean of a mixed plurisubharmonic weighted
homogeneous polynomial $P$ be $c|H|^2$, $c>0$.  Write
$H=h^d$ after absorbing a nonzero constant, where $d$ is the
greatest common divisor of the irreducible-factor multiplicities
of $H$.  Then
\[
                            P=V_{2d}(h),
\]
where $V_{2d}$ is homogeneous, subharmonic and has no harmonic
terms.  In particular $d=1$ implies $P=c|H|^2$.
\end{lemma}

\begin{proof}
Write $H=\sum_jH_j$ in holomorphic weighted homogeneous pieces.
The $(j,j)$ weighted bihomogeneous component of $|H|^2$ is
$|H_j|^2$.  Since $c|H|^2=P^\circ$ has only one such
bidegree, $H$ has one weighted degree, say $m$.
On the regular part of $H\ne0$, the circular Levi form has
kernel $\ker dH$. Weighted homogeneity makes this kernel equivariant
under the weighted circle. Averaging the nonnegative Levi values
of $P$ on the transported kernel gives zero; each value is therefore
zero. Positivity then makes the entire Levi form of $P$ annihilate
$\ker dH$.  Hence for
$V=H_t\partial_f-H_f\partial_t$ one has
$\bar\partial(VP)=0$.  Every term of $VP$ has positive
antiholomorphic degree, so $VP=0$; reality also gives
$\bar V P=0$.

We verify the polynomial first-integral statement being used.
Let $g\ne0$ be weighted homogeneous of positive weight $j$ and
satisfy $Vg=0$.  On a nonempty open set $dg=\alpha\,dH$.
Applying the weighted Euler field
gives $\alpha=jg/(mH)$, whence
$d(g^m/H^j)=0$.  Thus $g^m$ is a constant multiple of $H^j$.
Write $H=\prod_\ell H_\ell^{d a_\ell}$, with
$\gcd(a_\ell)=1$, after absorbing its constant.  Unique
factorization gives the multiplicity $(dj/m)a_\ell$ in $g$.
All these multiplicities are integers, so $dj/m$ is an integer
and $g$ is a constant multiple of $h^{dj/m}$.  Decomposing an
arbitrary polynomial in $\ker V$ into weighted homogeneous pieces therefore
gives $\ker V=\C[h]$.  Apply this first to the holomorphic
coefficient polynomials of $P$ and then to their conjugates.
It follows that $P\in\C[h,\bar h]$.  Homogeneity fixes the
scalar degree to $2d$, and mixedness removes its harmonic terms.
A local holomorphic section of $h$ proves subharmonicity of
$V_{2d}$ at every nonzero value: weighted dilations of one
regular point with $h\ne0$ supply such sections at all those
values.  Continuity of its Laplacian treats zero.
\end{proof}

\begin{corollary}[The first transverse primitive]
\label{sc:primitive-first-group}
Let $P$ be a mixed plurisubharmonic polynomial, homogeneous for
positive integral weights in $(f,t)$. If its first transverse
circular group is $c|f|^{2e}|t|^{2B}$, with $c>0$, $e\ge1$ and
$B\ge0$, then its first full transverse group is
\[
 P_1\bigl(f^{e/d}t^{B/d}\bigr),\qquad d=\gcd(e,B),
\]
where $\gcd(e,0)=e$ and $P_1$ is a nonharmonic subharmonic
homogeneous polynomial of degree $2d$ without harmonic terms.
\end{corollary}

\begin{proof}
By Corollary~\ref{sc:full-transverse-inheritance}, the locally uniform
limit $H=\lim_{\epsilon\downarrow0}\epsilon^{-2e}P(\epsilon f,t)$
exists and is plurisubharmonic, with
$H^\circ=c|f^e t^B|^2$. Apply
Lemma~\ref{sc:primitive-factorization} to the primitive factor
$f^{e/d}t^{B/d}$. Its scalar circular mean is $c|v|^{2d}$,
so the resulting polynomial is nonharmonic.
\end{proof}

\begin{corollary}[A transition preserving the half-order]
\label{sc:same-order-transition}
In a next complete face above a primitive of half-order
$k$, a successor of half-order $k$ is the unique exceptional graph.
It is removed by one tangential centering in the current parameter.
No new parameter cover is necessary for such a transition.
Every other successor has strictly smaller half-order.
\end{corollary}

\begin{proof}
The multiplicity of that successor accounts for the entire bound.  In covered coordinates the
equality case and Lemma~\ref{sc:primitive-factorization} make
the complete face exactly the old primitive with $f$ replaced by
$f-c t^a$.  Here $c\ne0$: otherwise its circular mean is the
single old monomial, and the primitive factorization would make
the face the single old Newton group, contrary to its being a
next face.
If the slope is $a=p/q$ in the current parameter, with
$\gcd(p,q)=1$, pass temporarily to $t=\tau^q$.
The nonzero graph has $q$ distinct deck translates, all with the
same half-order $k$.  The inequality $qk\le k$ forces $q=1$.
Thus the centering is an actual integral-power tangential shear
in the current parameter.  The last assertion is the remaining
case of equality in the multiplicity bound.
\end{proof}

\subsection{Continuation at an exceptional direction}

We now iterate the preceding analysis. The procedure resembles the
successive determinations of slopes and centers in the Newton--Puiseux
method (see \cite[Chapters~2 and~4]{Wall04}). Here the functions are
real rather than holomorphic polynomials, and the termination argument
uses finite type and plurisubharmonicity. At a genuine branching the
transverse multiplicity decreases. If it does not decrease, a change
of center is needed instead.

\begin{lemma}[Finite continuation]
\label{sp:finite-continuation}
Work with the formally prepared tangential series, after finitely
many finite parameter covers and holomorphic polynomial centerings.
Suppose that in centered variables $(f,t)$ a relative stage has
preceding slope $b>0$ and primitive group
\[
 Q_0=P\!\left(f^{k/d}t^{K/d}\right),
 \qquad d=\gcd(k,K),\quad k\ge1,\quad K\ge0,
\]
where $k,K$ are integers and $d=k$ if $K=0$.
Assume that $P$ is a nonzero subharmonic homogeneous polynomial
of degree $2d$ without harmonic terms. Suppose every other monomial
of transverse degree $j$ and parameter degree $\ell$ satisfies
\[
 jb+\ell\ge2(kb+K),
\]
with equality outside $Q_0$ only for $j>2k$.
Exposing the next complete face and continuing at its finite
exceptional graphs gives a finite tree. Multiplicity-preserving
stages are removed by holomorphic centerings. Every remaining
successor has smaller positive transverse half-order. All faces,
centerings, and covers are determined by finitely many Taylor
coefficients of the original germ.
\end{lemma}

\begin{proof}
Clear parameter denominators by actual covers. Under $t=\tau^q$,
all parameter exponents and slopes are multiplied by $q$;
in particular $(K,b)$ becomes $(qK,qb)$. If
$d'=\gcd(k,qK)$, then $d\mid d'$ and
\[
 P\!\left(f^{k/d}\tau^{qK/d}\right)
 =P^{[q]}\!\left(f^{k/d'}\tau^{qK/d'}\right),
 \qquad P^{[q]}(v)=P(v^{d'/d}).
\]
The new scalar polynomial has the same stated properties, with
degree $2d'$. We use these covered data whenever a cover is taken.

A residual monomial with $j>2k$ remains above $Q_0$ at every
slope $a>b$, since
\[
 ja+\ell-2(ka+K)
 =jb+\ell-2(kb+K)+(j-2k)(a-b)>0.
\]
For $j=2k$, its parameter degree is greater than $2K$, so it
also remains above. Only terms with $j<2k$ can determine the
next face.

Some term with $j=0$ is nonzero. Otherwise the restriction to
$f=0$, transported through the actual covers and centerings and
the formal normal preparation, would give a nonconstant formal
curve of infinite contact, contrary to
Lemma~\ref{sp:formal-preparation}. For each nonzero residual
term with $j<2k$, put
\[
 a_{j\ell}=\frac{\ell-2K}{2k-j}.
\]
The inherited inequality gives $a_{j\ell}>b$. There are finitely
many possible $j$, and for each the nonnegative integers $\ell$
have a least relevant value. Thus $a=\min a_{j\ell}$ exists
and is finite. The terms of weight $2(ka+K)$ form a finite
complete face $Q$. An actual sufficiently long polynomial normal
preparation realizes it. The earlier substitutions are holomorphic
and preserve the nonzero normal derivative, so
Lemma~\ref{sp:weighted-initial} proves that $Q$ is
plurisubharmonic.

Pass, if necessary, to the parameter cover given by the reduced
denominator of $a$, and use the covered data.
Proposition~\ref{sc:weighted-face-classification} and
Corollary~\ref{sc:full-transverse-inheritance} give finite
exceptional graphs with positive integer half-orders $e_i$ and
$\sum_i e_i\le k$. Before passing to the successor vertices, make one further choice
of local coordinates in the case $0<\sum_i e_i<k$. The subsequent
weighted construction requires both $a$ and $K/k$ to be integers,
and none of its finite exceptional coefficients to be zero. At this
point $a$ is already integral. Set
\[
 q_0=\frac{k}{\gcd(k,K)},\qquad t=\tau^{q_0},\qquad
 a'=q_0a,\quad b'=q_0b,\quad K'=q_0K.
\]
Then $K'/k$ is integral. On $\tau\ne0$ the exceptional graphs are
$f=c_i\tau^{a'}$: the quotient $f/\tau^{a'}$ is precisely the old
quotient $f/t^a$. Their transverse half-orders are unchanged. The
complete face is the pullback of $Q$, its half-degree is multiplied
by $q_0$, and its highest transverse group has the covered primitive
polynomial described at the beginning of the proof. Choose a constant
$c$ different from all $c_i$ and put $s=f-c\tau^{a'}$; the exceptional
coefficients become $c_i-c\ne0$. The highest transverse group is
unchanged by this translation, and the substitution preserves the
weight filtration. Since $a'>b'$, the translation is of order
strictly larger than the preceding slope. In what follows we use
these covered and centered variables, with the original notation
$(f,t,a,b,K,c_i)$. Both the cover and the translation are part of
the specified map from this vertex to its preceding vertex. No such
extra choice is made at a terminal vertex or at equality in the
multiplicity bound. In particular a multiplicity-preserving stage
has not been subjected to an extra cover.

After centering at an exceptional graph, its first
transverse group is
\[
 P_i\!\left(f_i^{e_i/d_i}t^{B_i/d_i}\right),
 \qquad B_i=K+a(k-e_i),\qquad d_i=\gcd(e_i,B_i),
\]
where $a,K$ now denote the covered data. Other groups of this
complete face have larger transverse degree, and terms above the
face remain above it under the weight-preserving centering.
The inherited inequality therefore holds at the successor with
preceding slope $a$.

If $e_i=k$, Corollary~\ref{sc:same-order-transition} shows
that the cover just used has degree one. This is the unique
exceptional graph, and the face is the old primitive with $f$
replaced by $f-ct^a$. Its centering preserves $k,K$, introduces
no additional branch, and exposes a later slope.

Along such a string no new parameter cover is needed. In the
original coordinates a longitudinal parameter has the form
$t_{\rm original}=\tau^q$ with fixed $q$. After a centering
at slope $a$, the new transverse-zero graph has contact order
$L>2(ka+K)$, because the whole face vanishes there and every
remaining term lies above it. This graph has multiplicity at most
$q$, a bound preserved by the formal normal preparation.
If $\Delta$ is the type of the original germ,
Lemma~\ref{sp:formal-preparation} gives
\[
 2(ka+K)<L\le\Delta q,
 \qquad a<\frac{\Delta q-2K}{2k}.
\]
The slopes are strictly increasing positive integers, while
$k,K,q$ are fixed. Every multiplicity-preserving string is
therefore finite.

After removing these strings, each edge decreases $k$.
Strong induction on $k$ proves that the tree is finite: every
face has finitely many proper successors, and at $k=1$ no positive
smaller half-order remains. The extra covers and translations at
faces with $0<\sum_i e_i<k$ do not affect this argument: they are
made once at such a face, before proceeding to its proper successors.
Each operation uses finitely many coefficients, so the same is true
of their finite union. In particular the construction of the tree,
including the local parameters used in the weighted root models,
proceeds from the initial vertex to the terminal vertices. It is
complete before the common ordinary degree is chosen. The finite
holomorphic correspondences will then be constructed in the reverse
order, using the specified local parameters. This order of choices
will be used in Lemma~\ref{sg:global-degree}.

More precisely, only finitely many positive weight vectors and
holomorphic polynomial substitutions occur. Every component of
each substitution vanishes at zero. Thus a monomial of sufficiently
large original order has weight above every determining face.
Choose one original order beyond all these finitely many thresholds.
Every longer actual polynomial normal preparation realizes the
same faces, centerings, and covers. All intervening Taylor terms
remain in its tangential polynomial; only the smooth remainder
beyond the final chosen order is postponed.
\end{proof}

\begin{lemma}[Changes of parameter and center]
\label{sc:parameter-transport}
Let \(k\ge1\), \(K\ge0\), and let \(t=\tau^q\) be a
finite parameter cover. Put
\[
d=\gcd(k,K),\qquad d'=\gcd(k,qK),
\]
with \(\gcd(k,0)=k\). Then \(d\mid d'\). For a retained
corrected function \(g\), the primitive parameters and scalar
polynomials transport by
\[
 v=g^{k/d}t^{K/d}=(v')^{d'/d},\qquad
 v'=g^{k/d'}\tau^{qK/d'},\qquad
 P_{\rm new}(u)=P_{\rm old}(u^{d'/d}).
\]
If \(2d'\mid D\), the exact equation
\(z^{D/(2d')}=v'\) implies the inherited equation
\(z^{D/(2d)}=v\).

A cleared squared-energy factorization
\[
F=t^{K+\epsilon}R,\qquad
|R|\le C r_b^{\mu-K-\epsilon},\qquad
r_b(f,t)=\max(|f|^{1/b},|t|),
\]
transports by
\[
(K,b,\epsilon,\mu)\longmapsto(qK,qb,q\epsilon,q\mu),\qquad
r_b(f,\tau^q)=r_{qb}(f,\tau)^q.
\]
Thus a positive parameter exponent, nonnegative residual order, and the
strict inequality \(\mu>kb+K\) are preserved. The same holds
for the nontransverse coordinates \(\epsilon=0\), \(\mu=kb+K\).

Let $\widetilde f=f-\phi(t)$, where $\phi(t)=o(t^b)$ is holomorphic
on the specified parameter cover. Under this change of center,
$r_b(\widetilde f,t)\asymp r_b(f,t)$, so the same factorization
bounds hold with the same exponents. The entry and exterior
conditions are unchanged, as is the phase limit of $g/f$ on the
exterior. Any sufficiently narrow fixed weighted neighborhood
in the original variables maps into the given weighted neighborhood
in the centered variables after shrinking the radius.
\end{lemma}

\begin{proof}
Since \(d\) divides both \(k\) and \(qK\), it divides
their greatest common divisor \(d'\). Raising \(v'\) to
\(d'/d\) proves the primitive identity and the assertion about
the scalar polynomial. The displayed equation for \(z\) has the
inherited equation as its \(d'/d\)-th power.
The radius identity gives the factorization and all transported
estimates directly. In particular,
\[
q\mu-k(qb)-qK=q(\mu-kb-K),
\]
so strictness is unchanged. Conversely, if the data in the covered
parameter are $(qK,qb,\epsilon',\mu')$, then on that very same cover
\[
 F=\tau^{qK+\epsilon'}R=t^{K+\epsilon'/q}R,\qquad
 |R|\le C r_b(f,t)^{\mu'/q-K-\epsilon'/q}.
\]
Here the fractional power in $t$ is defined by the specified $\tau$,
not by a newly chosen root. Thus the inherited parameter exponent and order
are $\epsilon'/q$ and $\mu'/q$. The entry and exterior conditions are
unchanged when $t^b$ is interpreted by the same compatible root, since
$|t|^b=|\tau|^{qb}$. The normalized limits of the coordinate vector
and its function do not change: the covered source is used
with the composed projection, not descended by choosing a branch.

The scalar equations are compatible with the phase of the corrected factor.
If $g/f\to\zeta$ then, for every $u\in\C$,
\[
 P_{\rm new}(\zeta^{-k/d'}u^{D/(2d')})
 =P_{\rm old}(\zeta^{-k/d}u^{D/(2d)}).
\]
Consequently the same normalized vector on the line and the same phase label
serve in both parameters. If a localizing scalar $\Lambda$ is used
with $\Lambda^{LD}=\theta$ and $d'\mid L$, the exact covered product
$\Lambda^{LD/d'}v'$ has inherited power
\[
 (\Lambda^{LD/d'}v')^{d'/d}=\Lambda^{LD/d}v.
\]
Both equations use one element in the common finite field extension.
The weaker inherited equation does not replace the stronger one.
This proves transport for the coordinate products and scalar polynomials,
as well as the quantitative estimates.

For the change of center, the bounds
$|\widetilde f|\le |f|+C|t|^b$ and
$|f|\le |\widetilde f|+C|t|^b$ give the claimed equivalence of
$r_b$ in the two coordinates. Pull back the holomorphic residual
factor on the same correspondence; the equivalence preserves
all residual estimates, including those after removing a power
$t^c$, $0\le c\le K$. The product equations are preserved by the
invertible holomorphic change of transverse coordinate on the
cover. Since $\phi(t)/t^b\to0$, entry, exterior, and the inclusion
of sufficiently narrow neighborhoods follow. On the exterior,
$\widetilde f/f\to1$, which also preserves the phase limit.
\end{proof}

All local parameters of the finite tree are fixed by
Lemma~\ref{sp:finite-continuation}, before the corrected functions
and the final ordinary degree are chosen. The primitive indices in
these parameters, and the indices inherited from preceding vertices,
are then known. Further covers used to define auxiliary roots in
monic equations do not redefine a vertex parameter or its primitive
index. The common source uses
the reduced dominating fiber product of the specified covers;
independent parameter roots are identified only by an imposed
component condition. At an edge we first express the successor's data back in the parent's
parameter by the converse part of the lemma. The integer $L$ is
chosen divisible by both the inherited and the covered primitive
indices. Repeated covers are handled by composition of these exact
identities. The lemma expresses each estimate back in
its inherited parameter. In particular, an ordinary attachment
uses the original cofactor \(m-k_i\) and preceding slope one,
even when its successor model is written on a finer parameter cover.

Localization also preserves the inherited primitive: with the
same compatible root of a complementary factor \(\theta\),
\[
(\theta^{1/d'}v')^{d'/d}=\theta^{1/d}v.
\]
This is an exact component identity. It does not authorize an
independent choice of a root of either powered equation.

\section{Finite holomorphic realization}
\label{sg:section}
\label{sc:relative-section}
\label{sc:construction-section}
\label{sp:source-comparison-section}

We now turn the finite tree of Section~\ref{sp:preparation} into a
family of homogeneous models. The construction is algebraic; the
plurisubharmonic minorant will only be constructed in the next section.

There are two distinct reasons for introducing roots. First, a
weighted polynomial is transformed into an ordinarily homogeneous
function. Second, near an exceptional direction, multiplication and
division by suitable powers place the first nonzero transverse term
on a nonzero line of a new cone. The higher transverse terms then
vanish to order greater than two along the line. In this way a single
ordinary degree of homogeneity can be used, while the different orders
of contact of the original germ are preserved in the coordinate map.

A third issue appears when several cones meet: equality of absolute
values of roots is not sufficient. Their complex phases determine
which scalar polynomial occurs on a common line. We keep the
simultaneous equations defining the roots throughout the induction.
The following elementary constructions will be used first at the
terminal vertices and then at the vertices preceding them.

All cones have the ordinary complex scalar action. A function of degree
$D$ satisfies $q(rZ)=r^Dq(Z)$ for $r>0$; no invariance under complex
rotations is implied. A distinguished line is a complex line endowed with a specified linear
scalar coordinate. A line in the ambient space may arise from several components and
several choices of roots. We distinguish these occurrences by the
normalized vector, the component and the phase in (D6). Identical
normalized vectors describe the same line, but do not imply identical
phases. We identify only occurrences with identical data.

We will use finite extensions of the meromorphic function fields
of irreducible components. The following elementary observation
specifies the analytic spaces used in passing from equations in these
fields to holomorphic functions. In particular, it is important to
impose the relations in a common field, rather than to choose roots
of each individual equation independently.

\begin{lemma}[Finite holomorphic adjunctions]
\label{sg:finite-adjunction}
Let $(X,x)$ be a reduced irreducible complex analytic germ, and let
$K$ be the fraction field of $\mathcal O_{X,x}$. Suppose that
$h_1,\ldots,h_s$ belong to a finite field extension of $K$ and are
integral over $\mathcal O_{X,x}$. After restriction to a neighborhood
of $x$, their simultaneous equations define a finite surjective
holomorphic map from a reduced complex space whose components all
dominate $X$. On this space the $h_j$ are holomorphic, and every
prescribed algebraic identity among them with holomorphic
coefficients holds. The assertion applies componentwise to reduced
spaces with finitely many irreducible components.
\end{lemma}
\begin{proof}
Put $A=\mathcal O_{X,x}$. If $h_j$ satisfies a monic equation of
degree $n_j$ over $A$, then the algebra $A[h_1,\ldots,h_s]$ is
generated as an $A$-module by the products $\prod_j h_j^{i_j}$,
$0\le i_j<n_j$. In particular it is finite over $A$. Here is a
local analytic construction of the corresponding space. Use the
monic equations as equations in $(X,u_1,\ldots,u_s)$, replacing
$h_j$ by $u_j$. The resulting analytic set is finite over a small
representative of $X$: its fibers are finite and the usual bound
for the roots of a monic polynomial gives uniform bounds for all
$u_j$ above a compact subset of $X$. Thus projection is proper.

The ideal of polynomial relations in $A[u_1,\ldots,u_s]$ is finitely
generated, since the analytic local ring $A$ is Noetherian. Adjoin
these finitely many equations to the monic equations. The generic
algebra is the field $K(h_1,\ldots,h_s)$; in characteristic zero
it is a finite separable extension of $K$. More explicitly, choose
a primitive element of this field, express it in the $h_j$, and
express the $h_j$ as polynomials in that element with coefficients
in $K$. Restrict to a dense open subset of the regular locus of the
base on which the coefficients of these expressions and of the monic
minimal polynomial are holomorphic, all the denominators are nonzero,
and the discriminant of the minimal polynomial does not vanish.
The excluded set is contained in a proper analytic subset of the base.
The implicit function theorem gives local holomorphic branches of
the primitive element over this open subset. The expressions for the
$h_j$ on these branches satisfy all the prescribed relations and thus
belong to the finite analytic set just constructed.

Retain the reduced union of the irreducible components dominating
the base, that is, those whose projection contains an open subset
of its regular locus. Such components exist because the local
branches just described project onto open subsets of the base.
There are only finitely many components after shrinking the germ,
by finiteness of the fibers and local finiteness of irreducible
components of analytic sets. Projection on each retained component
is proper. By the proper mapping theorem its image is analytic and,
since it contains a nonempty open subset of the irreducible base,
it is the entire base. This gives the desired finite surjective map.
Equivalently, one can take the finite analytic space associated with
the finite algebra and retain only its dominating components. On each component all the polynomial identities
hold by the identity theorem, after clearing denominators for
identities initially in the meromorphic field. The coordinate
functions $u_j$ are the desired holomorphic functions.
\end{proof}

We use this lemma also for a succession of adjunctions: a product
or quotient in a finite meromorphic extension may be adjoined as a
holomorphic function as soon as its monic equation has been proved.
Finite maps are stable under composition and finite fiber products.
In a fiber product we take its reduced structure and retain the
components dominating the base, imposing the indicated simultaneous
relations on these components. In particular, any compatible generic
choice extends to such a finite correspondence; a quotient with a
pole is not adjoined merely on the strength of its generic definition.

\subsection{Elementary homogeneous models}

\begin{lemma}[Transverse remainders]
\label{sg:laurent-extension}
Let
\[
 L(\xi,\zeta)=\sum_j a_j(\xi,\zeta)
                         \zeta^{p_j}\bar\zeta^{q_j},\qquad \zeta\ne0,
\]
be a finite sum, where the coefficients are $C^2$ across $\zeta=0$,
the exponents are integers, and $p_j+q_j\ge3$.
The zero extension is $C^2$ with zero
real transverse two-jet. On compact parameter sets,
\[
 |D_\xi^\alpha D_\zeta^\beta L|
 \le C|\zeta|^{\gamma-|\beta|},\qquad
 |\alpha|+|\beta|\le2,\qquad \gamma=\min_j(p_j+q_j).
\]
A $C^2$ extension of a plurisubharmonic function across a divisor
remains plurisubharmonic.
\end{lemma}
\begin{proof}
Write each Laurent monomial as
$r^{p_j+q_j}e^{i(p_j-q_j)\theta}$. A transverse derivative lowers its
radial order by at most one. The product rule gives the estimates, and
successive difference quotients identify the extended derivatives.
The final assertion follows from continuity of the Levi matrix.
\end{proof}

Suppose first that a weighted face has no further exceptional
directions. A monomial change of variables, together with a power
of the parameter, makes its degree of homogeneity ordinary. The
following construction arranges at the same time that the function
has a well-defined transverse two-jet at the added line $Y=0$.

\begin{lemma}[A terminal weighted function]
\label{sg:terminal-profile}
Let $Q(f,t)$ be a real mixed plurisubharmonic polynomial of weights
$(a,1)$ and degree $2M=2(ka+K)$, where $k\ge1$, $K\ge0$. Suppose
its highest transverse group is
\[
 P\bigl(f^{k/d_0}t^{K/d_0}\bigr),\qquad d_0=\gcd(k,K),
\]
with $d_0=k$ when $K=0$, and $P$ nonharmonic and subharmonic.
Assume $Q$ is nonharmonic on every finite weighted orbit. After
clearing rational exponents, choose $J$ with $JM>2$ and set
\[
 Y^{Jk}=t,\qquad X^{JM}=fY^{JK},\qquad D=2JkM.
 \label{sg:terminal-equations}\tag{T1}
\]
The plane function
\[
 q_J(X,Y)=Q(X^{JM}/Y^{JK},Y^{Jk}),\qquad Y\ne0,
 \tag{T2}
\]
extends $C^2$ and plurisubharmonically to $\C^2$, is real rational
off $Y=0$, and is nonharmonic on every nonzero complex line. On $Y=0$
it equals $P(X^{D/(2d_0)})$; the remainder has differentiated
transverse order at least three. The coordinate $Y$ vanishes precisely on that line
and has nonzero transverse differential. The source realization is
finite and integral, with fixed source functions
\[
 \begin{gathered}
 X^{D/2}=f^kt^K,\qquad Y^{D/2}=t^M,\\
 |X|^D+|Y|^D=|f|^{2k}|t|^{2K}+|t|^{2M}.
 \end{gathered}
 \tag{T3}
\]
Increasing $J$ realizes every positive integral multiple of the initial
degree without changing these source functions.
\end{lemma}
\begin{proof}
A monomial of transverse degree $j<2k$ has parameter degree $2M-aj$.
After (T2), its radial $Y$ order is
$kJ(2M-aj)-JKj=JM(2k-j)>2$.
Lemma~\ref{sg:laurent-extension} gives the stated remainder. The top
group is exactly the displayed polynomial in $X$. Holomorphic
pullback and continuity give plurisubharmonicity across $Y=0$;
homogeneity of degree $D>2$ gives the $C^2$ extension at the vertex.

A complex dilation induces
$(f,t)\mapsto(\zeta^{Jka}f,\zeta^{Jk}t)$. A complex line with $Y\ne0$
therefore maps to a nonexceptional weighted orbit, while the complex line
$Y=0$ carries the nonharmonic primitive composed with a nonconstant
monomial. Finally, (T1) is a sequence of monic adjunctions and gives
(T3), as well as the exact primitive equation
\[
 X^{D/(2d_0)}=f^{k/d_0}t^{K/d_0}.
\]
Both target coordinates vanish over $f=t=0$. When $K>0$, the energy
also vanishes on $t=0$; the relative model is used on a weighted neighborhood at the preceding slope,
in which $t\ne0$ away from the origin.
\end{proof}

For the ordinary construction, let $P$ be a nonzero real mixed
plurisubharmonic homogeneous polynomial of degree $2m$. Its exceptional
lines are $\ell_\alpha=0$, with first transverse degrees
$2k_\alpha$. Corollaries~\ref{sc:primitive-first-group} and
\ref{sc:full-transverse-inheritance} give a nonharmonic subharmonic
first primitive and strictly larger transverse degree for every later
group. The same calculation will apply to the particular rational
function $\widehat Q$ below, whose required expansions are verified
there.

For a face with exceptional lines the division by their defining
linear forms must be balanced by the choice of new coordinates. We
first describe the case of an ordinary homogeneous polynomial. The
same formulas will be applied to a weighted face after a monomial
change of variables.

\begin{lemma}[An ordinary root cone]
\label{sg:ordinary-root}
Suppose $\kappa=\sum_\alpha k_\alpha<m$ and put $h_*=m-\kappa$.
Choose linear coordinates so that every $\ell_\alpha$ has two nonzero
coefficients, and choose $M=Jm>2$. For each permitted phase tuple
$\nu=(\nu_\alpha)$ form
\[
 R_\alpha^M=\ell_\alpha(X_1^M,X_2^M),\qquad
 T_\alpha=\nu_\alpha R_\alpha,\qquad
 G=\prod_\alpha T_\alpha^{k_\alpha}.
 \tag{O1}
\]
The specified function
\[
 q_\nu(X,R,T)=P(X_1^M/G^J,X_2^M/G^J)
 \tag{O2}
\]
has degree $D=2Jmh_*$ and extends $C^2$ and plurisubharmonically
across the punctured exceptional divisors. Each component is smooth
off its vertex, and every nonzero complex line has a nonharmonic restriction.
At an exceptional divisor, the function and its first-group scalar
restriction have the same real transverse two-jet.

For integral corrected functions $a_\alpha$ with
$|a_\alpha|\le C\|z\|$, retain the finite source equations
\[
 \rho_j^M=z_j,\quad \sigma_\alpha^M=\ell_\alpha(z),\quad
 \xi_\alpha^M=a_\alpha,\quad
 \eta^{Jh_*}=\prod_\alpha\xi_\alpha^{Jk_\alpha},\qquad
 (X,R,T)=\eta(\rho,\sigma,\xi).
 \tag{O3}
\]
Writing $H_a=\prod_\alpha a_\alpha^{k_\alpha}$, one has
\[
 \begin{gathered}
 G^J=\eta^M,\qquad
 X_j^{D/2}=H_a z_j^{h_*},\quad
 R_\alpha^{D/2}=H_a\ell_\alpha(z)^{h_*},\quad
 T_\alpha^{D/2}=H_a a_\alpha^{h_*},\\
 \|(X,R,T)\|^D\asymp |H_a|^2\|z\|^{2h_*}.
 \end{gathered}
 \tag{O4}
\]
The source points need not lie on a fixed cone (O1); those
cones describe their homogeneous limits.
\end{lemma}
\begin{proof}
At a nonzero point, at most one $R_\alpha$ vanishes. If it does,
both $X_1,X_2$ are nonzero and its equation has a nonzero derivative
in the $X$ variables. All other equations have separate nonzero
$R$ derivatives. This proves smoothness; a phase graph is linearly
isomorphic to the uncorrected base.

Near the divisor of index $\alpha$, take $R_\alpha$ as transverse
coordinate and a nonvanishing complementary scalar as parameter.
A group of transverse degree $j$ in $P$ has radial order
$M(j-2k_\alpha)$ after (O2). The first group has order zero;
its remaining units depend on $R_\alpha$ through $R_\alpha^M$.
Its difference from the scalar restriction therefore has differentiated
order $M>2$, as do all later groups. Lemma~\ref{sg:laurent-extension}
gives the extension and the two-jet assertion. Positivity follows by
holomorphic pullback and continuity. Complex dilation multiplies the
arguments of $P$ by $\zeta^{Jh_*}$, so nonharmonicity follows from
the nonexceptional complex lines of $P$ and its first primitives on the divisors.

The monic equations in (O3) give $G^J=\eta^{Jm}$ and
$\eta^{Jmh_*}=H_a$, proving all powers in (O4). The two $\rho$
coordinates give the lower norm bound, and
$|\sigma_\alpha|+|\xi_\alpha|\le C\|z\|^{1/M}$ gives the upper
bound. All target coordinates tend to zero over the origin. If there
are no exceptional factors, $\eta^{Jm}=1$; this auxiliary root need
not vanish, but $X_j=\eta\rho_j$ still does.
\end{proof}

For the final ordinary root, let $t$ be the linear form fixed before
the relative successors are constructed, nonzero on every exceptional
line. The auxiliary axes for (O1) are chosen distinct from all the
exceptional lines and from $t=0$. This is possible since only finitely
many lines must be avoided. With this choice, adjoin
\[
 C^M=t'=t(X_1^M,X_2^M).
 \tag{O5}
\]
Its divisor is simple and disjoint from the exceptional divisors, so
the enlarged cone is still smooth off zero. Its fixed source function
is $C^{D/2}=H_a t^{h_*}$. For the $i$th successor put
$K_i=m-k_i$ and $d_i=\gcd(k_i,K_i)$. Near its punctured divisor,
\begin{align}
 v_i&=\frac{(t')^{K_i/d_i}}
                  {\prod_{j\ne i}T_j^{Mk_j/d_i}},&
 \theta_i&=\gamma_i^{-1}
                  \frac{\prod_{j\ne i}T_j^{Mk_j}}
                       {(t')^{\kappa-k_i}}.
 \tag{O6}
\end{align}
Here $\gamma_i\ne0$ normalizes the successor localization. The denominators
are nonzero on that divisor, and substitution of (O3) gives
\[
 v_i=a_i^{k_i/d_i}t^{K_i/d_i},\qquad
 \theta_i v_i^{d_i}=\gamma_i^{-1}(t')^{h_*}
                         =\gamma_i^{-1}C^{D/2}.
 \tag{O7}
\]
These are identities for the primitive itself. The first primitive in
the original uncorrected variable has the additional coherent factor
$\zeta_i^{-k_i/d_i}$, where $\zeta_i=\nu_i^M$, retained in the
function. We use $\ell_i=f-c_it$ in the common linear coordinates
$(f,t)$; in particular this normalization is used both in (O3)
and in the corrected function $g_i$ of the successor. At the $i$th
nonzero divisor, $t'=C^M$ is nonzero and the two linear forms
$t,\ell_i$ are independent. The equations
\[
 t(X_1^M,X_2^M)=C^M,\qquad
 \ell_i(X_1^M,X_2^M)=R_i^M
\]
express $X_1^M,X_2^M$ linearly in $C^M,R_i^M$. All nonzero
root coordinates are therefore holomorphic functions of $C$ and
$R_i^M$ locally, with their chosen branches. Consequently the
first primitive in (O6) differs from its restriction in $C$ by a
term of differentiated transverse order at least $M>2$. This
proves the two-jet assertion with the actual retained scalar $C$,
not just with an arbitrary scalar on the divisor.

\subsection{Weighted faces with residual degree}

When the sum of the exceptional half-orders is strictly smaller than
the degree parameter $k$, the remaining positive integer $h$ supplies
the degree for an ordinary root model. The purpose of (W1)--(W14)
is to describe both this model and its relation to the corrected
factors at the successor vertices.

\begin{theorem}[A nonsaturated weighted root]
\label{sg:weighted-root}
Let $Q(s,t)$ be a complete mixed plurisubharmonic face of weights
$(a,1)$ and degree $2M_0=2(ka+K)$. Its top transverse group is
\[
 U\bigl(s^{k/d_0}t^{K/d_0}\bigr),\qquad d_0=\gcd(k,K),
\]
and its distinct finite exceptional graphs $s=c_it^a$ have half-orders
$e_i<k$ and first groups
\[
 P_i\bigl(f_i^{e_i/d_i}t^{B_i/d_i}\bigr),\quad
 f_i=s-c_it^a,\quad B_i=M_0-ae_i,\quad d_i=\gcd(e_i,B_i).
\]
Assume $0<\lambda=\sum_i e_i<k$ and put $h=k-\lambda$.
Use the local parameter and center fixed in
Lemma~\ref{sp:finite-continuation}, so that $a$ and $p_0=K/k$ are
integers and every $c_i\ne0$. The parameter covers on which the
centers in (W4) below are holomorphic have also been specified by
that construction. Write these
covers over the present parameter as $t=\tau_{i\alpha}^{q_{i\alpha}}$,
with $q_{i\alpha}=1$ when no parameter cover is needed. Choose $L_0$
sufficiently large, divisible by every $q_{i\alpha}$ and subject to
the divisibility requirements below, and put
\[
 \mathfrak n=L_0(a+p_0),\quad m=k\mathfrak n,\quad D_0=2kh\mathfrak n^2,\qquad
 \widehat Q(X,Y)=Q(X^{\mathfrak n}/Y^{L_0p_0},Y^{L_0}).
 \tag{W1}
\]
Require $\mathfrak n>2$ and divisibility by every $e_i$ and $d_i$;
also clear the exponents in the primitive equations below.
Let $\ell_{ij}(X,Y)=X-\zeta_{ij}Y$, with
$\prod_j\ell_{ij}=X^{\mathfrak n}-c_iY^{\mathfrak n}$. For every $J\ge1$, set $M=Jm$ and
form
\[
 R_{ij}^M=\ell_{ij}(A^M,C^M),\qquad
 T_{ij}=\nu_{ij}R_{ij},\qquad G_0=\prod_{i,j}T_{ij}^{e_i}.
 \tag{W2}
\]
The specified functions
\[
 q_\nu=\widehat Q(A^M/G_0^J,C^M/G_0^J)
 \tag{W3}
\]
have degree $D=JD_0$, are $C^2$ and plurisubharmonic on smooth
punctured cones, and are nonharmonic on every nonzero complex line. At parent
infinity $C=0$ and at every finite divisor, their remainders have zero
transverse two-jet in the retained scalar coordinate.
Outside those complex lines the functions are real rational functions. Their
continuous extensions and derivatives through order two are
semialgebraic.

Suppose the corrected functions at the successor vertices have presentations
\[
 g_i^{r_i}=\prod_\alpha(s-\phi_{i\alpha}(t))^{m_{i\alpha}},
 \qquad \sum_\alpha m_{i\alpha}=r_i,\qquad
 \phi_{i\alpha}(t)=c_it^a+o(t^a).
 \tag{W4}
\]
Here $r_i$ and $m_{i\alpha}$ are positive integers. Each center
$\phi_{i\alpha}$ is holomorphic on its specified parameter cover;
the notation in (W4) denotes its pullback to the finite fiber product
of these covers. Its stated leading term is with respect to the
parameter $t$. All the equations below are imposed on the same
components of this fiber product.
The coordinates are realized on a finite holomorphic correspondence. With
$H=\prod_i g_i^{e_i}$, its exact distinguished powers are
\[
 A^{D/2}=s^hHt^K,\qquad C^{D/2}=Ht^{K+ah}.
 \tag{W5}
\]
For the ordinary coordinate vector $V=(A,C,R,T)$,
\[
 \|V\|^D\asymp E_Q,
 \qquad E_Q=|t|^{2K}|H|^2(|s|^2+|t|^{2a})^h.
 \tag{W6}
\]
\end{theorem}
\begin{proof}
We first justify the use of the ordinary root construction for the
function $\widehat Q$, which is in general rational rather than
polynomial. Put $M_0=ka+K$ as in the statement. A monomial in $Q$
of total transverse degree $j$ and total parameter degree $l$ has
$aj+l=2M_0$. Under (W1) its total radial order in $Y$ is
\[
 L_0(l-p_0j)=\mathfrak n(2k-j).
\]
There are no groups with $j>2k$. For $j<2k$ this order is at least
$\mathfrak n>2$. Lemma~\ref{sg:laurent-extension} applies to these
Laurent monomials, and the top group is exactly
$U(X^{\mathfrak n k/d_0})$. The resulting extension through $Y=0$
is $C^2$ and plurisubharmonic, with this nonharmonic restriction to
the axis. Moreover, $\widehat Q$ is ordinarily homogeneous of
degree $2k\mathfrak n$: dilation by $\xi$ in $(X,Y)$ sends
$(s,t)$ to $(\xi^{L_0a}s,\xi^{L_0}t)$. The same homogeneity and
the $C^2$ bounds on the unit link give the extension at the origin.
On the complement of $Y=0$ the finite exceptional lines are precisely
the lifts $X=\zeta_{ij}Y$, with the indicated half-orders $e_i$.
Indeed, the substitution is locally biholomorphic at nonzero points
of these lines, since both $X$ and $Y$ are nonzero. Its restriction
to an ordinary complex line parametrizes the associated weighted
orbit, by a nonconstant power of the line parameter.

The geometry of (W2) is that of (O1), with $m=k\mathfrak n$,
$\kappa=\lambda\mathfrak n$, and $h_*=h\mathfrak n$. At any nonzero
point at most one $R_{ij}$ vanishes. At a vanishing $R_{ij}$ the two
coordinates $A,C$ are nonzero, and the corresponding equation has
nonzero derivative in $A$; the other equations have separate
nonvanishing derivatives in their respective $R$ coordinates.
Consequently every irreducible component is smooth off the vertex.
The coordinates $T_{ij}$ are obtained by fixed linear multipliers,
so adjoining them does not change this assertion. The algebra of the
ordinary construction yields (W3), but its regularity must be checked
for the present rational function, as follows.

Near $C=0$, every $T_{ij}/A$ is an analytic unit in $(C/A)^M$.
The top primitive argument
\[
 V_0=(A^M/G_0^J)^{\mathfrak n k/d_0}
 \tag{W7}
\]
therefore differs from its restriction in the scalar $A$ by a term
of differentiated order $M>2$. The lower groups have radial $C$
order $M\mathfrak n(2k-j)>2$ for $j<2k$, since $G_0$ is nonzero
there. The Laurent remainder lemma gives the $C^2$ extension.

At a finite divisor use the local coordinates $(C,R_{ij_0})$,
where $R_{ij_0}$ is the unique vanishing root coordinate. In this
chart $C$ and every complementary factor are units. Substitution
of (W1)--(W3), on the complement of the divisor, gives the exact
identities for the arguments of $Q$:
\[
 t=\frac{C^{ML_0}}{G_0^{JL_0}},\qquad
 f_i=s-c_it^a=
 \frac{\prod_j R_{ij}^{M}}
      {G_0^{JL_0a}C^{ML_0p_0}}.
\]
Here $G_0$ has transverse order $e_i$, and $M=JL_0M_0$.
For a monomial of transverse degree $j$ and parameter degree $l$
in the expansion of $Q$ in $(f_i,t)$, the resulting transverse order is
\[
 Mj-JL_0e_i(aj+l)=M(j-2e_i).
\]
Weight-preserving translation preserves the relation $aj+l=2M_0$.
The first group has $j=2e_i$, and all subsequent groups have $j>2e_i$
by Corollary~\ref{sc:full-transverse-inheritance}. In these later
groups the remaining factors are analytic units or smooth functions
of them. Even if individual holomorphic and antiholomorphic powers
of $R_{ij_0}$ are negative, their sum is at least $M>2$;
Lemma~\ref{sg:laurent-extension} therefore gives a $C^2$ zero
extension with zero transverse two-jet for all these groups.

For the first group retain the holomorphic primitive
\[
 v_i=\frac{C^{M\mathfrak n(k-e_i)/d_i}}
            {\prod_{\ell\ne i}\prod_jT_{\ell j}^{Me_\ell/d_i}}.
 \tag{W8}
\]
To check its phase, let $\zeta_i=\prod_j\nu_{ij}^M$.
The identity $\prod_j R_{ij}^M=\zeta_i^{-1}\prod_j T_{ij}^M$
and $ae_i+B_i=M_0$ give
\begin{align*}
 f_i^{e_i/d_i}t^{B_i/d_i}
 &=\zeta_i^{-e_i/d_i}
   \frac{\prod_j T_{ij}^{Me_i/d_i}\,
       C^{ML_0(B_i-p_0e_i)/d_i}}{G_0^{M/d_i}}\\
 &=\zeta_i^{-e_i/d_i}v_i,
\end{align*}
where $L_0(B_i-p_0e_i)=\mathfrak n(k-e_i)$.
Thus the first group is exactly $P_i(\zeta_i^{-e_i/d_i}v_i)$,
not just a function of the modulus of this primitive. The cone
relations express all the complementary coordinates analytically
in $C$ and $R_{ij_0}^M$, using their nonzero branches. Homogeneity
and the nonvanishing denominators in (W8) then give
\[
 v_i=\chi C^{D/(2d_i)}+O(R_{ij_0}^M),\qquad \chi\ne0,
 \tag{W9}
\]
with the corresponding differentiated estimates through order two
on compact subsets of the chart. This proves the claimed remainder
at every finite divisor. Together with the calculation at $C=0$,
it gives a $C^2$ extension on the entire punctured cone. Its Levi
form is nonnegative there by holomorphic pullback on the dense open
set and continuity. No polynomial hypothesis on $\widehat Q$ has
been used in this application of the ordinary root equations.
Under complex dilation the original arguments change by
\[
 (s,t)\longmapsto
       (\xi^{Jh\mathfrak n L_0a}s,\xi^{Jh\mathfrak n L_0}t).
 \tag{W10}
\]
This proves ordinary homogeneity of degree
$2M_0Jh\mathfrak n L_0=2Jkh\mathfrak n^2=D$. Nonexceptional
complex lines map to nonexceptional weighted orbits by nonconstant
monomials; the divisor restrictions and the restriction at infinity
are the nonharmonic primitives composed with nonconstant monomials.
Continuity at the vertex follows from homogeneity and boundedness on
the compact unit link.
The rational formulas and the continuous extensions of their first
two derivatives have semialgebraic graphs, by taking the closures
of those graphs off the marked divisors.

For the source, take $X^{\mathfrak n}=st^{p_0}$ and $Y^{L_0}=t$.
We first verify the factorization on the simultaneous parameter covers.
Since $q_{i\alpha}\mid L_0$, on each component of the reduced fiber
product dominating the $(s,t)$-neighborhood the relation
$\tau_{i\alpha}^{q_{i\alpha}}=Y^{L_0}$ gives
\[
 \tau_{i\alpha}=\omega_{i\alpha}Y^{L_0/q_{i\alpha}},
 \qquad \omega_{i\alpha}^{q_{i\alpha}}=1.
\]
Indeed, the quotient on $Y\ne0$ has values in a finite set and is
constant on each irreducible component. The equality extends over
$Y=0$ by continuity. The constants for distinct covers are chosen
subject to the component equations already imposed, not independently
of them. On such a component the center in (W4) is a holomorphic
function of $Y$ of the form
\[
 \phi_{i\alpha}(Y)=c_iY^{L_0a}u_{i\alpha}(Y),
 \qquad u_{i\alpha}(0)=1.
\]
The quotient extends holomorphically at zero by the leading-term
condition in (W4). Choose the unique holomorphic germ
$u_{i\alpha}^{1/\mathfrak n}$ having value $1$ at zero. Since
$\mathfrak n=L_0(a+p_0)$, we have the exact factorization
\[
 \begin{aligned}
 X^{\mathfrak n}-t^{p_0}\phi_{i\alpha}
  &=X^{\mathfrak n}-c_iY^{\mathfrak n}u_{i\alpha}(Y)\\
  &=\prod_{j=1}^{\mathfrak n}q_{i\alpha j}(X,Y),\\
 q_{i\alpha j}(X,Y)
  &=X-\zeta_{ij}Y u_{i\alpha}(Y)^{1/\mathfrak n},
 \end{aligned}
\]
where the $\zeta_{ij}$ are precisely the roots of $\zeta^{\mathfrak n}=c_i$
used in (W2). In particular $q_{i\alpha j}$ has first homogeneous
term $\ell_{ij}$. This argument applies on every dominating component,
including those with different phases of the parameter. Adjoin
\[
 a_{ij}^{r_i}=\prod_\alpha q_{i\alpha j}^{m_{i\alpha}},
 \qquad \prod_j a_{ij}=t^{p_0}g_i.
 \tag{W11}
\]
The $r_i$-th power of the product on the left of the second
equation in (W11) equals that of $t^{p_0}g_i$, by (W4) and the
factorization just proved. On the complement of the zero sets,
choose roots in the first equations and multiply one of them by
an $r_i$-th root of unity to obtain the prescribed product. Thus
the simultaneous equations have solutions over every point of this
open set. Over the generic meromorphic field all these roots can therefore
be chosen in one finite extension, with the required product.
Lemma~\ref{sg:finite-adjunction} applies because each $a_{ij}$ has
its displayed monic equation. The resulting reduced finite
correspondence dominates each prescribed source component, and the
product identity holds on it even at a zero of a factor. In particular
no further independent choice of a parameter phase is required.
Choose
\[
 \begin{gathered}
 \xi_{ij}^M=a_{ij},\qquad \sigma_{ij}^M=\ell_{ij}(X,Y),\qquad
 \eta^{Jh\mathfrak n}=\prod_{i,j}\xi_{ij}^{Je_i},\\
 A=\eta X^{1/M},\quad C=\eta Y^{1/M},\quad
 R_{ij}=\eta\sigma_{ij},\quad T_{ij}=\eta\xi_{ij}.
 \end{gathered}
 \tag{W12}
\]
These are monic adjunctions and products. They give $G_0^J=\eta^M$
and (W5). The primitive in (W8) is exact. Indeed, substitution gives
\[
 v_i=\eta^{M\mathfrak n h/d_i}
       \frac{(Y^{1/M})^{M\mathfrak n(k-e_i)/d_i}}
            {\prod_{\ell\ne i,j}\xi_{\ell j}^{Me_\ell/d_i}}.
\]
Since $m/d_i$ is integral, the equation for $\eta$ cancels all
inactive factors and leaves
\[
 v_i=\prod_j a_{ij}^{e_i/d_i}\;Y^{\mathfrak n(k-e_i)/d_i}
     =g_i^{e_i/d_i}t^{B_i/d_i}.
\]
Here $\prod_j a_{ij}=t^{p_0}g_i$ and
$L_0(B_i-p_0e_i)=\mathfrak n(k-e_i)$. Thus this calculation retains the
primitive itself, including its phase.

For clarity, the norm calculation uses both the upper and lower
bounds for the complete vector. The holomorphic factorizations in
(W11) imply $|a_{ij}|\le C(|X|+|Y|)$ on each specified cover.
The same bound holds for $\ell_{ij}$. By (W12) the two coordinates
$A,C$ give a lower norm bound, and the roots of these bounded
functions give an upper one. Thus
\[
 \|V\|^D\asymp |\eta|^D(|X|^2+|Y|^2)^{D/(2M)}
 =\left|\prod_{i,j}a_{ij}^{e_i}\right|^2(|X|^2+|Y|^2)^{h\mathfrak n},
\]
using $\eta^{D/2}=\prod_{i,j}a_{ij}^{e_i}$ and $D/(2M)=h\mathfrak n$.
Now $\prod a_{ij}^{e_i}=t^{p_0\lambda}H$ and
$(|X|^2+|Y|^2)^{\mathfrak n}\asymp |t|^{2p_0}(|s|^2+|t|^{2a})$.
This proves (W6).
\end{proof}

The complementary factor is
\[
 \theta_i=\gamma_i^{-1}
       \frac{\prod_{\ell\ne i}\prod_jT_{\ell j}^{Me_\ell}}
                    {C^{M\mathfrak n(\lambda-e_i)}}.
 \tag{W13}
\]
It is holomorphic near its selected divisor and equals the actual
source function $\gamma_i^{-1}(H/g_i^{e_i})t^{K+ah-B_i}$ there.
Together with (W8), it satisfies
\[
 \theta_i v_i^{d_i}=\gamma_i^{-1}C^{D/2}.
 \tag{W14}
\]
The complementary coordinates therefore fix the successor's primitive
and complementary factor, including their phases. These two functions are used
near their own divisor; their product in (W14) is global.

\subsection{The distinguished line and the degree of homogeneity}

The coordinate $A$ in (W2) parametrizes the distinguished line
seen from the preceding vertex. Its primitive equation and the
restriction of the function to that line must agree at the degree
chosen for the whole tree.

\begin{lemma}[Phase components and their distinguished lines]
\label{sg:paired-phases}
In (W2), write $\alpha=(i,j)$ and
$\ell_\alpha(X,Y)=X-\zeta_\alpha Y$. Two distinct phase graphs
can meet away from zero only where one $R_\alpha$ vanishes; their
phase constants agree at every other index. Their intrinsic
transverse directions there are distinct. Their complementary
primitive and the associated factor (W8), (W13) agree, whereas the specified
first-group polynomial retains the phase of the selected
successor.

Near such a complex line, $C$ is a nonzero linear scalar coordinate and
$R_\alpha$ is an intrinsic transverse parameter. The function differs
from its restriction in $C$ by a remainder whose differentiated
transverse order is greater than two. At every line towards the preceding vertex $C=0$,
$A$ is a nonzero linear scalar coordinate, $C$ has nonzero transverse
differential, and the same remainder assertion holds in $A$.
The entire coordinate vector on each complex line is retained.
\end{lemma}
\begin{proof}
At a nonzero point of the uncorrected cone at most one $R_\alpha$
vanishes. All nonvanishing pairs $T_\beta=\nu_\beta R_\beta$
determine their phase constants. Thus an intersection of distinct
phase graphs lies on one of the marked divisors, and their only
possibly different phase is $\nu_\alpha$. On that divisor the
coordinates $A,C$ are nonzero. Solving
\[
 A^M=\zeta_\alpha C^M+R_\alpha^M
\]
expresses $A$ and all complementary coordinates as holomorphic
functions of $C$ and $R_\alpha^M$. The intrinsic transverse vector
has entries $1,\nu_\alpha$ in the pair $(R_\alpha,T_\alpha)$
and zero in the complementary entries. Distinct phase constants
therefore give distinct transverse directions.

The expressions (W8), (W13) contain only $C$ and coordinates
belonging to successors other than $i$. They are unchanged
at this intersection. Formula (W9) identifies the first primitive
with a fixed constant times $C^{D/(2d_i)}$ up to differentiated
order $M>2$; the later groups have still higher transverse order.
This proves the assertion on the distinguished finite line. The active phase in
$P_i(\zeta_i^{-e_i/d_i}v_i)$ is retained, and will be identified
with the successor's entire nontransverse vector when the successor is attached.

At $C=0$, all $R_\alpha$ and $T_\alpha$ are nonzero. Locally
\[
 R_\alpha=A\,\omega_\alpha
       \bigl(1-\zeta_\alpha(C/A)^M\bigr)^{1/M},
 \qquad \omega_\alpha^M=1.
\]
All these functions have constant ratios to $A$ up to transverse
order $M$. The coordinate $C$ is free and detects the transverse
direction. Formula (W7) and the higher-order terms established in
the weighted-root proof give the required remainder with its derivative estimates
in the scalar $A$. Every phase graph is a linear graph over its
whole uncorrected base; copies with identical constants and function
are identified.
\end{proof}

\begin{lemma}[The outgoing scalar of a weighted root]
\label{sg:common-degree}
Choose the parameters of (W1) and the degree $D=JD_0$, with
$2d_0\mid D$. For the root constructed in (W11)--(W12) there is,
on a finite extension, a corrected function $g$ with the exact identities
\begin{equation}
 \begin{gathered}
 g^k=s^hH,\qquad
 A^{D/2}=g^kt^K=s^hHt^K,\qquad
 C^{D/2}=Ht^{K+ah},\\
 A^{D/(2d_0)}=g^{k/d_0}t^{K/d_0}.
 \end{gathered}
 \tag{W15}\label{sg:fixed-g-reconstruction}
\end{equation}
The corrected function has a product presentation of the form (S1)
at every preceding slope $b<a$. The scalar $z=A$ and the remaining
coordinates satisfy the outgoing estimates (W19). On each outgoing
complex line the nontransverse ratios determine the scalar polynomial and a
finite set of compatible phases. This set contains every phase
arising on the corresponding source sequences.
\end{lemma}
\begin{proof}
On the generic source the quotient
$u=A^{D/(2d_0)}/t^{K/d_0}$ satisfies $u^{d_0}=s^hH$ by (W5).
It is therefore integral. Adjoin $u$ and a root $g$ of
$g^{k/d_0}=u$, retaining the simultaneous equations on the finite
dominating closure of the graph. They give (W15) everywhere. If $r$
clears all the product presentations of the successors, then
\[
 g^{kr}=s^{hr}\prod_i(g_i^r)^{e_i}.
\]
The sum of the factor multiplicities is $kr$, and every factor
center has order greater than $b$. This is (S1); on undoing the
centerings the factors are transported by Lemma~\ref{sc:parameter-transport}.

Raising the coordinates in (W12) to $D/2=Mh\mathfrak n$ gives,
with $\alpha=(i,j)$,
\begin{equation}
 \begin{aligned}
 F_A&=s^hHt^K,& F_C&=Ht^{K+ah},\\
 F_{R_\alpha}&=\Bigl(\prod_\beta a_\beta^{e_\beta}\Bigr)
                     \ell_\alpha(X,Y)^{h\mathfrak n},&
 F_{T_\alpha}&=\Bigl(\prod_\beta a_\beta^{e_\beta}\Bigr)
                     a_\alpha^{h\mathfrak n}.
 \end{aligned}
 \tag{W16}\label{sg:reconstruction-powers}
\end{equation}
Here $F_x=x^{D/2}$. Indeed,
$\eta^{D/2}=\prod_\beta a_\beta^{e_\beta}$ follows from the
single equation for $\eta$ in (W12). All the equations (W8) and
(W13) for the successors were already obtained at this degree,
so the adjunction of $g$ introduces no new choice of their
primitive roots.

\emph{Outgoing values.}
On a complex line $C=0$, write
$R_{ij}=\omega_{ij}A$ and
$T_{ij}=\nu_{ij}\omega_{ij}A$, with $\omega_{ij}^M=1$.
The primitive argument (W7) is
\begin{equation}
 \begin{gathered}
 (A^M/G_0^J)^{\mathfrak n k/d_0}
      =\kappa\,A^{D/(2d_0)},\\
 \kappa=\prod_{i,j}
       (T_{ij}/A)^{-Je_i \mathfrak n k/d_0}.
 \end{gathered}
 \tag{W18}\label{sg:outgoing-separator}
\end{equation}
The full nontransverse vector divided by $A$ therefore determines
$\kappa$ and the specified restriction $U(\kappa v)$ in
$v=A^{D/(2d_0)}$. This is an assertion on each entire retained
complex line, without an attainability assumption. For each normalized geometric outgoing vector retain every label
$\zeta$ with
\begin{equation}
 \zeta^{k/d_0}=\kappa^{-1}.
 \tag{W18a}\label{sg:outgoing-phase-labels}
\end{equation}
These labels are finite and nonempty. To see their compatibility
with the corrected product, put
$c_*=\prod_{i,j}(T_{ij}/A)^{e_i}$ on the complex line. Then
$\kappa=c_*^{-J\mathfrak n k/d_0}$ and $\zeta_* = c_*^{J\mathfrak n}$ is one
solution. Since $(R_{ij}/A)^M=1$,
\[
 \zeta_*^k=\prod_{i,j}(\nu_{ij}^M)^{e_i}.
\]
The same $k$th power holds for every label in
\eqref{sg:outgoing-phase-labels}. If $r$ clears the successor product
presentations, their permitted phases have $r$th power one, so
$\zeta^{kr}=1$ for every such label. All these labels give exactly
the same scalar polynomial $U(\zeta^{-k/d_0}v)$. On actual source
occurrences (W12) makes the left side of (W18) equal to
$s^{k/d_0}t^{K/d_0}$. Dividing by the exact outgoing primitive in
(W15) proves that every subsequential exterior phase $\lim g/s$
is one of the retained labels. Hence the correct phase is retained
even when it cannot be recovered uniquely from the geometric vector.

\emph{Cleared source estimates.}
Fix $0<b<a$ and put $r_b=\max(|s|^{1/b},|t|)$.
On a fixed finite parameter cover factor $t^{p_0/\mathfrak n}$ from each
corrected or uncorrected lifted linear factor. The remaining
factor is bounded by $Cr_b^{b/\mathfrak n}$: for the uncorrected factors
this follows from $X=t^{p_0/\mathfrak n}s^{1/\mathfrak n}$ and
$Y=t^{p_0/\mathfrak n}t^{a/\mathfrak n}$, and for the corrected factors it follows
from their product presentations in (W11). The divided corrected
factors have their own monic equations, so these are holomorphic
factorizations on a finite extension. Substitution in (W16) gives
\begin{equation}
 \begin{gathered}
 F_x=t^KB_x,\qquad |B_x|\le Cr_b^{kb}
           \quad(x=A,R_\alpha,T_\alpha),\\
 F_C=t^{K+\epsilon_C}H,\qquad |H|\le Cr_b^{\lambda b},\qquad
 \epsilon_C=ah,\quad
 \mu_C=kb+K+h(a-b),\\
 \mu_C-K-\epsilon_C=\lambda b\ge0,
 \qquad \mu_C-(kb+K)=h(a-b)>0.
 \end{gathered}
 \tag{W19}
\end{equation}
Removing any parameter power $t^u$, $0\le u\le K$, leaves
nonnegative powers in these same cleared presentations.

On each old exterior $|s|\ge\varepsilon|t|^b$, shrinking the
neighborhood gives $|s|/|t|^a\to\infty$ uniformly. The corrected
factors satisfy $|g_i|\asymp|s|$, and
\[
 E_Q\asymp |s^hHt^K|^2=|g^kt^K|^2.
\]
The norm estimate (W6) therefore gives the required exterior bound
for every nontransverse coordinate. No such bound relative to $|g^kt^K|^2$
is asserted on the inner nonexceptional scale, where $s$ may vanish.
The full root energy there is still
\[
 E_Q\asymp |A|^D+|C|^D.
\]
Finally, Lemma~\ref{sg:paired-phases} gives the nonvanishing
transverse differential of $C$ at lines towards the preceding vertex and the stated
remainder with its derivative estimates. The nontransverse vectors on those complex lines
are fixed multiples of $A$, as required.
\end{proof}

\subsection{Limits of normalized coordinates}

The points of the finite correspondence do not in general lie on
the limiting algebraic cones. What matters is their direction in the
new coordinates as they approach the origin, together with the value
of the defining polynomial divided by the corresponding homogeneous
scale.

\begin{lemma}[Normalized limits and dense subsets]
\label{sc:normalized-limit-lemma}
Let $q$ be positively homogeneous of degree $D>0$ on a cone $X$,
and let $T$ be a complex linear map whose restriction to $X$ is
injective. Give $T(X)$ the function $q_T=q\circ(T|_X)^{-1}$. Suppose $r_j>0$, $y\in X$ with
$\|y\|=1$, and
\[
 F_j/r_j\longrightarrow Ty,\qquad
 \liminf_j A_j/r_j^D\ge q(y),\qquad A_j\in\R.
\]
Then, with $d=\|Ty\|>0$,
\[
 F_j/\|F_j\|\longrightarrow Ty/d,\qquad
 \liminf_j A_j/\|F_j\|^D\ge q_T(Ty/d).
\]

Let, in addition, $F$ and $A$ be continuous on a finite correspondence,
and suppose $F\ne0$ on the punctured region under consideration.
To establish a normalized-limit assertion of this form it suffices to do
so on a dense subset of that region. In using this assertion one
may preserve any finite list of specified limits of continuous
functions on that region, including ratios with a nonzero
denominator.
\end{lemma}
\begin{proof}
Put $d_j=\|F_j\|/r_j$. Then $d_j\to d$, and for every $\eta>0$
one eventually has
\[
 A_j/\|F_j\|^D\ge d_j^{-D}(q(y)-\eta).
\]
Pass to the lower limit and let $\eta\downarrow0$. This gives the
claim by homogeneity, regardless of the sign of $q(y)$.

For the second assertion let $p_j$ be any sequence in the punctured
region. Both $F/\|F\|$ and $A/\|F\|^D$ are continuous at $p_j$.
In local embeddings of the complex space choose points $p_j'$ of
the dense subset so close to $p_j$ that their normalized vectors
and normalized values differ by less than $1/j$ and their base
points differ by less than $1/j$. If an approach condition is
being used, also require each of its continuous quantities to
differ by less than $1/j$ (in a metric on its range, for example
the spherical metric for a projective ratio). The continuity of
these quantities makes the choice possible. The new sequence
has the required approach conditions, and every normalized limit
and lower-limit inequality obtained along a subsequence of it
holds along the corresponding original subsequence. For an
entry region specified by a strict asymptotic inequality, work
in its interior, which contains all sufficiently late terms.
No approximation at a zero of $F$ is asserted.
\end{proof}

\begin{lemma}[Approximation by a phase component]
\label{sg:phase-shadow}
Use (O1)--(O4). On a closed projective set separated from the
exceptional lines, suppose $a_\alpha/\ell_\alpha\to\zeta_\alpha$
uniformly, with finitely many permitted phases. Choose coherent
$\nu_\alpha^M=\zeta_\alpha$, passing to a subsequence as needed.
For the actual vector $V=(X,R,T)$ put $V_\nu=(X,R,\nu R)$.
Then
\[
 \begin{gathered}
 \|V-V_\nu\|=o(\|V\|),\qquad q_\nu(V_\nu)=P(\tau z),\\
 \tau=\prod_\alpha
   \left(\frac{\xi_\alpha}{\nu_\alpha\sigma_\alpha}\right)^{Jk_\alpha}
          \longrightarrow1,
 \end{gathered}
 \tag{L1}
\]
and
\[
 q_\nu(V_\nu)-P(z)=o(E_0),\qquad
 E_0=\left|\prod_\alpha a_\alpha^{k_\alpha}\right|^2
                                      \|z\|^{2h_*}.
 \tag{L2}
\]
The specified value assertion holds with the full ordinary coordinate
vector, including the complementary coordinate (O5) when it is used.

For a weighted root it applies on bounded closed sets of $s/t^a$
separated from the exceptional coefficients, where
$E_0\asymp E_Q\asymp|t|^{2M_0}$, and at the direction at infinity
$|s|/|t|^a\to\infty$, where $E_Q\asymp|s|^{2k}|t|^{2K}$.
Any one-sided source estimate
$\liminf(A-P)/E_0\ge0$ gives the corresponding lower normalized
value inequality in the same full norm.
\end{lemma}
\begin{proof}
The denominators in (L1) are nonzero on the selected projective set.
The coherent ratios tend to one, giving its vector estimate by (O4).
For $G_\nu=\prod(\nu_\alpha R_\alpha)^{k_\alpha}$,
\[
 \frac{X_j^M}{G_\nu^J}
 =\frac{\eta^{J(m-\kappa)}}
        {\prod(\nu_\alpha\sigma_\alpha)^{Jk_\alpha}}z_j
 =\tau z_j.
\]
A $C^1$ bound on the compact link and homogeneity give
$|P(\tau z)-P(z)|\le C|\tau-1|\|z\|^{2m}=o(E_0)$, since
$E_0\asymp\|z\|^{2m}$ there. This proves the assertion about the values on the corresponding cone.

The complementary coordinate in (O5) satisfies a homogeneous monic
equation and is norm controlled by the old vector. Its full normalized
limits belong to the same enlarged phase cone. Let $s_n$ be the norm of the complete retained ordinary vector.
It is comparable to $\|V\|$, and its normalized vectors have
subsequences converging to the corresponding enlarged phase cone.
Its function is the old function under the retained linear
projection. Dividing (L2) by $s_n^D$ proves the assertion in this
full norm. The same division transfers the stated one-sided error,
since $E_0/s_n^D$ is bounded above and below. Comparable norms are
not identified.

For the weighted case take $P=\widehat Q$, $z=(X,Y)$,
$X^{\mathfrak n}=st^{K/k}$ and $Y^{L_0}=t$. A bounded nonexceptional set of
$s/t^a$ lifts to a compact projective set away from the exceptional
lines and $Y=0$, with $\|(X,Y)\|^{2k\mathfrak n}\asymp|t|^{2M_0}$.
At the direction at infinity the direction tends to the nonexceptional axis
$Y=0$, where the extension of $\widehat Q$ supplies the same $C^1$
bound, and $\|(X,Y)\|^{2k\mathfrak n}\asymp|s|^{2k}|t|^{2K}$.
This proves both assertions for the outgoing coordinate vector.
\end{proof}

We now attach the local models, retaining their complete coordinate
vectors and specified functions. Lemma~\ref{sg:global-degree} fixes
one degree before the induction, and
Theorem~\ref{sc:unified-attachment} supplies the same attachment
step for relative and ordinary roots.
The finite tree is supplied by Lemma~\ref{sp:finite-continuation}.
Fix its determining coefficients and an actual tangential Taylor
polynomial realizing them. At a vertex $v$, let $A_v$
be that entire polynomial after the parameter covers and tangential
centerings leading to $v$.  In particular, passage to a successor is
an exact substitution, with every higher term retained and with
the same normal coordinate.  The construction depends only on
the determining finite data; its source assertions hold for every
sufficiently long preparation realizing these data.

The common degree and localization integer are fixed by
Lemma~\ref{sg:global-degree}. The induction below constructs the
finite source, its target attachments and their limits at that degree. The strict ambient minorant is constructed separately;
none of its value or Levi inequalities is assumed here.

\subsection{The induction hypotheses}

For the induction, one needs two different assertions about a vertex.
In its own weighted neighborhood, the coordinate map must compare the
actual defining polynomial with a homogeneous function. Outside that
neighborhood, its normalized coordinates must converge to the scalar
line by which it will meet the preceding model. Conditions (D1)--(D8)
state these two assertions, and the compatibility of the corresponding
finite equations, in a form preserved by the construction.

\begin{definition}[Data of a relative construction]
\label{sc:module-data}
Fix a vertex with preceding slope $b>0$ and primitive
\[
 P\bigl(f^{k/d}t^{K/d}\bigr),\qquad
 d=\gcd(k,K),\quad k\ge1,\quad K>0.
\]
All exponents used in the greatest common divisor are integral
in the covered parameter.  Rational powers below are realized
on specified finite holomorphic correspondences.  A displayed
quotient is used as a source function only after an explicit
formula with nonnegative powers has been supplied.
An entry sequence at this vertex satisfies $t_n\ne0$ and
$f_n/t_n^b\to0$. Thus it approaches the exceptional direction of the preceding vertex.  A fixed weighted neighborhood at the preceding slope is
\[
 \mathcal H_{\varepsilon,r}
 =\{(f,t): |f|\le\varepsilon |t|^b,
                   \ \|(f,t)\|<r\},\qquad \varepsilon,r>0.
\]
A relative construction at this vertex consists of the following
objects and properties.
\begin{enumerate}
\item[(D1)] A finite surjective correspondence
$\pi_v:Y_v\to U_v$ over a neighborhood in $(f,t)$, from a
reduced pure two-dimensional complex space all of whose components
dominate $U_v$, and a holomorphic map $F_v:Y_v\to\C^{N_v}$.
\item[(D2)] A finite collection of algebraic target cones $X_\alpha$
of dimension one or two, with specified homogeneous functions
$q_\alpha$ of one common even degree $D>2$.  The functions agree
on all intersections.  Each irreducible surface component is smooth
off the vertex.  The function on each component is continuous at the vertex, $C^2$
and plurisubharmonic off it, semialgebraic together with its
derivatives through order two, and the restriction of a real
rational function outside finitely many complex lines. On those
lines the restriction is real analytic off zero, and it is nonharmonic
on every nonzero complex line in the component. These are the cone hypotheses of
Section~\ref{sa:foundation:cone-hypotheses}. Any scalar line component
carries the specified nonharmonic subharmonic polynomial.

\item[(D3)] A distinguished corrected function $g$, with a finite
product presentation
\[
 g^r=\prod_\alpha(f-\phi_\alpha(t))^{m_\alpha},
 \qquad \sum_\alpha m_\alpha=r,\qquad
 \phi_\alpha(t)=o(t^b).
 \tag{S1}
\]
The factors are holomorphic on the indicated parameter cover.
The distinguished scalar functions and coordinates satisfy
\[
 S=g^kt^K,\qquad v=g^{k/d}t^{K/d},\qquad
 z^{D/2}=S,\qquad z^{D/(2d)}=v.
 \tag{S2}
\]
Both scalar-root equalities are retained as actual component
conditions.

\item[(D4)] Finitely many holomorphic source functions \(F_\nu\),
with the simultaneous ordinary-coordinate equations
\(x_\nu^{D/2}=F_\nu\). Their sum of squared coordinate powers is
\[
 \Ecal_v:=\sum_\nu|F_\nu|^2
          =\sum_\nu|x_\nu|^D\asymp\|F_v\|^D.
\]
The equivalence follows from the fixed finite number of coordinates.
Coordinates vanishing on all marked lines are called transverse coordinates. For each such
coordinate there are \(\mu_\nu,\epsilon_\nu\) with
\[
 \begin{gathered}
 F_\nu=t^{K+\epsilon_\nu}R_\nu,\qquad
 |R_\nu|\le C r_b^{\mu_\nu-K-\epsilon_\nu},
 \qquad r_b=\max(|f|^{1/b},|t|),\\
 \epsilon_\nu>0,\qquad
 \mu_\nu-K-\epsilon_\nu\ge0,\qquad
 \mu_\nu>kb+K.
 \end{gathered}
 \tag{S3}
\]
The remaining coordinates are nontransverse coordinates. They have
the non-strict factorization
\[
 F_\nu=t^KR_\nu,\qquad |R_\nu|\le C r_b^{kb}.
\]
The cleared factorizations give the corresponding quantitative
bounds after removing \(t^c\), \(0\le c\le K\).
All fractional powers in these factorizations have their simultaneous
cleared integral presentations; they do not replace the retained
primitive or phase equations.

\item[(D5)] The common zero set of the transverse ordinary
coordinates on the target is exactly the union of the marked lines
and the vertex. The distinguished scalar $z$ does not vanish at any
nonzero point of a marked line, and every nontransverse coordinate
is a constant multiple of $z$ on that line. We retain the normalized vectors of the marked lines;
a linear reduction of the coordinates will be given below.

\item[(D6)] Each geometric marked line is given a finite nonempty
list of occurrences, normalized by \(z=1\). An occurrence \(\tau\)
specifies its incident component, its entire normalized vector
\(\beta_\tau\), and a compatible phase \(\zeta_\tau\) of the corrected factor, with restriction to the whole line,
\[
 q_\alpha(z\beta_\tau)=q_\tau(z)
   =P\bigl(\zeta_\tau^{-k/d}z^{D/(2d)}\bigr),
 \tag{S14}
\]
where $q_\alpha$ is the function on the incident component.
The list retains all labels allowed by the reduced primitive and
phase equations at that complex line, as described in the root constructions
below, in particular every phase obtained from the specified source
presentations. Such labels are roots of unity by (S1). If $r$ is
replaced by a multiple in (S1), the list is not enlarged on that
account alone. Labels introduced by the model need not all be
attained by source sequences; their scalar polynomial is nevertheless
required to be the displayed polynomial on the whole marked line.

\item[(D7)] For some sufficiently small $\varepsilon,r>0$,
\[
 F_v^{-1}(0)\cap\pi_v^{-1}(\mathcal H_{\varepsilon,r})
                         =\pi_v^{-1}(0).
\]
For every entry sequence $y_n$ over punctured points
$(f_n,t_n)\to0$, a subsequence and an index $\alpha$ satisfy
\begin{equation}
 \frac{F_v(y_n)}{\|F_v(y_n)\|}\longrightarrow\xi\in X_\alpha,
 \qquad
 \liminf_{n\to\infty}
 \frac{A_v(\pi_v(y_n))}{\|F_v(y_n)\|^D}
                  \ge q_\alpha(\xi),
 \qquad \|\xi\|=1.
 \label{sp:comparison-C1}
\end{equation}
The value comparison is required only on entry sequences.

\item[(D8)] For every sequence $y_n$ over punctured points
$(f_n,t_n)\to0$ satisfying
\begin{equation}
 t_n\ne0,\qquad
 \liminf_{n\to\infty}\frac{|f_n|}{|t_n|^b}>0,
 \label{sp:exterior-region}
\end{equation}
there is a subsequence and a retained marked-line occurrence $\tau$
for which
\begin{equation}
 \frac{g(y_n)}{f_n}\longrightarrow\zeta_\tau,
 \qquad
 \frac{x_{\rm bg}(y_n)}{z(y_n)}\longrightarrow\beta_{\tau,\rm bg}.
 \label{sp:exterior-background}
\end{equation}
Here $x_{\rm bg}$ is the vector of all nontransverse coordinates,
including $z$, and $\beta_{\tau,\rm bg}$ is its normalized vector
on that occurrence. Its scalar labels must be the compatible labels
of the same source sequence on the specified covers. The quotients
are defined for all sufficiently large $n$, as follows from (D3).
There is no separate condition on the transverse coordinates in (D8).
\end{enumerate}
\end{definition}

The following elementary observations reduce the number of
requirements to be verified in the induction.

\begin{lemma}[Consequences of the relative conditions]
\label{sc:relative-consequences}
Assume (D1)--(D6). Every coordinate tends to zero over $(f,t)\to0$;
in particular $\pi_v^{-1}(0)\subset F_v^{-1}(0)$.
If $\beta_\tau=\beta_{\tau'}$, then
\begin{equation}
 P(\zeta_\tau^{-k/d}u)=P(\zeta_{\tau'}^{-k/d}u)
 \quad(u\in\C).
 \tag{S15}
\end{equation}
For each exterior region $|f|\ge c|t|^b$, $t\ne0$, with $c>0$,
$z$ is nonzero near the origin. On that region,
\[
 \left|\frac{x_\nu}{z}\right|^{D/2}
 \le C_c r_b^{\mu_\nu-(kb+K)}
 \quad(\nu\text{ transverse}),\qquad
 \left|\frac{x_\nu}{z}\right|^{D/2}\le C_c
 \quad(\nu\text{ nontransverse}).
\]
Every limit of $g/f$ is an $r$th root of unity for the product
presentation (S1). Consequently (D8) implies the full assertion
\begin{equation}
 \frac{g(y_n)}{f_n}\longrightarrow\zeta_\tau,
 \qquad
 \frac{F_v(y_n)}{z(y_n)}\longrightarrow\beta_\tau
 \label{sp:exterior-vector}
\end{equation}
on the same subsequence, with the compatible scalar labels of (D8).
\end{lemma}
\begin{proof}
The bounds in (D4), $K>0$, and the nonnegative residual orders
imply that every $F_\nu$ tends to zero; then so does $x_\nu$.
Continuity gives the asserted inclusion of fibers.

Equal normalized vectors determine the same complex line, on which the
functions agree by (D2). Using (S14) on this whole line and the
surjectivity of $z\mapsto z^{D/(2d)}$ proves (S15). This is an equality
of polynomials; the two phases themselves need not coincide.

In the exterior region, $\phi_\alpha(t)/f\to0$ uniformly by (S1).
Dividing that identity by $f^r$ gives $(g/f)^r\to1$. In particular
$|g|\asymp |f|\asymp r_b^b$ and $g\ne0$ near the origin. Since
$t\ne0$, (S2) implies $z\ne0$ and
$|z|^{D/2}=|g|^k|t|^K\asymp r_b^{kb}|t|^K$.
For a transverse coordinate, (S3) now gives
\[
 \frac{|F_\nu|}{|g|^k|t|^K}
 \le C_c\frac{|t|^{\epsilon_\nu}
              r_b^{\mu_\nu-K-\epsilon_\nu}}{r_b^{kb}}
 \le C_c r_b^{\mu_\nu-K-kb}.
\]
For a nontransverse coordinate use the non-strict estimate of (D4).
The exact root equations identify these ratios with
$|x_\nu/z|^{D/2}$. The strict order gain forces every transverse
ratio to tend to zero. Together with (D8) and the vanishing of the
transverse coordinates on the marked line, this gives
\eqref{sp:exterior-vector}. No new phase label is introduced.
\end{proof}

Thus (D8) only has to determine the nontransverse ratios and their
joint phase. In contrast, (D7) is a comparison of values in the
entry region, including a separate assertion about the zero fiber.

\subsection{Source estimates between successive slopes}

Between two successive slopes, the leading term is still the
primitive inherited from the preceding face. The next estimate
quantifies this assertion. It will permit comparisons for sequences
whose ratios to the exceptional graphs tend to zero or infinity,
without assuming that the sequences follow analytic curves.

\begin{lemma}[The source estimate between two successive slopes]
\label{sp:terminal-comparison}
Use covered integral variables $(f,t)$ and a preceding slope $b>0$.
Let a finite mixed tangential polynomial $A$ have primitive group
\[
 Q_0=P\bigl(f^{k/d_0}t^{K/d_0}\bigr),\qquad
 d_0=\gcd(k,K),\quad k\ge1,\quad K>0.
\]
Suppose all its remaining monomials of
total transverse degree $j$ and parameter degree $\ell$ satisfy
\[
 jb+\ell\ge2(kb+K),
\]
and equality outside $Q_0$ occurs only for $j>2k$. Let $Q$ be the
next complete face, at slope $a>b$, of weight $2M=2(ka+K)$.
Then, on every sequence $f/t^b\to0$,
\begin{equation}
 A-Q=o\bigl(|f|^{2k}|t|^{2K}+|t|^{2M}\bigr).
 \label{sp:comparison-C3}
\end{equation}
\end{lemma}

\begin{proof}
All estimates below are absolute estimates for individual monomials;
they do not require $Q_0$ or $Q$ to be nonnegative. Write a monomial
of $A-Q$ as $c f^\alpha\bar f^\beta t^\gamma\bar t^\delta$,
with $j=\alpha+\beta$ and $\ell=\gamma+\delta$.

On $|f|\le C|t|^a$, its new face weight is strictly larger than
$2M$, and hence its absolute value is $o(|t|^{2M})$. There are only
finitely many monomials, so their sum has the same estimate.

On a sequence $|f|/|t|^a\to\infty$, divide by
$|f|^{2k}|t|^{2K}$. If $j\le2k$, put
$\epsilon_a=aj+\ell-2M>0$. The quotient is
\[
 |c|\left(\frac{|t|^a}{|f|}\right)^{2k-j}
              |t|^{\epsilon_a}\longrightarrow0.
\]
If $j>2k$, put $\epsilon_b=bj+\ell-2(kb+K)\ge0$.
The quotient is
\[
 |c|\left(\frac{|f|}{|t|^b}\right)^{j-2k}
              |t|^{\epsilon_b}\longrightarrow0.
\]
The bounded and unbounded alternatives exhaust every sequence after
passing to a subsequence. This proves \eqref{sp:comparison-C3}, including all intermediate
rates between the old and new slopes.

\end{proof}

\subsection{Complementary factors and compatible roots}

To compare a successor model with a face, we multiply by the
complementary factors from the other exceptional directions. These
factors may be meromorphic if written as quotients; the estimates
below ensure that the required products are integral. Two coordinates
with related powers of the same factor will distinguish phases when
necessary, without introducing new poles.

Every coordinate energy is the squared modulus of its fixed
holomorphic source function. Thus one complementary factor acts
on every principal successor function by the same multiplication.

\begin{lemma}[Complementary factors and their source estimates]
\label{sc:weighted-localization}
Let \(K\ge0\), and assume that the successor cofactors below are
positive. At a complete face of slope \(a\), write
\[
 \begin{gathered}
 M=ka+K,\quad \lambda=\sum_i e_i\le k,\quad h=k-\lambda,\\
 B_i=M-e_i a,\quad H=\prod_i g_i^{e_i},\\
 J_i=\gamma_i^{-1}(H/g_i^{e_i})t^{K+ah},\quad
 \theta_i=J_i/t^{B_i},\\
 E_Q=|t|^{2K}|H|^2(|f|^2+|t|^{2a})^h .
 \end{gathered}
 \tag{S6}
\]
Here \(g_i\) are the corrected successor functions and
\(\gamma_i\ne0\) normalizes the complementary leading product
on the \(i\)-th graph. Let a transverse successor function satisfy
\[
 F=t^{B_i+\epsilon}R,\qquad
 |R|\le C r_{i,a}^{\mu-B_i-\epsilon},\qquad
 r_{i,a}=\max(|f-c_it^a|^{1/a},|t|),
 \tag{S7}
\]
where \(\epsilon>0\), \(\mu-B_i-\epsilon\ge0\), and \(\mu>M\).
The principal localization uses \(\tau=1\). The auxiliary product uses
\(\tau=1+1/(2L)\), where \(L\) is a positive integer such that
\(2L\epsilon>B_i\). With compatible roots, both are the cleared
integral products
\[
 \begin{split}
 F^{(\tau)}
   &=\theta_i^\tau F\\
   &=\gamma_i^{-\tau}(H/g_i^{e_i})^\tau
        t^{K+\epsilon_{\rm out}^{(\tau)}}R,\\
 \epsilon_{\rm out}^{(\tau)}
   &=ah+\epsilon-(\tau-1)a(\lambda-e_i)>0.
 \end{split}
 \tag{S8}
\]
We write \(\widehat F=F^{(1)}\) and
\(F^+=F^{(1+1/(2L))}\). On every bounded set of the new scale
separated from the $i$th exceptional coefficient, that is, where
$|f/t^a|\le C_0$ and $|f/t^a-c_i|\ge c_0>0$, one has
\[
 |F^{(\tau)}|^2\le C|t|^{2(\mu-M)}E_Q.
 \tag{S9}
\]
This includes neighborhoods of the other exceptional coefficients,
even on their corrected zero sets.
For every preceding slope \(0<b<a\), the outgoing residual
order and strict gain are
\[
 \begin{gathered}
 \mu_{\rm out}^{(\tau)}-K-\epsilon_{\rm out}^{(\tau)}
   =\tau(\lambda-e_i)b
       +\frac ba(\mu-B_i-\epsilon)\ge0,\\
 \mu_{\rm out}^{(\tau)}-(kb+K)
   =\frac ba(\mu-M)
       +\left(1-\frac ba\right)
                         \epsilon_{\rm out}^{(\tau)}>0.
 \end{gathered}
 \tag{S10}
\]
For a sufficiently large fixed $R_0$, the following estimate holds
on the exterior region $|f|\ge R_0|t|^a$, at every point other than
the origin:
\[
 |F^{(\tau)}|^2\le C E_Q |f|^{2(\mu-M)/a}
 \left(\frac{|t|}{|f|^{1/a}}\right)^{2\epsilon_{\rm out}^{(\tau)}}.
 \tag{S11}
\]
The right-hand side is interpreted as a product, with a factor of
exponent zero equal to one, and extends continuously with value zero
at the origin in this region. The estimate includes points above
$t=0$.
For a nontransverse coordinate of a successor use only \(\tau=1\). Substituting
\(\mu=M\) and \(\epsilon=0\) gives outgoing parameter exponent \(ah\)
and order gain \(h(a-b)\). It becomes transverse to the preceding
vertex when \(h>0\), and remains nontransverse when \(h=0\).
\end{lemma}

\begin{proof}
The identity
\[
B_i=K+ah+a(\lambda-e_i)
\]
gives (S8) by cancelling the denominator of \(\theta_i^\tau\).
For the auxiliary product, \(2L\epsilon>B_i\ge a(\lambda-e_i)\) gives
\(\epsilon_{\rm out}^{(\tau)}>0\); for the principal
localization this is immediate. The simultaneous integral
presentation, with one coherent outer root, is established in
Lemma~\ref{sc:phase-mates}.

On the bounded region of (S9), the corrected product presentations
imply $|g_i|\asymp |t|^a$ and $|g_l|\le C|t|^a$ for every $l$.
In particular $|\theta_i|$ is bounded and
\[
 |\theta_i|^2
 =|\gamma_i|^{-2}\frac{|H|^2}{|g_i|^{2e_i}|t|^{2a(\lambda-e_i)}}
 \asymp \frac{E_Q}{|t|^{2M}}.
\]
The last comparison uses
$(|f|^2+|t|^{2a})^h\asymp |t|^{2ah}$ and
$M=K+ak$. It is a comparison of products and does not divide by $H$.
Since $r_{i,a}\asymp |t|$, (S7) gives $|F|\le C|t|^\mu$.
The two choices of $\tau$ satisfy $\tau\ge1$, and hence
$|\theta_i|^{2\tau}\le C|\theta_i|^2$. Multiplying these estimates
proves (S9) on the whole bounded region, including points where
$g_j=0$ for $j\ne i$. The expressions at such points are the
integral products (S8), with the parameter powers cleared.

On the entire preceding vertex neighborhood set
\(r_b=\max(|f|^{1/b},|t|)\). The corrected factors satisfy
\(|g_l|\le C r_b^b\), and
\(r_{i,a}\le C r_b^{b/a}\). After removing the explicit
factor \(t^{K+\epsilon_{\rm out}^{(\tau)}}\) in (S8),
the remaining product has order at least
\[
 \tau(\lambda-e_i)b+\frac ba(\mu-B_i-\epsilon).
\]
This gives the first identity in (S10) as a quantitative
cleared factorization. Subtracting \(kb+K\) gives the second.
Thus the bounds hold on the old neighborhood at every earlier
slope, rather than only on a particular approach curve.

To prove (S11), first assume $t\ne0$ in the exterior region.
For large fixed $R_0$ and sufficiently small $(f,t)$, the product
presentations of the corrected factors give $|g_j|\asymp |f|$ for
all $j$, because all the centers at this scale have size $O(|t|^a)$.
Also $r_{i,a}\asymp |f|^{1/a}$. Thus $E_Q\asymp
|t|^{2K}|f|^{2k}$, and (S7)--(S8) imply
\[
 |F^{(\tau)}|^2\le C |t|^{2K+2\epsilon_{\rm out}^{(\tau)}}
 |f|^{2\tau(\lambda-e_i)+2(\mu-B_i-\epsilon)/a}.
\]
The identity
\[
 \tau(\lambda-e_i)+\frac{\mu-B_i-\epsilon}{a}-k
 =\frac{\mu-M-\epsilon_{\rm out}^{(\tau)}}a
\]
is obtained from $B_i=M-ae_i$ and (S8). Substituting it gives
(S11). This proof uses only comparisons and products on $t\ne0$.
On the punctured exterior region $f\ne0$; since the exponent
$\epsilon_{\rm out}^{(\tau)}$ is nonnegative, the right-hand side of
(S11) is continuous there, including at $t=0$. On the finite
correspondences the set $t\ne0$ is dense on every component, which
dominates the base. At a point over $t=0$, $f\ne0$, one may approach
by points with $t\ne0$ still in the exterior region. The same product
inequality therefore holds there, without taking any quotient by
$E_Q$. At the origin, $E_Q\to0$, $\mu\ge M$, and the ratio
$|t|/|f|^{1/a}$ is bounded on the exterior region. Thus the product
on the right extends with value zero there. This proves (S11)
and controls the intervening annuli.

The nontransverse assertions follow by setting
$\mu=M$, $\epsilon=0$, and $\tau=1$ in the same calculation, with
$\epsilon_{\rm out}^{(1)}=ah\ge0$. If this exponent is zero, the
corresponding factor in (S11) is identically one. Removing $t^c$,
$0\le c\le K$, leaves nonnegative powers in the factorizations with
parameter powers cleared, so the quantitative product bounds
remain available.
\end{proof}

\begin{lemma}[Compatible roots for complementary factors]
\label{sc:phase-mates}
Suppose $D$ is even, $x^{D/2}=F=t^{K+\epsilon}R$, and
$\theta=J/t^c$, where $0\le c\le K$, $\epsilon>0$, and $J,R$
are holomorphic on the specified correspondence. Choose an integer
$L$ with $2L\epsilon>K$. In a finite extension of the generic
meromorphic field choose a root $\Lambda^{LD}=\theta$ and put
\begin{equation}
 X=\Lambda^{2L}x,\qquad Y=\Lambda X.
 \tag{S12}
\end{equation}
Then $X,Y$ are integral, with
\begin{equation}
 \begin{aligned}
 X^{D/2}&=Jt^{K+\epsilon-c}R,\\
 Y^{LD}&=J^{2L+1}t^{2L(K+\epsilon)-(2L+1)c}R^{2L}.
 \end{aligned}
 \tag{S13}
\end{equation}
The principal product $X$ is integral also when $\epsilon=0$.
For the distinguished coordinate $z^{D/(2d)}=v$ one has the exact
identity
\[
 (\Lambda^{2L}z)^{D/(2d)}=\Lambda^{LD/d}v.
\]
Its right side is integral whenever $\theta v^d$ is holomorphic.
The same root $\Lambda$ can be used for every coordinate of the
successor.
\end{lemma}
\begin{proof}
The two identities (S13) follow directly from (S12). The second
parameter exponent is
\[
 2L(K-c)+2L\epsilon-c>0.
\]
After clearing fractional powers, these are monic integral equations.
Use a single generic root $\Lambda$ for the whole vector and take
the reduced dominating closure of the graph of its integral
products; there is no need to adjoin $\Lambda$ itself as a
holomorphic function. The primitive identity follows by raising
$\Lambda^{2L}z$ to $D/(2d)$; its $d$-th power is $\theta v^d$.
For (S6), take $K=B_i$ and $c=a(\lambda-e_i)\le B_i$.
The estimates (S8)--(S11) apply to $X^{D/2}$ and $Y^{D/2}$,
with $\tau=1$ and $\tau=1+1/(2L)$, respectively. All compatible
generic roots can be retained. In particular, if $\theta$ has a
nonzero limiting value $\theta_0$, then any subsequential limit of
$\Lambda$ is among the finitely many roots of $\Lambda_0^{LD}=\theta_0$.
\end{proof}

\begin{lemma}[Compatible scalar equations on parameter covers]
\label{sc:scalar-root-chain}
Let $d_0\mid d_1\mid\cdots\mid d_s$ be positive integers, with
$2d_s\mid D$ and $d_s\mid L$, and set $N_j=D/(2d_j)$.
Suppose nonzero constants $\gamma,c,\theta_0,\chi_0,\ldots,\chi_s$
satisfy
\[
 c^{D/2}=\gamma^{-1},\qquad
 \theta_0\chi_0^{d_0}=\gamma^{-1},\qquad
 \chi_j^{d_j/d_i}=\chi_i\quad(i\le j).
\]
Then the simultaneous equations
\[
 \Lambda^{LD}=\theta_0,\qquad
 \Lambda^{LD/d_j}\chi_j=c^{N_j}\quad(0\le j\le s)
\]
are equivalent to the single equation with $j=s$. In particular
there are finitely many solutions, and at least one. Conversely,
for a solution of the equation with $j=0$, the only compatible
labels at the higher indices are
\[
 \chi_j=c^{N_j}\Lambda^{-LD/d_j}.
\]
They obey the displayed power relations. If component conditions prescribe some of these labels and the
prescribed values satisfy the displayed power relations, one uses
the equation at the strongest prescribed index. No independent
choice of the remaining labels is then possible.

On the source, suppose $z^{N_j}=v_j$, $\widehat z=cC$,
$\widehat z=\Lambda^{2L}z$. On $C\ne0$ the exact identities are
\[
 \Lambda^{LD/d_j}\frac{v_j}{C^{N_j}}=c^{N_j}.
\]
Thus a limit with $\Lambda\to\Lambda_0\ne0$ supplies the compatible
labels at every index even when $C$ tends to zero.
\end{lemma}
\begin{proof}
The $d_s$-th power of $c^{N_s}/\chi_s$ is
$\gamma^{-1}/\chi_0^{d_0}=\theta_0$. Taking any
$(LD/d_s)$-th root therefore gives the first equation, and taking
powers $d_s/d_j$ gives all the others. Conversely the stated
formula for $\chi_j$ is forced; its power $d_j/d_i$ is the formula
at $i$. These arguments apply also to any initial segment of the
chain, so they allow prescribed labels at all the indicated indices
provided those labels are coherent. They impose no assertion about
independent choices on distinct source components. The final
identity follows by raising $cC=\Lambda^{2L}z$ to $N_j$.
\end{proof}

\begin{lemma}[A common exponent for the complementary factors]
\label{sc:single-localizer}
Fix the finite contact tree, its parameters and its primitive indices.
One positive integer \(L\) can be used at every attachment and can
be required to be divisible by every retained primitive index.
It depends only on the numerical data of the tree.
\end{lemma}

\begin{proof}
The initial transverse exponents are $\epsilon=ka$ at a terminal
vertex, by (T3), and $\epsilon=ah$ at a nonsaturated weighted root,
by (W19). A nontransverse coordinate of a successor becomes transverse only at a vertex
with $h>0$, with new exponent $ah$. Thus choose $L$, divisible by
the finitely many primitive indices, so large that $2Lka>K$
at every terminal vertex and $2Lah>K$ at every vertex with
$h>0$. These conditions depend on the weights and multiplicities
alone, not on the roots subsequently chosen.

The inequality for the parameter exponent is preserved at each step. A successor with cofactor
\(B_i=K+ah+a(\lambda-e_i)\) has \(2L\epsilon>B_i\).
For its principal function, (S8) gives
\[
2L\epsilon_{\rm out}^{(1)}-K
 =(2L\epsilon-B_i)+(2L+1)ah+a(\lambda-e_i)>0.
\]
For the auxiliary product the same formula gives
\[
2L\epsilon_{\rm out}^{(1+1/(2L))}-K
 =(2L\epsilon-B_i)+(2L+1)ah>0.
\]
A nontransverse coordinate becomes transverse only when \(h>0\), with
parameter exponent \(ah\), covered by the initial choice. At saturation
it remains nontransverse and requires no auxiliary product. Parameter covers
multiply \(\epsilon\) and \(K\) by the same positive integer,
by Lemma~\ref{sc:parameter-transport}. The strict gain and
nonnegative residual order propagate by (S10).

The common exponents $2L$ and $2L+1$ can therefore be used
throughout. Taking the minimum of any finite set of transverse
parameter exponents preserves the strict inequality $2L\epsilon>K$.
\end{proof}

\subsection{The case of equality in the multiplicity bound}

In the case of strict inequality in the multiplicity bound, the
scalar polynomial at the preceding line is determined by the ratios
of the root coordinates, as in \eqref{sg:outgoing-separator}.
When equality holds there is no residual degree. The scalar
polynomial must instead be determined by the vectors of all the
successor models. The next lemma establishes this compatibility.

\begin{lemma}[Scalar compatibility at a saturated face]
\label{sc:saturated-compatibility}
Suppose \(\sum_i e_i=k\), and put
\[
 f_i=f-c_it^a,\qquad B_i=K+a(k-e_i),\qquad
 d_i=\gcd(e_i,B_i),\qquad e=\gcd(K,e_1,\ldots,e_s).
\]
The complete face and its first transverse groups have the form
\[
 \begin{split}
 Q&=V_{2e}\left(t^{K/e}\prod_i f_i^{e_i/e}\right),\\
 P_i(u)&=V_{2e}(c_i^0u^{d_i/e}),\qquad
 c_i^0=\prod_{j\ne i}(c_i-c_j)^{e_j/e}\ne0.
 \end{split}
 \tag{S16}
\]
Assume the successors satisfy (D6). Retain
\[
 T=t^{K/e}\prod_i g_i^{e_i/e},\qquad
 S_i=g_i^{e_i}t^{B_i},\qquad
 \theta_iS_i=\gamma_i^{-1}T^e.
 \tag{S17}
\]
Two complete scalar nontransverse graphs representing the same
nonzero target point have identical specified scalar polynomials.
The resulting parent nontransverse vectors satisfy (D6).
\end{lemma}

\begin{proof}
The equality case of the bound on total multiplicity and
Lemma~\ref{sc:primitive-factorization} give (S16). Expanding the
complementary factors at \(f_i=0\) gives its displayed first
group. Since \(e\) divides \(e_i\), \(K\), and
\(a(k-e_i)\), it divides \(d_i\).

Choose one permitted degree \(D\) and write
\[
 T=C^{D/(2e)},\qquad
 \widehat z_i^{D/2}=\gamma_i^{-1}T^e,
 \qquad \widehat z_i=c_i'C,
 \qquad (c_i')^{D/2}=\gamma_i^{-1},
\]
with the compatible relations specifying the components. Every nontransverse coordinate of a successor
is localized by the same scalar as \(z_i\), so on \(C\ne0\)
\[
 \frac{\widehat x_{i,\mathrm{bg}}}{\widehat z_i}
       =\frac{x_{i,\mathrm{bg}}}{z_i}.
 \tag{S18}
\]
Equality of full target vectors therefore identifies the whole
normalized nontransverse vector of each successor. For two
phase tuples put \(\eta_i=\zeta_i'/\zeta_i\). Formula (S15)
for that successor gives \(P_i(\eta_i^{e_i/d_i}u)=P_i(u)\).
By (S16) and the surjectivity of
\(u\mapsto c_i^0u^{d_i/e}\),
\[
             V_{2e}(\eta_i^{e_i/e}v)=V_{2e}(v).
 \tag{S19}
\]
Every factor thus belongs to the rotation symmetry group of the
same polynomial, as does their product. The specified scalar
function on the complete graph with phase tuple \(\zeta\) is
\[
 V_{2e}(\sigma_\zeta^{-1}T),\qquad
 \sigma_\zeta=\prod_i\zeta_i^{e_i/e}.
 \tag{S20}
\]
Its value is unchanged when the full target vector is unchanged.
This proves compatibility as an identity of scalar polynomials.

For the distinguished correction retain the reduced equations
\[
 g^{k/e}=\prod_i g_i^{e_i/e},\qquad
 v^{d/e}=T,\qquad S=g^kt^K=T^e,
 \qquad d=\gcd(k,K).
 \tag{S23}
\]
Here \(e\mid d\), and \(v=g^{k/d}t^{K/d}\) has the
stated power. Choose the parent scalar by \(z^{D/(2d)}=v\);
then \(z^{D/(2e)}=T\). Take the relative root coordinate $C=z$ (not an independent
root of $S_0$). For each full scalar nontransverse graph, retain the
phase tuple $\zeta$ used in (S20) and every parent label satisfying
\[
 \zeta_0^{k/e}=\sigma_\zeta.
\]
The labels are finite and compatible with the reduced product
in (S23), and the actual exterior phases satisfy this same equation
by dividing (S23) by $f^{k/e}$. The top transverse group of (S16)
gives $P(u)=V_{2e}(u^{d/e})$, so (S20) is exactly
$P(\zeta_0^{-k/d}v)$ for every one of these labels. If two tuples
have the same full scalar nontransverse vector, (S18)--(S19) show that
the two polynomials agree, including for all their retained parent
labels. This proves (D6) without identifying the different labels
of a single complex line. This assertion holds on the entire collection of lines, independently of limits along the source.
\end{proof}

\subsection{Choice of the degree and of the auxiliary coordinates}

Only one degree of homogeneity will be used. The slopes, the
orders of contact, the centers, and all parameter covers for the
local models are known from the finite tree. In particular we need
not construct a source at one degree and take roots of that source
again at a larger degree.

\begin{lemma}[A common degree for the whole construction]
\label{sg:global-degree}
Once the finite contact tree and its local parameters are fixed,
there exist an even integer $D>2$ and an integer $L$ for which
all the local root constructions and complementary products can
be performed at degree $D$. The choices depend only on the
finite determining data of the tree. The scalar and primitive equations, including those on the specified
parameter covers, are compatible with these exponents.
\end{lemma}
\begin{proof}
At this point the local parameters and translations at every
vertex have been chosen as in Lemma~\ref{sp:finite-continuation}.
In particular at each nonsaturated weighted vertex $a$ and $K/k$
are integers and its exceptional coefficients are nonzero. The
centers appearing in the products for its successors are obtained
by composing the finite list of tangential substitutions in the
tree. The parameter degrees of these compositions are fixed before
any source roots are adjoined. At each such vertex choose $L_0$ and
$\mathfrak n$ in (W1), including divisibility by all those parameter
degrees. The products (S1), (W15) and (S23) introduce no new centers
except the already prescribed ones: at a terminal vertex the factor
is the transverse coordinate, at a nonsaturated vertex the product
also has a power of its own centered coordinate, and at a saturated
vertex it has just the factors of its successors. These assertions
follow by substitution of their product equations, so the choice of
$L_0$ does not depend on $D$ or the later holomorphic adjunctions. Choose $D$
to be a sufficiently large common multiple of the following
finite list:
\[
 \begin{array}{ll}
 2kM,\ M=ka+K & \text{at terminal vertices},\\
 2kh\mathfrak n^2 & \text{at nonsaturated weighted vertices},\\
 2mh_* & \text{at a nonsaturated ordinary root},\\
 2d_v & \text{for all primitive indices, including covered ones}.
 \end{array}
\]
The integer $J$ in each of (T1), (O1), and (W2) is then the
corresponding quotient, large enough for the transverse order
to exceed two. At a saturated relative vertex use the strongest
primitive equation in (S23); at a saturated ordinary root take
$C^{D/(2e)}=T$. Here $2e\mid D$ since $e$ divides each successor
primitive index. The inherited equations follow from
Lemma~\ref{sc:parameter-transport}. Choose $L$ by
Lemma~\ref{sc:single-localizer}, including divisibility by all
these indices.

In the ensuing induction the functions will be constructed from
the terminal vertices upwards, at this one degree. Given the
functions of its successors, a weighted root is realized by
(W11), (W12) and (W15), an ordinary root by (O3)--(O7), and
a saturated root by (S23). The strict inequalities required in
Lemma~\ref{sc:phase-mates} propagate by
Lemma~\ref{sc:single-localizer}; the exact primitive equations
on all the covers are compatible by
Lemma~\ref{sc:scalar-root-chain}. Thus the algebraic steps are
available at the chosen exponents. The subsequent induction will
construct their cones and prove their normalized comparisons.
Neither the choice of exponents nor these algebraic steps require
any Taylor coefficients beyond the determining data of the tree.
\end{proof}

The dimension of the cone, rather than the number of its original
coordinates, determines how many coordinates must be passed to the
preceding vertex. We use two linear projections. The first preserves
the zero set of the transverse coordinates; the second separates the
remaining points and tangent directions. Both are taken after a
collection with agreeing functions has been constructed.

\begin{lemma}[Linear reduction of the target]
\label{sc:linear-reduction}
Let $X\subset E=\C^p$ be a finite union of algebraic complex cones of
complex dimension one or two, whose irreducible components are smooth
outside zero. Suppose the components carry functions satisfying (D2).
\begin{enumerate}
\item There is a complex linear map $T:E\to\C^4$ whose restriction to
$X$ is injective and whose restriction to each punctured component is
a holomorphic embedding.
\item Suppose the coordinates of $E$ are divided into nontransverse and
transverse coordinates as in (D4)--(D6), with at least one marked line
and with distinguished coordinate $z$ among the nontransverse coordinates. Let $P$ denote the transverse
projection. There exist linear maps $U$ on $P(E)$ and $V$ on $E$, each
with at most two components, such that
\begin{equation}
 T x=(z(x),UPx,Vx) .
 \label{sc:five-coordinates}
\end{equation}
The restriction of $T$ to $X$ is injective, and it embeds each punctured
component. The coordinates $UPx$ vanish precisely on the old marked
lines and the vertex. Each component of $V$ can be chosen nonzero at
every point of these lines other than zero.
\end{enumerate}
In both cases the image cones with functions $q_\alpha\circ(T|_{X_\alpha})^{-1}$
satisfy (D2), with the same degree. In the second case, if the relative
data (D1)--(D8) are given, replacing the source map $F_v$ by $TF_v$
preserves all these data, with the new marked vectors $T\beta_\tau$ and
unchanged phases and distinguished scalar. In particular at most five
coordinates, of which at most two are transverse, suffice at every
relative vertex having marked lines. The auxiliary integral adjunctions
in this assertion leave the specified parameter and primitive equations
unchanged.
\end{lemma}

\begin{proof}
We use the following elementary fact about linear forms. If $W\subset E$
is a closed algebraic complex cone of dimension at most $d$, there is
a linear map to $\C^d$ whose kernel meets $W$ only at zero. Indeed,
the projectivization of $W$ has dimension at most $d-1$. Successive
general hyperplanes lower its dimension until the intersection is empty.
The same argument applies to the Zariski closure of the image of an
conical constructible set under a linear map, which has dimension at
most that of the set. If the dimension of the ambient space is smaller,
one uses its identity map.

For the first assertion apply this fact to the Zariski closure of
$X-X$. Its dimension is at most four, since it is the closure of the
image of $X\times X$ under subtraction. It contains $X$ and every
tangent vector to each punctured component: if $x(s)$ is a holomorphic
arc in the component, then $(x(s)-x(0))/s\in X-X$ for $s\ne0$.
Taking limits proves the tangent assertion. Thus the resulting $T$ is
injective on $X$ and has injective differential on each punctured
component. Also $\|Tx\|\ge c\|x\|$ on $X$ by compactness of the link,
so the restriction is proper. This proves the embedding assertion.

For the second assertion first choose $U$ with at most two components
whose kernel avoids the nonzero points of the Zariski closure of $P(X)$.
That closure has dimension at most two. It follows that
\[
 X\cap\ker(UP)=X\cap\ker P.
\]
Set $Sx=(z(x),UPx)$. By (D5), $X\cap\ker S=\{0\}$. Consequently
$S|_X$ is a finite algebraic map onto its image. Here is an algebraic
verification. In the graded coordinate ring of $X$, the homogeneous
ideal generated by the components of $S$ has zero set $\{0\}$;
the Nullstellensatz implies that its quotient is finite-dimensional.
Taking homogeneous representatives of a basis of that quotient and
inducting on degree shows that the coordinate ring is a finite module
over the ring generated by the components of $S$. This proves finiteness.

Consider the algebraic set
\[
 C_S=\{(x,y)\in X\times X:Sx=Sy\}.
\]
Its first projection is finite, by base change of $S|_X$, and hence
$\dim_\C C_S\le2$. Thus the closure of the differences $x-y$ for
$(x,y)\in C_S$ is an algebraic cone of dimension at most two in $\ker S$.
We must also avoid the tangent directions killed by $S$. On a surface
component $X_\alpha$, the differential of $S$ has rank two on a dense
open set, since a finite map cannot have positive-dimensional generic
fibers. Its rank is at least one off zero because $Sx\ne0$ on the
radial tangent vector $x$. The rank-one locus has complex dimension at
most one, and its tangent kernel has complex dimension one. Therefore
the closure of the union of those kernel vectors has dimension at most
two in $\ker S$. More explicitly, it is the image closure of the
algebraic tangent-kernel bundle over that locus. A line component has
no nonzero tangent vector killed by $S$.

Choose $V$ with two components whose common kernel avoids the nonzero
points of both difference and tangent-kernel cones. The elementary
fact above applies to their finite union. The map $(S,V)$ is injective
on $X$ and has injective differential on the punctured components.
It is proper because $S|_X$ is proper, again by the link estimate.
For each row of $V$ add a suitable multiple of $z$ if necessary.
This does not alter its values on $\ker S$, and on the finitely many
marked vectors normalized by $z=1$ it avoids only finitely many
forbidden constants. In this way the two extra coordinates are
nontransverse coordinates. The transverse zero set is unchanged.

We check the cone hypotheses for either projection. The image of each
cone is algebraic: the same graded-ring argument, using
$X\cap\ker T=\{0\}$, proves that the projection is finite. It is also
birational on each irreducible component, since a finite injective
map over $\C$ has generic degree one (the function field extension
is separable). The inverse on a punctured component is holomorphic,
by the proper injective immersion just proved, and rational by
birationality. Its coordinate functions are homogeneous of degree one
under complex dilations. Each has a representation by a quotient of
homogeneous polynomials: in a rational expression $A/B$ decompose
$A$ and $B$ into homogeneous terms, and compare powers of the dilation
parameter in $A(sx)=s(A/B)(x)B(sx)$. Choosing a nonzero homogeneous
term $B_j$ gives the quotient $A_{j+1}/B_j$. On a surface cone the
zero set of a nonzero homogeneous denominator is, off zero, a finite
union of complex lines. The composed real rational function is
therefore rational away from finitely many lines. On the additional
lines its restriction is real analytic off zero, since their inverse
images are complex lines and the original restrictions have this
property, whether or not they belonged to the original exceptional
set. The inverse carries complex lines to complex lines and is a
biholomorphism away from zero. It thus preserves plurisubharmonicity,
$C^2$ regularity there, homogeneity, and nonharmonicity on lines.
Continuity at the vertex follows from the link estimate. Semialgebraicity
of the function and its derivatives follows in algebraic charts from
the rational expressions and their continuous extensions. Agreement on
intersections is preserved by injectivity on the entire union.

It remains to check the source data in the relative case. Write
$m_0=D/2$. For a linear combination $y$ of transverse coordinates
$x_\nu$, take
\[
 \epsilon_* = \min_\nu\epsilon_\nu,\qquad
 \mu_* = \min_\nu\mu_\nu.
\]
On a common finite cover for the parameter powers,
$x_\nu/t^{(K+\epsilon_*)/m_0}$ is integral: its $m_0$-th power is
$t^{\epsilon_\nu-\epsilon_*}R_\nu$. The bounds (S3), $|t|\le r_b$,
and $r_b\le1$ give
\[
 \left|x_\nu/t^{(K+\epsilon_*)/m_0}\right|
 \le C r_b^{(\mu_*-K-\epsilon_*)/m_0}.
\]
The same bound holds for the linear combination. Taking its $m_0$-th
power proves (S3) for $y$, with the displayed minima. All three
inequalities in (S3) are preserved, as is $2L\epsilon_*>K$ whenever
$2L\epsilon_\nu>K$ for each original transverse coordinate. For any
linear combination of nontransverse and transverse coordinates, factor
$t^{K/m_0}$ instead. The divided $m_0$-th powers of the original
coordinates are bounded by $Cr_b^{kb}$: this follows from the
nontransverse estimate and from $\mu_\nu>kb+K$ for a transverse
coordinate. This proves the nontransverse estimate for every component
of $Vx$. The factorizations remain integral after the indicated
finite adjunctions, by their monic equations. The old coordinates
and all simultaneous primitive equations are still functions on the
source correspondence; the new coordinates are their linear
combinations. No parameter of the contact tree is changed. Thus
(D1), (D3), and (D4) hold for the new map. The target assertions give
(D2), (D5), and (D6), since $z$ and all the labels are unchanged and
$\beta_\tau$ is replaced by $T\beta_\tau$.

For completeness the two limiting assertions are also preserved.
In the exterior region, Lemma~\ref{sc:relative-consequences} gives,
on a subsequence, $F_v/z\to\beta_\tau$ with the corresponding phase.
Applying $T$ proves (D8). For an entry sequence take the
subsequence in (D7). Its normalized limit $\xi$ belongs to $X$ and
$T\xi\ne0$. Thus $\|TF_v\|/\|F_v\|\to\|T\xi\|>0$ and
Lemma~\ref{sc:normalized-limit-lemma} proves the normalized value
comparison for $TF_v$. In fact $\|TF_v\|\asymp\|F_v\|$ on the
source germ. Otherwise choose a sequence with $F_v\ne0$ over points
tending to zero along which their norm quotient tends to zero.
Since $K>0$, (D4) implies $t\ne0$ on such a sequence. Pass to a
subsequence on which either $|f|/|t|^b\to0$ or this ratio is bounded
below by a positive constant. The preceding entry or exterior limit
then contradicts $X\cap\ker T=\{0\}$. In the exterior case one may
pass to a further subsequence of the unit complex phase of $z$ to
obtain a normalized vector in $X$. The zero-fiber assertion of (D7)
follows from the norm equivalence on the old weighted neighborhood.
All comparisons hold on every retained finite extension, since their
vectors and values are pulled back from the original correspondence.
\end{proof}

\begin{lemma}[Linear graphs and separation of different scalars]
\label{sc:linear-graph-incidence}
Let $X\subset E$ be a finite union of cones with functions agreeing
on their intersections. Let $J:E\to E'$ be injective and $A_\rho:E\to H$
a finite family of complex linear maps. The maps
$G_\rho(x)=(Jx,A_\rho x)$ give linear graphs with the original
functions under inverse image. If two images have a common point,
their preimages in $X$ coincide; in particular the pulled-back
functions agree.

Let $P:E\to E_1$ be linear, and suppose $X\cap\ker P$ consists of
finitely many marked lines and the vertex. For a finite set of
nonzero constants $\lambda$, consider images with principal and
auxiliary coordinates
\[
        (\lambda^{2L}x,\lambda^{2L+1}Px),
\]
possibly with further linear coordinates. Images for a fixed
$\lambda$ are graphs of the preceding kind. If two distinct
constants give a common nonzero point, its preimages lie on the
marked lines in $\ker P$. In particular, compatibility of the
functions between these different graph families is a question
only about those lines.
\end{lemma}
\begin{proof}
Equality of first coordinates in the first assertion gives $x=y$,
which proves compatibility.

For the second assertion, write $u=\lambda^{2L}x$ for the common
principal coordinate. The two auxiliary coordinates are
$\lambda Pu$ and $\lambda'Pu$. Their equality and
$\lambda\ne\lambda'$ give $Pu=0$. Hence both nonzero preimages
are in $X\cap\ker P$. No transversality of the different ambient
graphs is required.
\end{proof}

\subsection{Joining the models at exceptional directions}

We describe the inductive step in a form that also applies to the
ordinary homogeneous polynomial at the first vertex. At a given
exceptional direction the coordinates of the corresponding successor
model remain visible; the transverse coordinates of the other
successor models tend to zero at the relevant scale. The full vectors,
including the remaining scalar coordinates, determine whether two
limiting cones meet and whether their functions agree there.

Fix the common even degree $D>2$ and the integer $L$ supplied by
Lemma~\ref{sg:global-degree}. The successors already have their finite
source presentations. We use (D1)--(D8) with the lower-limit comparison
\eqref{sp:comparison-C1}. By Lemma~\ref{sc:relative-consequences},
the full exterior assertion \eqref{sp:exterior-vector} follows
from these conditions. No comparison of source values is assumed
in the exterior region, and no change of degree is made in the
induction below.

The common attachment argument concerns a face \(Q(f,t)\) of
weight \(2M=2(ka+K)\), with \(K\ge0\), and distinct exceptional
coefficients \(c_1,\ldots,c_s\). Write
\[
 f_i=f-c_it^a,\qquad
 \lambda=\sum_i e_i\le k,\qquad h=k-\lambda,\qquad
 B_i=M-ae_i>0.
\]
All rational powers have their specified finite parameter covers.
The successors have parameters \((e_i,B_i)\) and preceding slope \(a\).
In the relative application \(K>0\), a preceding slope \(0<b<a\)
is fixed: the assertion about the zero fiber is required in a fixed narrow weighted neighborhood
\(|f|\le\varepsilon|t|^b\), and the comparison of values is
required on sequences \(f/t^b\to0\), \(t\ne0\).
In the ordinary application \(K=0,a=1\), the coordinates
\((f,t)\) are fixed linear source coordinates, \(t=0\) is
nonexceptional, and both assertions are required on a full
neighborhood. These two source regions are kept distinct.
Let \(g_i\) be their corrected functions and put
\[
 H=\prod_i g_i^{e_i},\qquad S_i=g_i^{e_i}t^{B_i},\qquad
 S_0=Ht^{K+ah},\qquad
 E_Q=|t|^{2K}|H|^2(|f|^2+|t|^{2a})^h.
\]
The complementary factors are
\[
 J_i=\gamma_i^{-1}(H/g_i^{e_i})t^{K+ah},\qquad
 \theta_i=J_i/t^{B_i}.
\]
They satisfy the identity after clearing powers
\begin{equation}
                  \theta_iS_i=\gamma_i^{-1}S_0.
 \label{ua:scalar-product}
\end{equation}
Here \(\gamma_i\ne0\) normalizes the uncorrected complementary
product at \(f_i=0\). On an entry sequence \(f_i/t^a\to0\),
the factor \(\theta_i\) has, after a subsequence, a nonzero finite
limit. Its possible limits form a finite set.

The whole ordinary coordinate vector of successor \(i\) is denoted by
\(x_i\), and its distinguished scalar coordinate by \(z_i\). Thus
\[
 z_i^{D/2}=S_i,\qquad
 v_i=z_i^{N_i}
      =g_i^{e_i/d_i}t^{B_i/d_i},\qquad d_i=\gcd(e_i,B_i),\quad N_i=\frac{D}{2d_i}.
\]
For a marked-line occurrence \(\tau\) of this successor, write
\begin{equation}
                     x_i=\beta_{i,\tau}z_i.
 \tag{I1}
\end{equation}
The distinguished component of \(\beta_{i,\tau}\) is one.
Every transverse coordinate is zero on this vector. The complete
vector, including all nontransverse coordinates, is retained.

By Lemma~\ref{sc:linear-reduction} each successor may be assumed to have
at most five coordinates, including at most two transverse coordinates.
Let $\mathcal P_i$ be the projection onto these transverse coordinates.
Choose one generic root $\Lambda_i^{LD}=\theta_i$ on each compatible
finite extension and put
\begin{equation}
 \widehat x_i=\Lambda_i^{2L}x_i,\qquad
 x_i^+=\Lambda_i\mathcal P_i(\widehat x_i).
 \tag{I2}
\end{equation}
Lemma~\ref{sc:phase-mates} gives the integral principal coordinates
and transverse products $\Lambda_i\widehat x_{i\nu}$. The principal
source powers are $\widehat F_{i\nu}=\theta_iF_{i\nu}$; both sets of
coordinates have the estimates (S8)--(S11).
In particular,
\begin{equation}
 \widehat z_i=\Lambda_i^{2L}z_i,\qquad
 \widehat z_i^{D/2}=\gamma_i^{-1}S_0,\qquad
 \widehat z_i^{D/(2d_i)}=\Lambda_i^{LD/d_i}v_i.
 \tag{I3}
\end{equation}
The last equality is an exact component equation, with its
stronger versions on the specified covers of the successor. No
independent choice of a root of a powered equation is made.

\paragraph{The initial cone.}
We shall apply the same argument to the weighted root, the ordinary
root, and the scalar root at saturation. The data required from the
root alone are the following.

\begin{enumerate}
\item[(R1)] On a finite dominating extension of the successor source,
there is a holomorphic root vector \(\Phi_0\), containing a scalar
coordinate \(C\), such that
\[
 C^{D/2}=S_0,\qquad \|\Phi_0\|^D\asymp E_Q.
\]
Its homogeneous root components carry the specified
functions supplied by the single-root construction. They satisfy
the regularity and nonharmonicity conditions in (D2).
The root equations and all their coherent component relations
are retained.

\item[(R2)] For every sequence with \(t\ne0\) and
\(f/t^a\to c\in\mathbb P^1\setminus\{c_1,\ldots,c_s\}\),
a subsequence satisfies
\[
 \frac{\Phi_0}{\|\Phi_0\|}\longrightarrow \xi_0\in R_\alpha,
 \qquad
 \frac{Q}{\|\Phi_0\|^D}\longrightarrow q^0_\alpha(\xi_0).
\]
These are assertions about the root vector alone. The simultaneous
scalar relations at the limit are those of its specified phase
component, including the unlocalized successor primitives.

\item[(R3)] On a sequence entering \(f_i=0\), if \(C\ne0\), the
ratios \(\Phi_0/C\) approach, after a subsequence, one of finitely
many vectors \(a_\rho\) defining the marked \(i\)-th divisor lines,
with \(C(a_\rho)=1\). The complementary equations give, after
passing to a subsequence,
\[
 v_i/C^{D/(2d_i)}\to\chi\ne0,\qquad
 \theta_i\to\theta_{i,0}\ne0,\qquad
 \theta_{i,0}\chi^{d_i}=\gamma_i^{-1}.
\]
For a nonsaturated root the constants are determined by the marked
root vector; at saturation they retain the complementary phase
tuple and the reduced primitive relation (S29). The inactive
phases of the corrected factors are retained. The active phase may be invisible
in the root vector and is a label, not a phase limit required on
an sequence approaching the selected exceptional direction. For every parent occurrence of the active
successor, its phase can be used as that label without changing the
marked vector or the complementary equations. With this choice the
root restriction is the specified scalar polynomial of that occurrence
in the unlocalized primitive $v_i$. If $C=0$ in this region,
$\Phi_0=0$.

\item[(R4)] For $h>0$, distinct root phase groups meet off zero
only on finite marked lines. At such a complex line only its selected
successor can have an invisible phase; the complementary
primitive and cofactor are fixed by the retained root coordinates.
When the complete selected successor nontransverse vectors coincide,
(S15) identifies their specified scalar polynomials. Additional root
copies over each fixed phase component with its specified function are linear graphs
with that same pulled-back function.
When \(h>0\), marked lines for distinct successors are
distinct. When \(h=0\), the scalar parameter before adding the nontransverse
vectors is not a single base equipped with the specified function. Compatibility is asserted
for the complete scalar lines, and is supplied by
Lemma~\ref{sc:saturated-compatibility}.
\end{enumerate}

The assertions (R1)--(R4) concern only a single root and its marked
divisors. They do not assume the limiting vector or the source-value
assertion for the attached collection. Their verification for the
two root geometries is given below.

\paragraph{The line towards the preceding vertex.}
\label{ua:outgoing-root-data}
A weighted root also has lines towards the preceding vertex with a retained scalar,
a transverse coordinate, and functions determined by the entire
nontransverse vectors. For \(h>0\),
\[
 \begin{gathered}
 z=A,\qquad z^{D/2}=g^kt^K=f^hHt^K,\\
 \Phi_0/z\longrightarrow\beta_0,\qquad C/z\longrightarrow0
 \quad\text{when } |f|/|t|^a\longrightarrow\infty,
 \end{gathered}
\]
with the compatible limiting value of \(g/f\).
At saturation, take \(C=z\) as the outgoing scalar with the
exact primitive equations (S23).
These assertions in the preceding parameter are not needed at the ordinary root.

\paragraph{The union of the cones.}
The following finite choices define the target family; the order of
the choices matters. For a nonsaturated root, begin with one specified
phase component at a time, retaining the phases of its corrected factors. If the
uncorrected base is reducible, take its irreducible components;
smoothness off zero makes their punctured parts disjoint. Choose one
occurrence of each successor's marked lines with the corresponding
phase of the corrected factor and choose all scalar constants $c_i'$ satisfying
$(c_i')^{D/2}=\gamma_i^{-1}$. On a root graph, put
\[
 \widehat z_i=c_i' C,\qquad
 (c_i')^{D/2}=\gamma_i^{-1},\qquad
 \widehat x_i=\beta_{i,\tau_i}c_i'C,\qquad x_i^+=0.
\]
The cofactor \(\theta_i\) can vary along a root component.
Only at a marked divisor is its limiting root \(\Lambda_{i,0}\)
a constant. No constant cofactor equation is imposed on the
whole root component. These are whole linear graph families over
one fixed phase component with its specified function, not over the union of all
uncorrected phase components. Two distinct phase components may
have different scalar polynomials before the nontransverse vectors are
included; they are not yet joined. At saturation the root graphs
are scalar lines with the functions (S20), one for each permitted
phase tuple and choice of the constants $c_i'$. Only the resulting
full lines with equal scalar polynomials are identified. Their
compatibility is proved in Lemma~\ref{sc:saturated-compatibility}.

Next take a marked root vector $a_\rho$ for successor $i$ and fix the
inactive successor occurrences and their scalar constants, consistently
with the complementary root phases. At a nonsaturated divisor let
$\chi$ and $\theta_{i,0}$ be the constants of (R3). At saturation
choose all the values of $\chi$ allowed by (S29) for the chosen
inactive phases. Write the parameter at successor $i$ as $\tau$, with $t=\tau^{q_i}$
(the composition of all specified covers), and put
\[
 d_i^*=\gcd(e_i,q_iB_i),\quad
 r_i^*=d_i^*/d_i,\quad N_i^*=D/(2d_i^*),\quad
 v_i^*=g_i^{e_i/d_i^*}\tau^{q_iB_i/d_i^*}.
\]
Thus $N_i=r_i^*N_i^*$ and $(v_i^*)^{r_i^*}=v_i$ by
Lemma~\ref{sc:parameter-transport}. The degree and $L$ are divisible
as required for Lemma~\ref{sc:scalar-root-chain}. For each $c_i'$
retain the solutions
\begin{equation}
 \Lambda_{i,0}^{LD/d_i}=(c_i')^{N_i}/\chi .
 \tag{I3a}\label{sc:matching-root-choice}
\end{equation}
The equation at the strongest index on the specified cover is
\begin{equation}
 \Lambda_{i,0}^{LD/d_i^*}\chi^*=(c_i')^{N_i^*},
 \qquad (\chi^*)^{r_i^*}=\chi .
 \tag{I3b}\label{sc:matching-covered-root}
\end{equation}
The preceding lemma proves their compatibility, since
$\theta_{i,0}\chi^{d_i}=\gamma_i^{-1}$. It also gives
$\Lambda_{i,0}^{LD}=\theta_{i,0}$. Allowing all labels
$\chi^*$ satisfying the power equation does not enlarge the set
of roots of (I3a); for a fixed root every higher label is forced.
At a given source component only its compatible labels are used.
All intermediate equations are powers of the strongest one.
The linear images below use (I3a); the stronger equations, with
their actual labels, are retained on the source.

To attach successor \(i\) at the marked root vector \(a_\rho\), use
the scalar principal map in (I2) and define
\[
 C_i(x_i)=(c_i')^{-1}\Lambda_{i,0}^{2L}z_i.
\]
The entire successor collection is embedded by
\begin{equation}
 \begin{gathered}
 x_{\rm root}=a_\rho C_i(x_i),\qquad
 \widehat x_i=\Lambda_{i,0}^{2L}x_i,\qquad
 x_i^+=\Lambda_{i,0}\mathcal P_i(\widehat x_i),\\
 \widehat x_j=\beta_{j,\tau_j}c_j'C_i(x_i),\qquad
 x_j^+=0\quad(j\ne i).
 \end{gathered}
 \tag{I4}
\end{equation}
The function on this image is obtained from the function on the
successor collection by composition with the inverse of the embedding.
In particular the complex multiplier is not replaced by its modulus.
For this choice of complementary data the entire successor collection
is used, not just components incident to one selected parent
occurrence. On each of its marked lines the active root phase is
filled in by that occurrence using (R3); it need not be the same
phase label on different complex lines of this copy. The map (I4) itself is
independent of this invisible active label. A root graph carries
its original root function. All choices involve only finite sets of
constants. All scalar identities are imposed before taking the closures of the graphs, and independent roots of eliminated power equations do
not replace the coherent graphs.

\begin{theorem}[Attachment at finitely many exceptional directions]
\label{ua:attachment}
\label{sc:unified-attachment}
\label{sg:target-incidence}
Suppose the successors satisfy (D1)--(D8) at the fixed common degree,
and the root satisfies (R1)--(R4).
In the relative case assume also the
\hyperref[ua:outgoing-root-data]{outgoing root data} stated above,
including the retained scalar and primitive equations, transverse
coordinate, and outgoing data for the nontransverse coordinates.
Then (I1)--(I4) give a finite holomorphic correspondence, a complete
holomorphic coordinate map
\[
 F=(\Phi_0,\widehat x_1,x_1^+,\ldots,\widehat x_s,x_s^+),
\]
and a finite algebraic family of cones satisfying (D2), with functions
agreeing on every intersection. In the relative case the outgoing
scalar data and transverse zero set of (D5)--(D6) are preserved.

In the relative case, the zero set of the complete map over a
sufficiently narrow weighted neighborhood at the preceding slope
is precisely the fiber over the origin. In the ordinary case \(K=0,a=1\), with a
nonexceptional complement \(t\), it has no punctured zero on
a full neighborhood.

Let \(A\) be the same source polynomial used by the successors.
Consider all entry sequences in the relative case, or all
sequences tending to the origin in the ordinary case. Suppose that
for sequences in the specified class, away from entry into the
exceptional coefficients,
\begin{equation}
                         A-Q=o(E_Q).
 \label{ua:root-error}
\end{equation}
Every sequence in the specified class has a subsequence satisfying
\eqref{sp:comparison-C1} for the full map \(F\).

In the relative case, (D8) holds; in fact the full exterior assertion
\eqref{sp:exterior-vector} holds. More precisely, in the current coordinate after the finite
same-order centerings, it holds whenever \(t\ne0\) and
\(|f|/|t|^a\to\infty\), without an assumption about the normalized
source value on that larger region.
\end{theorem}

\begin{proof}
We first determine the intersections of the cones and the zero set
of the coordinate map. The comparison of values is then proved by
considering sequences away from, or approaching, an exceptional
direction.

\paragraph{Integral equations and complementary factors.}
Begin with the reduced dominating components of the fiber product
of the successor correspondences and the root extensions in (R1).
On each generic component use the single root of (I2) for the
whole successor. By (S13) the principal and transverse auxiliary
products are integral, including when $K=0,a=1$.
Lemma~\ref{sg:finite-adjunction}, applied to the integral products
rather than to a possibly meromorphic $\Lambda_i$ itself, gives
a finite correspondence dominating the base. The simultaneous
primitive identities (I3) hold there by their generic identities. This proves the asserted realization on a finite holomorphic correspondence.

The estimates (S8)--(S11) hold for the principal and auxiliary
products. Taking the minimum of the positive exponents for the
transverse coordinates gives, in a sufficiently narrow weighted
neighborhood of $c_j$, $j\ne i$,
\begin{equation}
 \|\widehat x_{i,\rm tr}\|^D+\|x_i^+\|^D
       \le C|t|^{\delta_i}E_Q,\qquad \delta_i>0.
 \label{ua:inactive}
\end{equation}
The same argument with (S11) gives decay in the exterior
$|f|\ge R_0|t|^a$. Both estimates are product estimates, including
on the corrected zero curves of the other successors. The outgoing
cleared estimates (S3) are precisely (S10); the choice of $L$ in
Lemma~\ref{sc:single-localizer} ensures the required strict inequalities.
Empty auxiliary tuples require no estimate.

\paragraph{Intersections of the cones.}
Use the graph families just defined. We prove compatibility of the
full lifted vectors before treating any union of different families
as a collection with compatible functions.

There are four possibilities: two initial graphs, an initial graph
and an attached graph, two graphs associated with the same successor,
and two graphs associated with different successors. All arguments
below concern the entire algebraic cones, including points which
are not limits of source sequences. The common vertex has function
value zero by homogeneity, so we consider only nonzero intersections.

\emph{Two initial graphs.}
In the nonsaturated case, equality of two full vectors first gives
equality of their root coordinates. On one fixed root phase
component, all extra coordinate choices are linear graphs over that
component with the same specified function. If the root phase
components differ, (R4) puts the common root vector on a finite
marked line with $C\ne0$. The nonvanishing root coordinates determine
all complementary phases. In every successor block equality of the
distinguished coordinates gives $c_j'C=\widetilde c_j'C$ and hence
$c_j'=\widetilde c_j'$. Equality of the complete blocks then gives
\[
 \beta_{j,\tau_j}=\beta_{j,\widetilde\tau_j}.
\]
In particular, for the selected successor $i$, (S15) identifies the
polynomials $P_i(\zeta_{i,\tau_i}^{-e_i/d_i}u)$ and
$P_i(\zeta_{i,\widetilde\tau_i}^{-e_i/d_i}u)$ for every $u\in\C$.
The complementary primitive $v_i=\chi C^{N_i}$ is fixed by the
common root vector; substituting this value proves equality of the
two root restrictions. This reasoning does not require the two
invisible active phase labels to coincide. At saturation a nonzero
full root vector necessarily has $C\ne0$, and the same blockwise
equalities identify all constants $c_j'$ and normalized vectors.
The restrictions then agree by (S18)--(S20), as an identity on the
whole scalar line. Distinct full scalar root lines are disjoint off
zero. This proves compatibility of the complete initial family.

We next verify the function of an arbitrary successor copy on each of its
marked lines. At a nonzero point of such a complex line let $\tau$ be one of
its retained occurrences. The normalized active coordinate vector in (I4) is
$\beta_{i,\tau}$ and its scalar satisfies $\widehat z_i=c_i'C$.
Use the matching equation \eqref{sc:matching-root-choice}; its
compatibility with the stronger equation on the successor's cover was
proved in Lemma~\ref{sc:scalar-root-chain}. Transport of the
primitive polynomial under the same cover is
Lemma~\ref{sc:parameter-transport}. The restriction of the transported successor function is
therefore
\[
 P_i\left(\zeta_{i,\tau}^{-e_i/d_i}
        \Lambda_{i,0}^{-LD/d_i}(c_i')^{N_i}C^{N_i}\right)
 =P_i\left(\zeta_{i,\tau}^{-e_i/d_i}\chi C^{N_i}\right).
\]
By (R3) the active label $\zeta_{i,\tau}$ can be used in an
initial graph with exactly this full vector. To be explicit, in
the nonsaturated case only one pair $R_\alpha,T_\alpha$ in the
selected divisor is zero. Keep all nonzero pairs and choose the
invisible phase at this pair so that
\[
 \nu_\alpha^p=\zeta_{i,\tau}
      \bigg/\prod_{\beta\in I_i\setminus\{\alpha\}}\nu_\beta^p,
\]
where $p$ is the corresponding root exponent and $I_i$ is the
set of indices of the selected divisor cluster. This is a permitted
choice by the root-of-unity condition verified in
Proposition~\ref{ua:weighted-root-data}. The complementary
primitive and cofactor omit the active cluster, so they are not
changed by this choice. Keep the inactive occurrences and scalar
constants and take $\tau$ as the active occurrence. In the saturated
case (S29) gives the same assertion, with the scalar line indexed
by that phase tuple. The restriction of the resulting initial graph
is in both cases the polynomial on the right of the displayed
identity above. Thus every nonzero image of a marked line in any successor copy
lies in a root graph with the identical scalar polynomial. In particular
all choices of labels of that complex line give the same transported polynomial.
For every retained value of $\Lambda_{i,0}$ the matching equation
(I3a) gives this same comparison with its matching root graph.

\emph{An initial graph and an attached graph.}
At their intersection the transverse principal and auxiliary
coordinates of the successor vanish. By (D5) its preimage is a marked
line or zero, and at a nonzero point its distinguished scalar is
nonzero. The preceding argument supplies a matching root graph
through that point. All other root graphs through that point have
its scalar polynomial by the already proved root compatibility.
This gives the required function equality and the prescribed
matching line for every such intersection.

\emph{Two graphs associated with the same successor.}
Let $x,y$ be the two preimages in its collection, and let $\lambda$
and $\lambda'$ be their localization constants. Equality in the
principal block and in the additional block gives
\[
 w=\lambda^{2L}x=(\lambda')^{2L}y,
 \qquad \lambda\mathcal P_iw=\lambda'\mathcal P_iw.
\]
If $\lambda=\lambda'$, then $x=y$; the original functions agree
at this point by (D2), regardless of the other linear graphs or
of the components containing $x$. This argument also applies when
$z_i(x)=0$. If $\lambda\ne\lambda'$, then $\mathcal P_iw=0$.
By (D5), $x$ and $y$ are on marked lines, and at a nonzero
intersection their distinguished scalars are nonzero. Each of the
two images has an initial graph through the common point, by the
preceding comparison of marked-line polynomials. The two initial
graphs have agreeing functions by the first case. Hence the two
attached functions agree, even if their complementary phase tuples
differ. These are precisely the conclusions of the linear graph
argument in Lemma~\ref{sc:linear-graph-incidence}, including the
portion where the distinguished scalar vanishes.

\emph{Two graphs associated with different successors.}
For indices $i\ne j$, the transverse block belonging to $i$ is
zero on the graph of $j$, and conversely. Equality of full vectors
therefore places both preimages in the respective transverse zero
sets. By (D5) each is either zero or on a marked line. For $h>0$
the two initial divisor lines are distinct, so equality of their
root projections $a_\rho C_i(x)=a_{\rho'}C_j(y)$ forces both
scalars to be zero. Then $z_i(x)=z_j(y)=0$ by (I4); by (D5) both
preimages must be zero. Thus in this case there is no nonzero
intersection. At saturation, a nonzero intersection is on the
images of two marked lines. Each is contained in an initial graph
with the same scalar polynomial as the attached function. The
first case, or equivalently (S18)--(S20), identifies these two
polynomials. This completes the four cases. In particular the
functions agree on the whole union of the constructed cones, not
merely on intersections that can be approached simultaneously on
the source.

Every component is an injective linear image of a root or a successor
component, so the regularity, algebraicity and nonharmonicity
conditions in (D2) are inherited. No compatibility of transverse
jets is required at intersections.

The outgoing transverse coordinates are the root coordinate
\(C\) and the inherited transverse coordinates when \(h>0\),
together with the localized successor nontransverse coordinates, which are then
transverse to the preceding vertex. At saturation they are the inherited
successor transverse coordinates. Their common zero set is exactly the required union of marked
lines and the vertex. Indeed, for $h>0$, on an initial graph the
condition $C=0$ is precisely the union of the lines towards the
preceding vertex; all attached blocks vanish there. On a graph
of a successor, vanishing of the new transverse coordinates
forces the entire active principal block to vanish (both its
transverse and its remaining coordinates). Since its multiplier
is nonzero, its preimage is zero. At saturation, on an initial
scalar graph all transverse blocks vanish, whereas on an attached
graph they vanish precisely when the original transverse block
of its successor does. By (D5) this is a marked line or zero, and
the nonzero marked-line images are in the initial scalar family
by the compatibility argument above. Thus no other line or point
is introduced into the transverse zero set. The function on a line towards the preceding vertex is determined by the root
nontransverse ratios when \(h>0\), and by
Lemma~\ref{sc:saturated-compatibility} when \(h=0\). This proves
(D5)--(D6) for the attached collection.

\paragraph{The zero fiber.}
In the relative weighted neighborhood away from the origin, \(t\ne0\). If every \(g_i\)
is nonzero, \(E_Q>0\). If \(g_i=0\), distinct initial coefficients
ensure \(g_j\ne0\) for \(j\ne i\), and this point belongs to the
fixed narrow weighted neighborhood for successor \(i\). Its complementary factor is
nonzero and its complete active coordinate vector is retained.
The successor assertion about the zero fiber therefore gives \(F\ne0\).

The same argument applies when \(t\ne0\) at an ordinary root.
When \(t=0\) and the source point is nonzero, all exceptional
linear forms are nonzero, because the complement \(t\) was
chosen nonexceptional. The corrected factors are nonzero there
as well. Hence \(E_Q>0\). The cleared bounds show that every
coordinate tends to zero over the origin. This proves the
respective zero assertions.

For the comparison of normalized values we may now restrict to
$t\prod_i g_i\ne0$. Indeed this is dense on each dominating
component by the product presentations. The zero-fiber assertion
proved above ensures continuity of the normalized quantities on
the punctured region. Apply Lemma~\ref{sc:normalized-limit-lemma},
preserving $f/t^b\to0$ in the relative case and, when needed,
the projective limit of $f/t^a$. On each specified parameter cover
these ratios are continuous where $t\ne0$. At an ordinary point
with $t=0$ no entry condition is imposed; take a subsequence of
the approximating points instead. This also covers sequences on
corrected zero curves. All divisions below are on the dense locus;
no division of a limiting vector by a zero coordinate is needed.

\paragraph{Limits away from exceptional directions.}
Take a sequence with \(t\ne0\), and first suppose that
\(f/t^a\to c\in\mathbb P^1\setminus\{c_1,\ldots,c_s\}\).
Put \(r_0=\|\Phi_0\|\). By (R2) and \eqref{ua:root-error},
a subsequence has
\[
 \Phi_0/r_0\to\xi_0\in R_\alpha,\qquad
 A/r_0^D\to q^0_\alpha(\xi_0).
\]
For every successor, \(\liminf|f_i/t^a|>0\). Its exterior assertion
\eqref{sp:exterior-vector} gives
\(x_i/z_i\to\beta_{i,\tau_i}\), with its compatible
phase, and \(z_i\ne0\) eventually. The phase agrees with that in the initial choice of roots: in the ordinary case (O3) gives
\((T_i/R_i)^M=g_i/f_i\), and in the weighted case (W11)--(W12) give
\(\prod_j(T_{ij}/R_{ij})^M=g_i/f_i\). At saturation it is the phase
used in (S20). These identities apply on the dense locus on
nonexceptional scales, and also to every inactive successor at an
active-entry limit. All localized transverse
principal and auxiliary coordinates are negligible relative to \(r_0\):
on bounded nonexceptional scales this is (S9), and at infinity
it is (S11) in Lemma~\ref{sc:weighted-localization}.

Every nontransverse coordinate has the exact cleared identity
\begin{equation}
 \frac{\widehat x_{i,\rm bg}}{\widehat z_i}
       =\frac{x_{i,\rm bg}}{z_i},\qquad
 \widehat z_i=c_i'C .
 \label{sp:exterior-background-ratios}
\end{equation}
Use the product identity, rather than its quotient form, when
\(\widehat z_i=0\). After fixing the finitely many roots \(c_i'\),
these identities show that
\[
                      F/r_0\longrightarrow L_0\xi_0,
\]
where \(L_0\) is the linear map defining the corresponding graph over the initial cone.
It is injective because it retains the root coordinates, and its
function is \(q^0_\alpha\). Lemma~\ref{sc:normalized-limit-lemma}
therefore proves \eqref{sp:comparison-C1} for the full map.
This argument includes the direction at infinity; it has not discarded
nontransverse coordinates whose squared powers are comparable to \(E_Q\).
In particular, at an ordinary root with \(|t|/\|z\|\to0\),
the cleared exterior estimate still controls the transverse
coordinates even when their cofactors have poles. If \(h>0\),
\(|C|^D/E_Q\asymp(|t|/\|z\|)^{2h}\to0\), and all
nontransverse coordinate vectors vanish on the root scale. If \(h=0\), their
full nonzero vectors are retained by \eqref{sp:exterior-vector} and the displayed
product identities. The preceding density argument supplies
the points lying exactly on \(t=0\).

\paragraph{Approach to an exceptional direction.}
Suppose now \(f/t^a\to c_i\). The tangential polynomial at the $i$-th successor is
exactly \(A_i(f_i,t)=A(f_i+c_it^a,t)\), with the additional parameter
substitutions interpreted on the specified covers.
Put \(r_i=\|x_i\|\). The successor source assertion supplies
a subsequence such that
\[
 x_i/r_i\to y\in X_{i\alpha},\qquad
 \liminf A/r_i^D\ge q_{i\alpha}(y),\qquad \|y\|=1.
\]
The active cofactor tends to a nonzero value, so (I2) gives
the limits of the active scalar and of the auxiliary coordinates.
On this region the complementary factors have nonzero leading
values, so
\[
                 E_Q\asymp|S_i|^2=|z_i|^D\le r_i^D.
\]
This controls the root coordinates and, by \eqref{ua:inactive}, every
inactive transverse coordinate vector on the successor scale.

We identify the remaining coordinate vectors on the dense locus just specified,
where $C$ and $z_i$ are nonzero. Pass to a subsequence on which
$c_i'=\widehat z_i/C$ is constant, $\Lambda_i\to\Lambda_{i,0}\ne0$,
and (R3) gives the marked root vector and the constants $\chi$ and
$\theta_{i,0}$. These ratios may be formed even if $z_i/r_i\to0$.
The exact identity
\[
 (c_i')^{N_i}=\Lambda_i^{LD/d_i}\,v_i/C^{N_i}
\]
from (I3) yields (I3a) upon taking the limit. In particular the limiting
outer root is one of the solutions in
\eqref{sc:matching-root-choice}. Now
\[
 C/r_i=(c_i')^{-1}\Lambda_i^{2L}(z_i/r_i),\qquad
 \Phi_0/r_i=(\Phi_0/C)(C/r_i).
\]
These identities give the root coordinates of (I4), whether or not its
limiting scalar is zero. In the zero-scalar case the limit is zero;
no division of a limiting vector by a zero scalar is involved.
On the same subsequence, the exact identity at the index $d_i^*$
in Lemma~\ref{sc:scalar-root-chain} supplies the limit
\[
 \chi^*=\lim v_i^*/C^{N_i^*}
       =(c_i')^{N_i^*}\Lambda_{i,0}^{-LD/d_i^*}.
\]
In particular $(\chi^*)^{r_i^*}=\chi$, and the actual source
label satisfies (I3b). The same holds for all intermediate covers.

For an inactive successor \(j\), \(f_j/t^a\to c_i-c_j\ne0\).
Its exterior assertion \eqref{sp:exterior-vector} yields \(x_j/z_j\to\beta_{j,\tau_j}\), with
\(z_j\ne0\) eventually. Its localized nontransverse vector satisfies
\[
 \frac{\widehat x_{j,\rm bg}}{r_i}
   =\frac{c_j'C}{r_i}\,\frac{x_{j,\rm bg}}{z_j}.
\]
This identity remains valid when the outer cofactor vanishes,
because both localized factors then vanish as cleared products.
The inactive transverse principal and auxiliary coordinates are
\(o(r_i)\) by \eqref{ua:inactive}. Consequently
\[
                         F/r_i\longrightarrow L_i y,
\]
where \(L_i\) is precisely (I4), with its simultaneous
component conditions. Its active coordinate vector is invertible, so
\(L_i y\ne0\) and \(\|F\|/r_i\to\|L_i y\|>0\).
Its function is the original successor function under \(L_i\).
Lemma~\ref{sc:normalized-limit-lemma} proves \eqref{sp:comparison-C1}.
This covers corrected zero curves and every transition rate within
the successor.

\paragraph{The line towards the preceding vertex.}
The two cases above exhaust the source-value problem. The
outgoing-coordinate assertion is separate and needs no estimate
for \(A\). Work in the current centered coordinate and suppose
\(|f|/|t|^a\to\infty\). All corrected factors have coherent
limits \(g_i/f\to\zeta_i\), and the root energy is comparable
to \(|f|^{2k}|t|^{2K}\). The exterior estimate makes every
localized successor transverse coordinate negligible in this scale.
If \(h>0\), the outgoing root equations give
\[
 \frac{|S_0|^2}{|g^kt^K|^2}
       =\left|\frac{t^a}{f}\right|^{2h}\longrightarrow0.
\]
Thus the entire successor nontransverse coordinate vectors vanish in the outgoing
normalization. The direct root vector and its exact outgoing
primitive give the coherent parent occurrence and its scalar
polynomial by \eqref{sg:outgoing-separator}.

At saturation \(S_0=g^kt^K\). Each successor supplies its full
marked-line vector by \eqref{sp:exterior-vector}, and
\eqref{sp:exterior-background-ratios} retains all localized
nontransverse coordinates over that same scalar. Equations (S18)--(S20) and (S23)
give one coherent parent occurrence and the phase of its corrected factor.
No comparison of source values outside an entry region is used.
The exterior hypothesis at a preceding slope \(b<a\) implies
the present centered exterior condition. Removed centerings are
negligible under that old hypothesis, so the resulting statement
also has its required interpretation in the preceding coordinate.
\end{proof}

\subsection{Verification for weighted and ordinary faces}

It remains to verify the hypotheses for the initial cone in the two
situations in which the preceding theorem is used. In both cases the
limiting functions and their transverse jets have already been computed;
we check that the scalar equations also have the required form.

\begin{proposition}[The initial models and their marked lines]
\label{ua:weighted-root-data}\label{ua:ordinary-root-data}
At a relative vertex with $K>0$, the weighted construction (W1)--(W19),
or the scalar construction (S16)--(S23) when $h=0$, satisfies
(R1)--(R4) and the conditions in the preceding parameter stated above. At the first,
ordinary vertex, assume every exceptional half-order $k_i<m$.
Fix the linear coordinates $(f,t)$ in which the exceptional lines
are $f=c_it$, with $t$ nonzero along each punctured exceptional
line. Assume that the relative successors are given in the coordinates
$(f_i,t)=(f-c_it,t)$, with any further covers and centerings already
transported back to these coordinates. Then the same assertions
(R1)--(R4) hold for the ordinary construction (O1)--(O7) or its
scalar case, with
\[
                 k=m,\quad K=0,\quad a=1,\quad e_i=k_i.
\]
No condition in the preceding parameter is needed at this vertex.
\end{proposition}
\begin{proof}
In the ordinary case use the linear coordinates $(f,t)$ fixed in the
construction of the contact tree, before any relative successor was
constructed. In particular $\ell_i=f-c_it$ is its specified
normalization. In these coordinates the normalization constant for
the complementary product is
\[
 \gamma_i=\prod_{j\ne i}(c_i-c_j)^{k_j}.
\]
Indeed, at $f=c_it$, the quotient of each uncorrected factor
$\ell_j$ by $t$ is $c_i-c_j$. The same linear forms $\ell_i$ and
parameter $t$ occur in the defining equations of the ordinary model
and in the product presentations of the corrected successor functions.
The auxiliary axes of Lemma~\ref{sg:ordinary-root} are chosen
separately, avoiding both the exceptional lines and $t=0$; they do
not change the coordinates of the successors.
Thus the complementary factor (S6) becomes
\begin{equation}
 \theta_i=\frac{\gamma_i^{-1}\prod_{j\ne i}g_j^{k_j}}
                    {t^{\sum_jk_j-k_i}} .
 \tag{S31}
\end{equation}
We first treat $h>0$, and then give a single proof of the saturated
case for both types of vertex.

\emph{The powers and the energy for $h>0$.}
For a weighted vertex, (W5)--(W6) and Lemma~\ref{sg:common-degree}
give $\Phi_0=(A,C,R,T)$,
\[
 A^{D/2}=f^hHt^K=g^kt^K,\qquad C^{D/2}=Ht^{K+ah},
 \qquad \|\Phi_0\|^D\asymp E_Q.
\]
All the equations on parameter covers, including (W11), are
retained in this construction. For an ordinary vertex take the
root exponent $N=Jm>2$, so $D=2Nh$, and adjoin $C$ by (O5).
Equations (O4)--(O7) give $C^{D/2}=Ht^h$ and the same norm
comparison, since $\|(f,t)\|\asymp\|z\|$. Near its $i$th
punctured divisor the scalar equations are
\begin{equation}
 \begin{gathered}
 v_i=\frac{(t')^{(m-k_i)/d_i}}
              {\prod_{j\ne i}T_j^{Nk_j/d_i}},\qquad
 \theta_i=\gamma_i^{-1}
           \frac{\prod_{j\ne i}T_j^{Nk_j}}
                {(t')^{\sum_jk_j-k_i}},\\
 d_i=\gcd(k_i,m-k_i),\qquad N_i=D/(2d_i).
 \end{gathered}
 \tag{S33}
\end{equation}
For a weighted vertex these are replaced by (W8), (W13).
Both are identities for the actual source functions, with
$\theta_i v_i^{d_i}=\gamma_i^{-1}C^{D/2}$. This proves (R1).
Lemma~\ref{sg:phase-shadow} proves (R2) for both models, including
the nonexceptional direction at infinity. Its use is in the full
norm, not the norm of the uncorrected pair of coordinates.

\emph{Limits on a marked divisor for $h>0$.}
Consider an entry sequence $f_i/t^a\to0$ on the locus $C\ne0$.
In the ordinary case the exact equations give
\[
 \left(\frac{X_\ell}{C}\right)^N=\frac{z_\ell}{t},\qquad
 \left(\frac{R_j}{C}\right)^N=\frac{\ell_j(z)}{t},\qquad
 \left(\frac{T_j}{C}\right)^N=\frac{g_j}{t}.
\]
The right sides have finite limits after taking a subsequence;
the active corrected and uncorrected entries vanish, the other
exceptional entries do not. In the weighted case use (W12):
\[
 \left(\frac A C\right)^M=\frac X Y,\quad
 \left(\frac{R_\beta}{C}\right)^M=\frac{\ell_\beta(X,Y)}Y,
 \quad
 \left(\frac{T_\beta}{C}\right)^M=\frac{a_\beta}Y.
\]
Here $M$ denotes the root exponent in (W2), rather than the
half-degree of the face in (S6). Since
$(X/Y)^{\mathfrak n}=f/t^a\to c_i\ne0$, its limit after a
subsequence is one of the $\mathfrak n$ roots $\zeta_{ij_0}$.
The lifted index $\alpha=(i,j_0)$ is the only one with
$\ell_\alpha(X,Y)/Y\to0$. On the specified parameter component,
(W11) gives
\[
 \left(\frac{a_{lj}}Y\right)^{r_l}
 =\prod_\beta\left(\frac X Y-\zeta_{lj}
                  u_{l\beta}(Y)^{1/\mathfrak n}\right)^{m_{l\beta}},
 \qquad u_{l\beta}(0)=1.
\]
Thus $a_{lj}/Y$ has finitely many possible limits; precisely the
active entry is zero. For a nonactive lifted index,
$(a_{lj}/\ell_{lj})^{r_l}\to1$. This verifies the asserted
limits of all the ratios, including on the different parameter
covers, without ever dividing by the active factor.

We can now use one argument in the two cases. Write $p=N$ for
the ordinary root exponent and $p=M$ for the weighted one.
Denote by $I_i$ the indices belonging to the $i$th exceptional
direction (a singleton in the ordinary case). The limits of the
full root vector divided by $C$ are among finitely many vectors
$a_\rho$ with $C(a_\rho)=1$. All nonzero pairs $R_\beta,T_\beta$
fix their phase constants; at the sole vanishing pair $\alpha$
its phase is invisible in that vector. If the selected successor
occurrence has phase $\zeta_i$, choose the missing phase by
\[
 \nu_\alpha^p=\zeta_i\Big/\prod_{\beta\in I_i\setminus\{\alpha\}}
                                  \nu_\beta^p .
\]
Both numerator and denominator are $r_i$-th roots of unity, by
(S1) and the corrected product equations (in the ordinary case
the product in the denominator is empty). For the target family we allow all the phase graphs with
$\nu_\beta^{p r_l}=1$ for $\beta\in I_l$; this includes the
limits of every actual source component. The missing phase can
therefore be filled in on the target without requiring that this
choice be attained on a prescribed source component. It changes
neither the marked vector nor the complementary equations,
which omit the entire cluster $I_i$. Their values at that vector give
\[
 \frac{v_i}{C^{N_i}}\to\chi\ne0,\qquad
 \theta_i\to\theta_{i,0},\qquad
 \theta_{i,0}\chi^{d_i}=\gamma_i^{-1}.
\]
In the scalar $C$ the restriction of the root function is
$P_i(\zeta_i^{-e_i/d_i}\chi C^{N_i})$, by (O6)--(O7) or
(W8)--(W9). Thus the active phase is a label for the restriction,
not a claimed limit of $g_i/f_i$ on active entry. On this entry
region $E_Q\asymp|C|^D$, so $C=0$ implies $\Phi_0=0$.
This proves (R3).

Distinct root phase components have a nonzero intersection only
on a marked divisor: all the other pairs are nonzero and determine
their phases. The primitive and complementary factor are fixed on
that divisor, and the active successor nontransverse vectors identify the
restriction by (D6). The graphs over each fixed phase
component retain that component and its function, as in
Lemma~\ref{sc:linear-graph-incidence}. The marked lines for distinct
successors are distinct. These facts give (R4); their full
compatibility after attaching the successor nontransverse coordinates is precisely
the intersection argument in Theorem~\ref{ua:attachment}.

For the weighted vertex the conditions in the preceding parameter follow from
(W15), (W18) and Lemma~\ref{sg:paired-phases}: $A$ is the retained
scalar, $C$ has nonzero transverse differential on the outgoing
complex lines, and the full nontransverse ratios determine the scalar
polynomial. The labels in (W18a) include the actual exterior phase.
Lemma~\ref{sg:phase-shadow} gives the normalized limits there.

\emph{Equality in the multiplicity bound.}
For $h=0$ put $e=\gcd(K,e_1,\ldots,e_s)$, allowing $K=0$ at the
ordinary root. In both cases the equality in the multiplicity
bound gives (S16); in particular
\[
 Q=V_{2e}\left(t^{K/e}\prod_i f_i^{e_i/e}\right),\qquad
 T=t^{K/e}\prod_i g_i^{e_i/e},\qquad C^{D/(2e)}=T.
\]
At a relative vertex the stronger equation for $C=z$ is that
of (S23). At the ordinary root no such outgoing equation is
required. Thus $C^{D/2}=T^e=S_0$, and $|C|^D=E_Q$, proving
(R1). Away from the exceptional directions the corrected ratios
have their finite phase limits $\zeta_i$. Dividing the products
proves (R2) with the functions (S20).

On entry into the $i$th direction, the complementary factors satisfy
\begin{equation}
 T=c_i^0\Bigl(\prod_{j\ne i}\zeta_j^{e_j/e}\Bigr)
                     v_i^{d_i/e},\qquad
 P_i(\zeta_i^{-e_i/d_i}v_i)
                  =V_{2e}(\sigma_\zeta^{-1}T).
 \tag{S29}
\end{equation}
The first equality here is an identity of the limiting scalar
parameters, not an equation on the deformed source. Indeed, on
the dense locus the quotient
\[
 \frac{T}{v_i^{d_i/e}}=
 \prod_{j\ne i}(g_j/t^a)^{e_j/e}
 \longrightarrow c_i^0\prod_{j\ne i}\zeta_j^{e_j/e}
 =:c_{i,\zeta}\ne0.
\]
All possible limits $\chi$ of $v_i/C^{N_i}$ satisfy
$\chi^{d_i/e}=c_{i,\zeta}^{-1}$, and
$\theta_{i,0}=\gamma_i^{-1}c_{i,\zeta}^{e}$. Thus
$\theta_{i,0}\chi^{d_i}=\gamma_i^{-1}$. The second equality of
(S29) is the identity of scalar polynomials supplied by (S16)
and holds for every active phase label. This proves (R3) for
both types of vertex. Formulae (S18)--(S20) identify the functions
on complete scalar lines, giving (R4). At the relative vertex
$C=z$ is the outgoing scalar with the full nontransverse vectors
and labels of Lemma~\ref{sc:saturated-compatibility}.
\end{proof}

\subsection{Induction and comparison on a full neighborhood}

We can now apply the construction from the ends of the contact tree
towards its first vertex. The relative assertions apply in narrow
weighted neighborhoods. The last, ordinary step is different: it
must give comparison along every sequence tending to the origin.
This is the assertion needed in Theorem~\ref{sp:finite-comparison}.

\begin{theorem}[The relative construction on the finite contact tree]
\label{sc:weighted-attachment}
\label{sc:finite-relative-construction}
\label{sp:actual-comparison}
Fix the finite tree, its determining coefficients, and the common
exponents of Lemma~\ref{sg:global-degree}.
At every relative vertex with \(K>0\), assertions (D1)--(D8) hold
with at most five coordinates, of which at most two are transverse.
The construction depends only on the determining data and works for
every sufficiently long actual preparation realizing them.
\end{theorem}
\begin{proof}
Remove each finite string of multiplicity-preserving centerings
as in Lemma~\ref{sp:finite-continuation}. The remaining proper
successors have smaller half-order. We induct on this finite tree
at the one fixed degree. At a terminal vertex let \(Q\) be the
next complete face, of slope \(a>b\), and put \(M=ka+K\).
Use the permitted \(J\) with \(D=2JkM\), \(JM>2\).
Lemma~\ref{sg:terminal-profile} supplies the finite source
\[
 \begin{gathered}
 Y^{Jk}=t,\qquad X^{JM}=fY^{JK},\\
 q(X,Y)=Q(X^{JM}/Y^{JK},Y^{Jk})\quad(Y\ne0),
 \end{gathered}
\]
with \(g=f\), distinguished scalar \(z=X\), and exact primitive
\(X^{D/(2d)}=f^{k/d}t^{K/d}\). Its marked line is \(Y=0\),
with nontransverse coordinate \(X\), transverse coordinate \(Y\), and phase-one function. The fixed source functions are
\(F_X=f^kt^K\) and \(F_Y=t^M\); the latter has
\(\epsilon_Y=ka\), \(\mu_Y=M>kb+K\), and residual factor one.
The nontransverse estimate is \(|f|^k\le r_b^{kb}\).
Thus (D1)--(D6) hold. Since $g=f$ and $X=z$ is the only
nontransverse coordinate, (D8) holds directly. The transverse ratio
then tends to zero by Lemma~\ref{sc:relative-consequences}. In the weighted neighborhood at the preceding slope, away from the origin, \(t\ne0\), so
\(Y\ne0\), while both coordinates vanish over the origin.
Finally, the exact source identity \(q(X,Y)=Q(f,t)\), the
energy equality (T3), and Lemma~\ref{sp:terminal-comparison}
give (D7) by homogeneity and continuity on the unit sphere.
This proves the base case in its chosen local parameters, including equality
in its source limit, with just two coordinates. The transport back to the
parameters of the preceding vertex is the same in both cases and is
described at the end of the proof.

At a nonterminal vertex use Proposition~\ref{ua:weighted-root-data}
and Theorem~\ref{ua:attachment}. On every entry sequence
whose new-scale limit is not exceptional,
\[
 E_Q\asymp |f|^{2k}|t|^{2K}+|t|^{2M}.
\]
This holds both on bounded nonexceptional scales and at infinity.
Lemma~\ref{sp:terminal-comparison} therefore gives
\(A_v-Q=o(E_Q)\), exactly \eqref{ua:root-error}.
If the limit is exceptional, the successor function is the same
entire polynomial after the exact tangential substitution.
The two alternatives in the attachment theorem prove (D7), and
its separate exterior conclusion proves (D8).

The quantitative estimates for the initial model are given by
Theorem~\ref{sg:weighted-root} and Lemma~\ref{sg:common-degree},
with their exact estimates (W19).
The single choice of \(L\) remains fixed throughout.
Lemma~\ref{sc:weighted-localization} proves the outgoing
strict gains for localized transverse functions and their auxiliary coordinates.
An inherited nontransverse coordinate becomes transverse when \(h>0\),
with order gain \(h(a-b)\) and a positive parameter exponent; it
remains nontransverse when \(h=0\). These estimates give all
cleared transverse and nontransverse factorizations in (D4); the
sum of squared coordinate powers is equivalent to \(\|F_v\|^D\) by its
definition.

The corrected product presentations (W15) and (S23) prove
(D3), including the exact primitive equation at the chosen degree. The common
attachment theorem supplies (D1), (D2), and (D5), including compatibility of the functions and the
transverse zero set. For \(h>0\), only the root remains on the
lines towards the preceding vertex, and (W18) proves (D6) from its own nontransverse
ratios. For \(h=0\), the complete inherited nontransverse vectors
prove (D6) by Lemma~\ref{sc:saturated-compatibility}.

Finally compose with all parameter maps used at this vertex and
undo its tangential centerings by Lemma~\ref{sc:parameter-transport}.
These include the multiplicity-preserving centerings and, at a
nonsaturated vertex, the additional translation of order $a$ used
in (W1). Both types of centering have order greater than the
preceding slope. The neighborhood inclusion in that lemma gives
the zero-fiber assertion in the original coordinates, and its
preservation of entry and exterior conditions gives (D7) and (D8).
For the covers use the converse parameter-transport assertion on
the very same correspondence: parameter exponents and weighted
orders are divided by the degree of the cover, and the stronger
primitive equations imply the inherited ones. No branch of an
inverse covering map is chosen. The value polynomial is pulled
back by the exact substitutions and the coordinate vector is
unchanged on the composed correspondence. Every center in a
corrected product is transported by the same substitutions, and
its order remains strictly greater than the preceding slope.
Thus the product presentations and all the estimates of (D4) are
preserved, as are the stronger primitive equations on the covers. The outgoing
marked lines are nonempty, as follows from the root construction
when $h>0$ and from the full scalar lines at saturation. Apply
Lemma~\ref{sc:linear-reduction} to this relative collection and
its source map. The five coordinates, with their distinguished
scalar and at most two transverse coordinates, are the data passed
to the preceding vertex. The old simultaneous equations are retained
on the source, not as additional target coordinates. The minima of
its positive parameter exponents preserve the inequalities required
for the previously fixed $L$. This completes the induction at the
fixed common degree.
\end{proof}

\label{sc:ordinary-section}
\begin{theorem}[The ordinary attachment and its source limits]
\label{sc:ordinary-interface}
\label{sp:ordinary-source-limits}
Let \(P_{2m}\) be the first ordinary mixed tangential polynomial
with a nonempty family of exceptional lines, and suppose every
exceptional half-order \(k_i\) is less than \(m\).
Let $(f,t)$ be fixed linear coordinates with the exceptional lines
$f=c_it$ and with $t=0$ nonexceptional. Suppose the corresponding
relative successors satisfy (D1)--(D8) at the common degree in the
coordinates $(f_i,t)=(f-c_it,t)$, with parameters $(k_i,m-k_i)$
and preceding slope one. Their value comparisons concern the same
sufficiently long tangential Taylor polynomial, expressed in the
respective coordinates. There is a finite holomorphic correspondence
and a holomorphic map \(F\) comprising all the attached coordinate
vectors, with a compatible finite family of cones, such that
\[
                  F^{-1}(0)=\pi^{-1}(0)
\]
on a full neighborhood, and every punctured source sequence
has a subsequence satisfying \eqref{sp:comparison-C1}.
The final family satisfies (D2) and the target of $F$ can be taken
in $\C^4$. All specified simultaneous equations remain valid on the
source correspondence.
\end{theorem}
\begin{proof}
Use Proposition~\ref{ua:ordinary-root-data} and
Theorem~\ref{ua:attachment}, with \(K=0,a=1,k=m,e_i=k_i\).
The successor cofactors \(m-k_i\) are positive. Away from the
exceptional projective directions,
\[
 E_Q\asymp\|z\|^{2m},\qquad A-P_{2m}=o(\|z\|^{2m}),
\]
so \eqref{ua:root-error} holds. On exceptional entry, the
relative source function is exactly the same \(A\) in its
adapted tangential coordinates. The common theorem therefore
proves the asserted full-neighborhood lower-value conclusion
and zero-fiber identity, including sequences on \(t=0\).

Apply the first part of Lemma~\ref{sc:linear-reduction} to this final
collection, writing $T$ for the resulting projection. Since every
normalized source sequence has a subsequential limit on the union of
cones and the kernel of $T$ meets their union only at zero,
compactness gives
$\|TF\|\asymp\|F\|$ on a sufficiently small source neighborhood.
In particular the zero fiber is unchanged. The normalized comparison
for $TF$ follows from Lemma~\ref{sc:normalized-limit-lemma}, with the
functions transported to the projected cones. Use $TF$ as the final
map and the $D/2$-th powers of its coordinates as the source functions.
Their squared sum is comparable to the $D$-th power of its norm.
No further attachment is made, so no distinction between nontransverse
and transverse coordinates is needed at this step. No ambient
minorant has been used in proving the source limits.
\end{proof}

\section{A common homogeneous minorant}
\label{sa:foundation:section-bumping}
\label{sg:ambient-section}

The problem in this section is one of simultaneous bumping. Noell
\cite{Noell93} showed how to subtract a positive homogeneous function
from a homogeneous plurisubharmonic polynomial with no harmonic
complex lines, so that the difference becomes strictly plurisubharmonic
away from the origin; cf. \cite[Proposition~6.1]{Noell08}. His method
uses the stratification and bumping ideas of Diederich and Forn{\ae}ss
\cite{DF77Stein,DF78}.

Here the functions live on several algebraic cones, rather than on
one vector space. We stratify their combined weak locus and construct
a single negative correction in the ambient space. The corrected
functions thus agree on every intersection and define a strictly
plurisubharmonic function on the analytic union. The theorems of
Forn{\ae}ss and Narasimhan \cite{FN80} and Col\c{t}oiu \cite{Col91}
then allow us to pass to the ambient space. A maximization over a
compact interval of real dilations restores homogeneity. This argument
uses only the final collection of cones, not the order of its construction.
Finally
the compactness of the unit sphere converts the sequential comparison
of Section~\ref{sg:section} into an inequality on a neighborhood of
the original boundary point.

Throughout this section, homogeneity means homogeneity under positive
real dilations. For a homogeneous function $b$ of degree $D$, a positive
homogeneous Levi bound means an inequality of the form
\[
 \Lcal_b(Z;v)\ge c\|Z\|^{D-2}\|v\|^2,\qquad c>0,
\]
on the indicated conical set. Similarly, a strict homogeneous comparison
with functions $q_\alpha$ on cones $X_\alpha$ means that
$q_\alpha(Z)-b(Z)\ge c'\|Z\|^D$ for a common $c'>0$ on these cones.
For a smooth complex submanifold \(X\), the Levi form
\(\Lcal_u(Z;v)\) is intrinsic when \(v\in T_Z^{1,0}X\); the tangent
norm is induced by the ambient Euclidean metric. Its kernel \(N_u(Z)\)
is also regarded as a \(J\)-invariant real tangent space. For a real
submanifold \(S\subset X\), write \(T^cS=TS\cap JTS\).

\subsection{Harmonic curves and algebraicity}
\label{sa:foundation:cone-hypotheses}

We shall use the following class of functions.  Let
\(X\subset\C^N\) be an irreducible affine algebraic complex cone of
complex dimension two, smooth outside its vertex.  Let \(E\) be a
finite union of complex lines in \(X\).  Assume that \(D>2\) is an
even integer and that \(Q:X\to\R\) has the following properties:
\begin{enumerate}
\item \(Q\) is continuous on \(X\), of class \(C^2\) and
plurisubharmonic on \(X\setminus\{0\}\), and homogeneous of degree
\(D\);
\item outside \(E\), \(Q=R/S\), where \(R,S\) are real
polynomials and \(S\) does not vanish on \(X\setminus E\);
\item on each line in $E$, the restriction of $Q$ is real analytic
outside zero and nonharmonic;
\item the restriction of \(Q\) to every nonzero complex line
contained in \(X\) is nonharmonic.
\end{enumerate}
In particular, $Q$ is real analytic off $E$. Its derivatives
through order two are semialgebraic in algebraic coordinate charts:
off $E$ this follows from rationality, and the graphs of their
continuous extensions are the closures of those graphs, restricted
to the chart. We refer to these conditions as the cone hypotheses.

\begin{lemma}[Polarization]
\label{sa:foundation:polarization}
Let \(R\) be a real polynomial on \(\C^n\), and let \(\Gamma\) be
the image of a holomorphic germ on which \(R\) vanishes.  If \(V\)
is the complex Zariski closure of \(\Gamma\), then \(R|_V=0\).
\end{lemma}

\begin{proof}
Write \(R(Z,\overline Z)=\mathcal R(Z,W)\), with the two groups
of complex variables independent.  Polarizing the convergent
identity along a holomorphic parametrization \(\gamma\) gives
\[
 \mathcal R(\gamma(\zeta),\overline{\gamma(\eta)})=0
\]
for independent parameters \(\zeta,\eta\) near the base point.
For fixed \(\eta\), Zariski density makes this identity valid
for every first argument in \(V\).  Fixing such a first argument
and using density in the second group gives
\(\mathcal R|_{V\times\overline V}=0\).  Its diagonal restriction
is the assertion.  The same proof applies to a germ of any
complex dimension.
\end{proof}

\begin{lemma}[Absence of harmonic complex curves]
\label{sa:foundation:no-harmonic-curves}
Under the cone hypotheses, there is no nonconstant holomorphic
curve germ in \(X\setminus\{0\}\) on which \(Q\) is harmonic.
\end{lemma}

\begin{proof}
A curve contained in \(E\) is locally contained in one of its
lines.  A nonconstant holomorphic parametrization has an open
image near a regular point.  Harmonicity of its pullback would
therefore make the Laplacian of the real-analytic restriction of
$Q$ vanish on an open set, and hence on the entire punctured line.  This
contradicts the third cone hypothesis.

We may consequently take a regular piece of a proposed curve
outside \(E\), and choose a holomorphic function \(w\) on its
parameter disc such that
\[
 \Ree w=-Q\circ\gamma.
\]
Clear a rational denominator in this identity and include the
complex algebraic equations of \(X\).  The lifted germ
\((\gamma,w)\) then satisfies real polynomial equations.  Its
complex Zariski closure \(V\subset X\times\C\) is irreducible.
By Lemma~\ref{sa:foundation:polarization}, the same equations
hold on \(V\).  On its open part where the denominator is
nonzero, \(V\) lies in
\[
 \{(Z,w):\Ree w+Q(Z)=0\}.
\]

Rather than determine the dimension of $V$, we take an algebraic
curve in it. Choose a smooth point of $V$ projecting into $X\setminus(E\cup\{0\})$
and where the denominator is nonzero. Such points exist by the
choice of the original germ and density of the regular locus.
There the projection to $X$ has injective complex differential:
a vertical complex tangent vector to the displayed hypersurface must
vanish. Write $m=\dim_\C V\ge1$. Intersect $V$ with $m-1$ affine
complex hyperplanes through this point whose differentials are
independent on its tangent space. The intersection is a smooth curve
near the chosen point. Its irreducible algebraic component $W$ through
that point is an algebraic curve with nonconstant projection to $X$,
not contained in the zero set of the denominator. The displayed
real polynomial identities continue to hold on $W$.

Normalize the projective closure of $W$. The coordinate
functions \(Z_1,\ldots,Z_N,w\) become meromorphic functions
on a compact Riemann surface.  The projection to \(X\) is
nonconstant, so one of the projected coordinates has a pole.
At a point with such a pole, take a local parameter \(\tau\)
and let \(k\geq1\) be the largest projected pole order.  Then
\[
 Z(\tau)=\tau^{-k}\bigl(A+O(\tau)\bigr),\qquad A\ne0.
\]
Since \(X\) is a closed complex cone, \(A\in X\).
The curve is not contained in any line of \(E\).  For each
such line, choose a linear equation vanishing on it whose
restriction to the curve is not identically zero.  Its
meromorphic restriction has a discrete zero set.  Shrinking the
punctured parameter disc, we therefore have \(Z(\tau)\notin E\)
and
\[
 Q(Z(\tau))=-\Ree w(\tau)
\]
there.

For positive real \(\epsilon\downarrow0\), homogeneity gives
\[
 Q\bigl(\epsilon^kZ(\epsilon\tau)\bigr)
   =\epsilon^{kD}Q(Z(\epsilon\tau)).
\]
These are harmonic functions on every fixed annulus for
sufficiently small \(\epsilon\).  Continuity of \(Q\) and
the Laurent expansion imply local uniform convergence to
\(Q(A\tau^{-k})\).  The limit is harmonic.  Since
\(\tau\mapsto\tau^{-k}\) is locally biholomorphic and maps
annuli onto annuli, the restriction of \(Q\) to \(\C A\)
is harmonic on an annulus.  Positive real homogeneity
propagates harmonicity to the punctured line.  Its angular
function is \(C^2\), and \(D>2\), so the restriction extends
as a \(C^2\) harmonic function across zero.  This contradicts
the fourth cone hypothesis.
\end{proof}

\subsection{The Levi kernel on a complex surface}

The essential point is that a Levi-null complex direction tangent to
a real submanifold tends to integrate to a complex curve. Even the
case of a hypersurface of Levi rank zero reduces to this observation:
one divides out the common transverse order of vanishing of the
Levi form.

\begin{lemma}[Tangent Levi kernels]
\label{sa:foundation:rank-one-integration}
Let $u$ be smooth and plurisubharmonic on an open subset of a complex
surface, and let $S$ be a smooth real submanifold. If its Levi form
has rank one on $S$ and $N_u\subset TS$, then $S$ locally contains a
nonconstant complex curve on which $u$ is harmonic. If $u$ and $S$
are real analytic, $S$ is a real hypersurface and the Levi form has
rank zero on $S$, then either $u$ is pluriharmonic on a nonempty open
set or an open piece of $S$ contains such curves.
\end{lemma}

\begin{proof}
We use $d^cu=-du\circ J$. First consider a smooth semipositive real
$(1,1)$-form $\eta$ of rank one along $S$ with kernel contained in
$TS$. Choose a local nonzero real field $X$ in its kernel along $S$,
and extend it smoothly. Suppose that
\begin{equation}
 d\eta(X,JX,Y)=0\quad\text{on }S
 \qquad\text{for every real vector field }Y.
 \label{sa:foundation:kernel-closedness}
\end{equation}
In the formula for $d\eta(X,JX,Y)$, the derivatives along $X$ and
$JX$ of the kernel pairings vanish on $S$. Also
$Y(\eta(X,JX))=0$ there, since the nonnegative function
$\eta(X,JX)$ vanishes on $S$. The bracket terms with a remaining
kernel argument vanish. Hence
\[
 \eta([X,JX],Y)=0\quad\text{on }S.
\]
The real distribution is spanned by $X,JX$, so the bracket
condition proves involutivity. By the Frobenius theorem it has
local integral surfaces. An immersed real surface with
$J$-invariant tangent planes in a complex surface is a complex
curve: a complex coordinate whose differential is nonzero on the
tangent plane gives a local complex parameter, and the remaining
coordinate satisfies the Cauchy--Riemann equations in this parameter.
For
$\eta=dd^cu$, condition \eqref{sa:foundation:kernel-closedness}
follows from closedness, proving the first assertion.

For the second assertion put $\omega=dd^cu$ and choose a real-analytic
local defining function $\rho$ for $S$. Unless $\omega$ vanishes
identically on an open set, analytic division, on a smaller open
piece of $S$, gives
\[
 \omega=\rho^k\eta,\qquad k\ge1,\qquad \eta|_S\ne0
 \quad\text{pointwise as an ambient form}.
\]
Indeed, in real-analytic coordinates with first coordinate $\rho$,
take the smallest transverse order of the coefficients of $\omega$
and restrict to where some leading coefficient is nonzero.
Semipositivity of $\omega$ on both sides forces $k$ to be even;
thus $\eta$ is semipositive, including on $S$ by continuity. Since
$\omega$ is closed,
\begin{equation}
 k\,d\rho\wedge\eta+\rho\,d\eta=0.
 \label{sa:foundation:divided-levi-form}
\end{equation}
Along $S$ this says $d\rho\wedge\eta=0$. A nonzero real two-form
with this property is of the form $d\rho\wedge\alpha$ and has real
rank two. Since $\eta$ has type $(1,1)$, its kernel is $J$-invariant
and is precisely $T^cS=\ker d\rho\cap\ker(d\rho\circ J)$ there.

Choose $X$ so that $X,JX$ are tangent to all nearby level
hypersurfaces of $\rho$. Off $S$, \eqref{sa:foundation:divided-levi-form}
gives
\[
 d\eta(X,JX,Y)=-\frac{k}{\rho}\,d\rho(Y)\eta(X,JX).
\]
The smooth nonnegative function $\eta(X,JX)$ vanishes on $S$ and
therefore is $O(\rho^2)$. By continuity,
\eqref{sa:foundation:kernel-closedness} holds on $S$. The preceding
argument gives complex curves tangent to $T^cS$. The original form
$\omega$ vanishes along $S$, so $u$ is harmonic on these curves.
\end{proof}

\begin{lemma}[A common null-transverse stratification]
\label{sa:foundation:null-stratification}
Let $X_1,\ldots,X_m\subset\C^N$ be irreducible algebraic complex
cones of dimensions one or two, smooth off zero. Suppose the
functions $q_\alpha$ on the surface cones satisfy the cone hypotheses,
and those on the line cones are continuous nonharmonic homogeneous
subharmonic functions, real analytic off zero, of the same degree
$D>2$. Put
\[
 K=\bigcup_{\alpha=1}^m
 \{Z\in X_\alpha\setminus\{0\}:N_{q_\alpha}(Z)\ne\{0\}\}.
\]
There is a finite closed conical filtration
\[
 \varnothing=K_{-1}\subset K_0\subset\cdots\subset K_l=K
\]
whose layers are locally smooth real submanifolds $S$, with the
property that, for every $\alpha$ and every $Z\in S\cap X_\alpha$,
\begin{equation}
 N_{q_\alpha}(Z)\cap T_Z^cS=\{0\}.
 \label{sa:foundation:common-transversality}
\end{equation}
Closedness is relative to the punctured ambient space.
\end{lemma}
\begin{proof}
The surface weak loci and rank conditions are semialgebraic. On a
line the Laplacian is homogeneous and real analytic off zero;
its zero set on the unit circle is finite, by nonharmonicity.
Thus its weak locus is a finite union of real rays, also semialgebraic.
In particular $K$ is closed in the punctured space and semialgebraic.
Take a finite Nash stratification of its unit link, compatible
with all the components, their exceptional lines and their Levi
rank conditions, with the frontier property; see
\cite[Section~1.2, Theorems~1.3 and~1.5, pp.~3--4]{Coste07}
and \cite[Chapter~9]{BCR98}. Taking positive real cones gives
real-analytic conical strata.

For a stratum $S$ and each component $X_\alpha$ containing it,
we show that the failure set for
\eqref{sa:foundation:common-transversality} has empty relative interior.
For a line component, or for a stratum in an exceptional line of a
surface component, failure on an open piece requires a two-dimensional
stratum open in that line. The restriction of $q_\alpha$ would then
be harmonic on an open set and, by real analyticity on the punctured
line, harmonic on the whole line. This is excluded by hypothesis.
For a stratum in a surface away from its exceptional lines, the
function is real analytic. In rank one, failure on an open piece
means that the entire complex kernel is tangent to the stratum;
Lemma~\ref{sa:foundation:rank-one-integration} gives a harmonic
complex curve. In rank zero, a stratum of real dimension four is
open and one of dimension three is an analytic hypersurface; in
both cases there is again a harmonic complex curve by that lemma
(or by pluriharmonicity in the open case). A two-dimensional stratum
with nonzero complex tangent on an open piece is itself a complex
curve there, and rank zero makes the function harmonic on it.
Dimensions at most one have zero complex tangent. These cases are
excluded by Lemma~\ref{sa:foundation:no-harmonic-curves}.

Each failure set is semialgebraic: for a surface this follows from
the semialgebraic tangent and Levi rank conditions, and for a line
it follows from its finite union of weak rays. The union of these
sets over the finitely many incident components has dimension
strictly smaller than $\dim_{\R}S$. Remove from $K$ the strata of
maximal dimension after deleting the closures of their failure sets.
The remaining set is closed in $K$ and has strictly smaller dimension,
by the frontier property. Stratify it anew, retaining the same
compatibility conditions, and repeat. Reversing this finite sequence
of closed sets gives the filtration. On each layer every point lies
locally in a smooth conical stratum, and
\eqref{sa:foundation:common-transversality} holds simultaneously
on all incident components.
\end{proof}

\subsection{A simultaneous negative correction}

The preceding stratification allows us to correct the Levi forms
of all the functions at once. There is no need to specify a scalar
correction separately on each common line.

\begin{proposition}[A common correction]
\label{sa:foundation:common-correction}
Under the assumptions of Lemma~\ref{sa:foundation:null-stratification},
there is a smooth real homogeneous function $f$ of degree $D$ on
$\C^N\setminus\{0\}$, extending $C^2$ across zero, and constants
$a,c,\delta_0>0$ such that
\[
 f(Z)\le-a\|Z\|^D,\qquad
 \Lcal_{q_\alpha+\delta f|_{X_\alpha}}(Z;v)
 \ge c\delta\|Z\|^{D-2}\|v\|^2
\]
for every $\alpha$, $Z\in X_\alpha\setminus\{0\}$,
$v\in T_Z^{1,0}X_\alpha$, and $0<\delta\le\delta_0$.
No agreement of the original functions on their intersections is
needed for this assertion.
\end{proposition}
\begin{proof}
Work first on the unit sphere. For each component the pairs $(Z,v)$
consisting of a point on its unit link and a unit complex tangent
vector form a compact set. The subset on which its Levi form
vanishes is closed. We use the finite disjoint union of these
compact sets to make all estimates uniform in $\alpha$, including
at points belonging to more than one component.

Take the filtration of Lemma~\ref{sa:foundation:null-stratification}
and start with $f_{-1}=-\|Z\|^D$. Suppose $f_{j-1}$ has positive
Levi form on all the unit null vectors based in $K_{j-1}$. Compactness
implies that this positivity persists for the null vectors based in
an open conical neighborhood $U$ of $K_{j-1}$. Choose a smaller
neighborhood $U'$ with spherical closure in $U$. The compact set
\[
 C_j=(K_j\cap\{\|Z\|=1\})\setminus U'
\]
is covered by finitely many conical coordinate neighborhoods, with
closures avoiding $K_{j-1}$, in each of which $K_j$ is a smooth
stratum $S$. Choose local real defining functions $\rho_1,\ldots,\rho_m$ for
the stratum $S$ on the unit sphere, with independent differentials
on $S\cap\{\|Z\|=1\}$. This is a smooth submanifold of the sphere,
since the nonzero radial vector is tangent to the conical stratum
and transverse to the sphere. Extend these functions to the conical
coordinate neighborhood by $\widetilde\rho_l(Z)=\rho_l(Z/\|Z\|)$.
The common kernel of the real differentials $d\widetilde\rho_l$ at
a point of $S$ is exactly $T_ZS$. Put
\[
 \psi_S(Z)=\sum_{l=1}^m\widetilde\rho_l(Z)^2,
 \qquad \varphi_S(Z)=\|Z\|^D\psi_S(Z).
\]
These are smooth in the coordinate neighborhood; $\psi_S$ is
homogeneous of degree zero, and $\varphi_S$ is homogeneous of degree
$D$. Their values and first differentials vanish along $S$.
At a point of $S$, the identity
$\mathcal L_{\rho^2}(Z;v)=2|\partial\rho(Z)[v]|^2$ for a real
function $\rho$ with $\rho(Z)=0$ gives
\[
 \Lcal_{\varphi_S}(Z;v)=
 2\|Z\|^D\sum_{l=1}^m|\partial\widetilde\rho_l(Z)[v]|^2.
\]
The kernel consists precisely of the complex tangent directions
$T_Z^cS$, since a real differential annihilates both real vectors
in a complex direction if and only if its complex differential
annihilates that direction. Restriction to a complex submanifold
restricts the Levi form to its complex tangent space. By
\eqref{sa:foundation:common-transversality}, the form is therefore
positive on every unit null vector of every incident component.
This local construction does not require the stratum itself to be
closed or to have a global tubular neighborhood.

Choose nonnegative smooth homogeneous cutoffs $\chi$ of degree zero
supported in these coordinate neighborhoods, positive on a cover
of $C_j$, and put
\[
 \Phi_j=\sum \chi\,\varphi_S.
\]
Each summand is extended by zero outside its neighborhood. At a point
of $K_j$ in its support, the value and first differential of
$\varphi_S$ vanish. Thus derivatives of the cutoff do not enter its Levi form
there. The sum has nonnegative Levi form along $K_j$, and strictly
positive Levi form on the unit null vectors based in $C_j$. Choose
$A_j>0$ large enough that $f_j=f_{j-1}+A_j\Phi_j$ is positive in Levi
form on those vectors. On $K_j\cap U'$ the preceding positivity is
preserved. At the first stage use $U'=\varnothing$; an empty $C_j$
requires no addition.

After $A_j$ has been fixed, multiply each $\varphi_S$ by a smooth
nonnegative cutoff in $\psi_S$, identically one near zero and
supported in an arbitrarily short interval $[0,\varepsilon)$.
Its second derivatives on the stratum are unchanged, whereas its
supremum on the unit sphere tends to zero as $\varepsilon\to0$.
The positivity already established on $K_j$ is unchanged, since
at every point of $K_j$ in a summand's support its local defining
functions vanish. We may thus require
$0\le A_j\Phi_j\le 2^{-j-3}\|Z\|^D$. At the end we have a smooth
homogeneous $f\le-\frac12\|Z\|^D$ whose Levi form is positive on
all unit null vectors of all components. If $K$ is empty use
$f=-\|Z\|^D$ directly.

On the finite union of unit tangent bundles the positive minimum of
$\Lcal_f$ on the null vectors persists on a neighborhood of them.
On the complement, $\Lcal_{q_\alpha}$ has a positive minimum and
$\Lcal_f$ is bounded. Hence $\Lcal_{q_\alpha+\delta f}\ge c\delta$
on all the unit tangent bundles for some $c,\delta_0>0$ and
$0<\delta\le\delta_0$. Homogeneity gives the desired bound, and
$D>2$ gives the $C^2$ extension with zero two-jet at the origin.
\end{proof}

\subsection{Homogeneous approximation on a complex cone}

Plurisubharmonicity on an analytic set is characterized by holomorphic
discs (Forn{\ae}ss--Narasimhan \cite[Theorem~5.3.1]{FN80}). Moreover,
a plurisubharmonic function on a closed analytic subset of $\C^N$
extends to a plurisubharmonic function on $\C^N$
(Col\c{t}oiu \cite[Proposition~2]{Col91}; subtract a constant on the
intersection with a fixed compact ball, then add it back). Neither statement imposes
homogeneity on the extension. The following lemma supplies this
additional property, at the cost of an arbitrarily small error on the
cone.

\begin{lemma}[Homogeneous approximation]
\label{sa:foundation:homogeneous-approximation}
Let $Y\subset\C^N$ be an algebraic complex cone and $D>2$.
Let $u$ be a continuous real function on $Y$, homogeneous of degree $D$.
Put $\rho(Z)=\|Z\|^D$. If, for some $c>0$, $u-c\rho$ is
plurisubharmonic on the analytic space $Y$, then for every $\epsilon>0$
there is a real homogeneous function $B\in C^2(\C^N)$, smooth off zero,
with a positive homogeneous Levi bound, such that
\[
 |B(Z)-u(Z)|\le\epsilon\rho(Z)\qquad(Z\in Y).
\]
\end{lemma}
\begin{proof}
The case $Y=\{0\}$ is immediate. Extend $u-c\rho$ to a
plurisubharmonic function $H$ on $\C^N$ by Col\c{t}oiu's theorem.
Fix a smooth nonnegative radial function of integral one supported
in the unit ball, and write $H_j$ for its convolutions after dilation
to radii $r_j\downarrow0$. At each point these are averages of
spherical means of the subharmonic function $H$ with one fixed
nonnegative radial weight. The spherical means are nondecreasing
as a function of the radius, and tend to $H$ at radius zero by
upper semicontinuity and the submean inequality. Hence $H_j$
decreases pointwise to $H$. Since $H|_Y=u-c\rho$ is continuous, the convergence is uniform on the compact set
\[
 Y\cap\{1/2\le\|Z\|\le2\}
\]
by Dini's theorem. Set $V_j=H_j+c\rho$; thus $V_j-c\rho$ is
plurisubharmonic on $\C^N$, and $V_j\ge u$ on $Y$.

Let $\kappa>0$ be so small that on the annulus $1/2<\|Z\|<2$
\[
 \Lcal_{\kappa\rho(\log\|Z\|)^2}\le (c/2)\Lcal_\rho.
\]
Such a choice is possible by compactness of the closed annulus and
strict plurisubharmonicity of $\rho$ off zero. Fix
$0<\eta<\min\{\epsilon/3,\kappa(\log(4/3))^2/4\}$.
Choose $j$ sufficiently large that $0\le V_j-u\le\eta\rho$ on its
intersection with $Y$. Write
\[
 W=V_j-\kappa\rho(\log\|Z\|)^2.
\]
Then $W-(c/2)\rho$ is plurisubharmonic on the open annulus. For
$Z\ne0$ define
\begin{equation}
 b_0(Z)=\|Z\|^D\max_{1/2\le s\le2}
          \frac{W(sZ/\|Z\|)}{s^D}.
 \label{sa:foundation:dilation-maximum}
\end{equation}
This function is continuous off zero and homogeneous of degree $D$.
If $\xi\in Y$ and $\|\xi\|=1$, then
\[
 u(\xi)-\kappa(\log s)^2
 \le s^{-D}W(s\xi)
 \le u(\xi)+\eta-\kappa(\log s)^2.
\]
In particular $u(\xi)\le b_0(\xi)\le u(\xi)+\eta$, and all the
maximizers belong to $(3/4,4/3)$. The value at $s=1$ exceeds all
values with $s\notin(3/4,4/3)$ by a fixed positive margin. By continuity
and compactness, the same localization holds on an open neighborhood
of the unit link of $Y$ in the unit sphere.

Let $Z_0$ belong to the cone over that neighborhood, and put
$r_0=\|Z_0\|$. Near $Z_0$, formula
\eqref{sa:foundation:dilation-maximum} becomes
\[
 b_0(Z)=\max_{2/(3r_0)\le t\le3/(2r_0)}t^{-D}W(tZ).
\]
Indeed, the fixed interval of $t$ contains every maximizing dilation
$s/\|Z\|$ and all its dilates $tZ$ belong to the open annulus after
shrinking the neighborhood of $Z_0$. Each of the functions in the
maximum, less $(c/2)\rho(Z)$, is plurisubharmonic. The continuous
maximum has the same property: the submean inequality follows by
choosing a maximizing parameter at the center of each sufficiently
small disc. Thus $b_0-(c/2)\rho$ is plurisubharmonic on a conical
neighborhood of $Y\setminus\{0\}$.

Smooth $b_0$ by averaging $b_0(UZ)$ against a smooth nonnegative
probability density on the unitary group supported near the identity.
The average $b_1$ is smooth on the sphere and hence off zero by
homogeneity. This follows, for example, by choosing local smooth
sections of the action of the unitary group on the sphere and
transferring derivatives to the smooth density using Haar measure.
On a smaller conical neighborhood of $Y\setminus\{0\}$ the average
still satisfies $b_1-(c/2)\rho\in\mathrm{PSH}$, since unitary maps
preserve $\rho$ and the rotations of points in this smaller
neighborhood stay in the original one. Uniform continuity on the
sphere lets us choose the density so that
$|b_1-b_0|\le(\epsilon/3)\rho$. Hence $|b_1-u|\le 2\epsilon\rho/3$ on $Y$.

It remains to obtain a global Levi bound. If $Y\ne\C^N$, choose
homogeneous polynomials $f_1,\ldots,f_s$ of one positive degree $r$
with common zero set $Y$. They may be obtained from homogeneous
ideal generators by multiplying each lower-degree generator by all
monomials of the complementary degree. Put
\[
 J(Z)=\left(\sum_\nu|f_\nu(Z)|^2\right)^\alpha
               \|Z\|^{D-2r\alpha},\qquad 0<\alpha<D/(2r).
\]
This is a continuous homogeneous plurisubharmonic function,
zero on $Y$ and smooth off $Y$. Indeed $\log J$ is the sum of
positive multiples of $\log\sum|f_\nu|^2$ and $\log\|Z\|^2$,
with logarithms interpreted as $-\infty$ at their zeros. On the
complement of $Y$ exponentiation preserves plurisubharmonicity.
The function $J$ is continuous, nonnegative, and locally bounded
above at $Y$, and extends plurisubharmonically across this analytic
set by the removable singularity theorem. Equivalently one can
use the submean inequality on each complex line, including those
contained in $Y$ where $J=0$. Off $Y$ its Levi form is strictly positive: the Levi form of $\log J$ is
nonnegative, with kernel contained in the complex radial line,
and $\partial\log J(Z)[Z]=D/2$ by complex scalar homogeneity
of $J$ in modulus. The identity
\[
 \Lcal_J(Z;v)=J(Z)\bigl(\Lcal_{\log J}(Z;v)
                      +|\partial\log J(Z)[v]|^2\bigr)
\]
then gives strict positivity.

On the sphere outside the conical neighborhood where
$b_1-(c/2)\rho$ is plurisubharmonic, the smallest Levi eigenvalue
of $J$ has a positive lower bound. For sufficiently large $A$,
\[
 b_2=b_1+AJ,\qquad b_2-(c/2)\rho\in\mathrm{PSH}(\C^N).
\]
Indeed on the remaining neighborhood this follows from the
plurisubharmonicity of $J$, without differentiating it on $Y$.
At zero it follows by continuity and removability on complex lines.
Since $J|_Y=0$, the values on $Y$ have not changed. If $Y=\C^N$,
simply take $b_2=b_1$.

One more unitary average, with a smooth probability density
supported sufficiently close to the identity, gives a smooth
homogeneous $B$ off zero with
$B-(c/2)\rho\in\mathrm{PSH}(\C^N)$ and
$|B-b_2|\le(\epsilon/3)\rho$. The size of this last averaging
neighborhood is chosen after $A$ has been fixed. This proves the
estimate on $Y$ and the global Levi bound. Since $D>2$, homogeneity
gives the $C^2$ extension at zero.
\end{proof}

\subsection{A common minorant on the union}

The next theorem applies directly to the cones constructed in
Section~\ref{sg:section}. In particular no condition on their
transverse jets along common lines is required.

\begin{theorem}[A common minorant on the union of cones]
\label{sg:relative-assembly}
Let $Y=\bigcup_{\alpha=1}^m X_\alpha\subset\C^N$ be a finite union
of irreducible algebraic complex cones of dimensions one or two.
Assume that the surface cones and their functions $q_\alpha$ satisfy
the cone hypotheses of Section~\ref{sa:foundation:cone-hypotheses}
at one common degree $D>2$, and the scalar line components carry
continuous nonharmonic homogeneous subharmonic functions of that degree,
real analytic off zero. Suppose the functions agree on all
intersections. There is a real homogeneous $B\in C^2(\C^N)$ and
constants $c_1,c_2>0$ such that
\begin{equation}
 \Lcal_B(Z;v)\ge c_1\|Z\|^{D-2}\|v\|^2,\qquad
 q_\alpha(Z)-B(Z)\ge c_2\|Z\|^D\quad(Z\in X_\alpha).
 \label{sa:foundation:common-minorant-bound}
\end{equation}
\end{theorem}
\begin{proof}
Apply Proposition~\ref{sa:foundation:common-correction} and fix
$0<\delta\le\delta_0$. Write $u_\alpha=q_\alpha+\delta f|_{X_\alpha}$.
The functions have a common positive homogeneous Levi bound, and
for some $a>0$ satisfy $u_\alpha\le q_\alpha-a\rho$, where
$\rho(Z)=\|Z\|^D$. Since the same ambient function $f$ was used on
every component, they agree on all intersections, without any further
choice of scalar corrections. They define a continuous homogeneous
function $u$ on $Y$.

Choose $c>0$ sufficiently small that $u_\alpha-c\rho$ is
plurisubharmonic on every punctured component. For any holomorphic
disc in $Y$, one of the finitely many components contains its image
by the identity principle. Unless the disc is constant at zero,
its intersection with the vertex occurs at isolated parameter values,
where the subharmonic pullback extends by continuity. The disc criterion
of Forn{\ae}ss--Narasimhan \cite[Theorem~5.3.1]{FN80} gives
$u-c\rho\in\mathrm{PSH}(Y)$. Apply
Lemma~\ref{sa:foundation:homogeneous-approximation} with
$\epsilon<a/2$. Its ambient Levi bound and the comparison
$q_\alpha-B\ge (a-\epsilon)\rho$ prove the theorem.
\end{proof}

\subsection{From normalized limits to a strict inequality}

After the construction on the cones, the remaining comparison is
an elementary compactness argument. The strict positive gap on the
unit link is precisely the margin needed to pass from limiting values
to values of the original defining polynomial.

The preceding ambient construction concerns the specified functions on
the target cones. The source limits proved in
Section~\ref{sc:construction-section} give the corresponding
one-sided lower bounds for the actual tangential Taylor polynomial. The following elementary
criterion combines these two conclusions.

\begin{lemma}[A one-sided sequential comparison criterion]
\label{sp:sequential-comparison}
Let $\pi:Y\to U$ be a finite analytic correspondence over a
neighborhood of zero, with all components under consideration
retained, and let $F:Y\to\C^N$ be holomorphic. Let
$X_\alpha\subset\C^N$ be finitely many closed homogeneous sets
with continuous real functions $q_\alpha$ of common degree $D>0$.
Suppose that $B$ is continuous and homogeneous of degree $D$ and
\[
 q_\alpha(Z)-B(Z)\ge c_0\|Z\|^D
 \quad(Z\in X_\alpha),\qquad c_0>0.
\]
Let $A$ be real and continuous on $U$. Assume that every sequence
$y_n$ over $z_n\to0$, with $F(y_n)\ne0$, has a subsequence and
an index $\alpha$ such that
\[
 \frac{F(y_n)}{\|F(y_n)\|}\longrightarrow\xi\in X_\alpha,
 \qquad
 \liminf_{n\to\infty}
 \frac{A(z_n)}{\|F(y_n)\|^D}\ge q_\alpha(\xi).
\]
Then, sufficiently near zero on every retained sheet,
\begin{equation}
 A\circ\pi-B(F)\ge\frac{c_0}{2}\|F\|^D
 \qquad(F\ne0).
 \label{sp:comparison-C2}
\end{equation}
\end{lemma}

\begin{proof}
Otherwise choose a sequence violating \eqref{sp:comparison-C2}
and pass to the subsequence in the hypothesis. Its limit has norm
one. Homogeneity and continuity of $B$ give
\[
 \liminf_{n\to\infty}
 \frac{A(z_n)-B(F(y_n))}{\|F(y_n)\|^D}
 \ge q_\alpha(\xi)-B(\xi)\ge c_0,
\]
contrary to the selected upper bound $c_0/2$.
\end{proof}

\subsection{Completion of finite comparison}
\label{sp:completion-section}

The construction so far depends on finitely many coefficients of the
formal preparation. To return to the smooth defining function, we
need to compare a Taylor remainder with the size of the new coordinate
map. The analytic Nullstellensatz gives a power lower bound, after which
the Taylor order can be chosen large enough. Its converse power bound
will be used for the regularity of the support function in
Section~\ref{sa:foundation:section-support}.

\begin{lemma}[Two-sided power bounds for the coordinate map]
\label{sp:energy-power-bound}
Let $\pi:Y\to U\subset\C^n$ be a finite holomorphic
correspondence over a neighborhood of zero, and let
$F:Y\to\C^{N_F}$ be holomorphic. Suppose
$F^{-1}(0)=\pi^{-1}(0)$ near the finite zero fiber. There are
positive integers $k,l$, constants $c,C>0$ and a neighborhood of
zero in the base such that, on its full inverse image,
\begin{equation}
 c\|\pi(y)\|^k\le \|F(y)\|\le C\|\pi(y)\|^{1/l}.
 \label{sp:coordinate-power-bounds}
\end{equation}
In particular, for every positive integer $D$, one has
$\|F(y)\|^D\ge c_D\|\pi(y)\|^{kD}$, and the same lower bound, with
another constant, holds for every energy comparable to $\|F\|^D$.
\end{lemma}

\begin{proof}
Write $F=(x_1,\ldots,x_{N_F})$. At each point of $\pi^{-1}(0)$, the
functions $\pi_j$ vanish on the common zero set of the $x_\nu$.
The local analytic
Nullstellensatz gives
\[
 \pi_j^{a_j}=\sum_\nu b_{j\nu}x_\nu
\]
for positive integers $a_j$ and local holomorphic coefficients.
The zero fiber is finite. Increasing the exponents by multiplying
with powers of $\pi_j$, we may use one integer $a$ at all its
points and for all $j$. On finitely many sufficiently small
neighborhoods the coefficients are bounded, so
$\|\pi(y)\|^a\le C\|F(y)\|$. We take $k=a$.

For the reverse inequality, each $x_\nu$ vanishes on the zero set
of the ideal generated by the $\pi_j$. The same Nullstellensatz gives,
locally at each point of the zero fiber,
\[
 x_\nu^{l_\nu}=\sum_{j=1}^n d_{\nu j}\pi_j
\]
with holomorphic coefficients. Increase the exponents to one common
integer $l$ and shrink the finitely many neighborhoods so that these
coefficients are bounded. Hence $\|F(y)\|^l\le C'\|\pi(y)\|$ there.
Properness permits a smaller base neighborhood whose full inverse
image lies in the union of the neighborhoods where both bounds hold.
This proves \eqref{sp:coordinate-power-bounds} and the assertion about
the energy.
\end{proof}

\begin{proof}[Proof of Theorem~\ref{sp:finite-comparison}]
Normalize the defining germ and let $h$ and $\widehat A$ be its
formal normal preparation and mixed tangential series from
Lemma~\ref{sp:formal-preparation}. Denote its first term by
$P_{2m}$. Choose the quadratic map $G$ of
Lemma~\ref{sp:quadratic-normalization}. The covered germ
$r_G(u,w)=r(G(u),w)$ is smooth, pseudoconvex, and of finite type.
Its prepared series is $\widehat A\circ G$, with first term
\[
 \widetilde P=P_{2m}\circ G,\qquad
 \deg\widetilde P=2M,\quad M=2m.
\]
Every exceptional half-order of $\widetilde P$ satisfies
$k_i\le m<M$.

First fix the finite construction over the $u$-space, before
choosing the final original normal truncation. If $\widetilde P$
has no exceptional line, take the identity correspondence
$\pi':Y\to V\subset\C^2$, $F(u)=u$, and $D=2M$.
The single target is $\C^2$ with function $\widetilde P$;
it is one unmarked surface cone satisfying the cone hypotheses.
Every sufficiently long tangential Taylor
polynomial with that first term has the required normalized
source limit.

If exceptional lines are present, first choose a linear form $t$
on the covered $u$-space that is nonzero on every punctured exceptional
line of $\widetilde P$. Such a form exists because there are only
finitely many exceptional lines. Choose an independent linear form
$f$. In these fixed coordinates the exceptional lines are precisely
$f=c_it$, with distinct constants $c_i$. For the $i$th successor
use the coordinates
\[
 (f_i,t)=(f-c_it,t),\qquad \ell_i=f-c_it.
\]
Its first transverse group has positive cofactor $K_i=M-k_i$
and preceding slope one. The complementary normalization in the
ordinary construction is therefore $\gamma_i=\prod_{j\ne i}
(c_i-c_j)^{k_j}$. These choices are made once, before introducing
any relative parameter covers or centerings. All later substitutions
at a relative vertex are in its own local coordinates, and the data
at that vertex are transported back to the specified coordinates
by Lemma~\ref{sc:parameter-transport}. In particular the ordinary
root construction will use the same forms $\ell_i$ and $t$,
not an independently chosen longitudinal parameter.

Corollary~\ref{sc:full-transverse-inheritance} supplies the full
transverse orders. Apply Lemma~\ref{sp:finite-continuation} at each
of these successors of the ordinary vertex, starting with the
covered germ, whose type is at most twice that of $r$. This fixes
a finite contact tree, its coordinates and all determining coefficients.
Choose the common exponents by Lemma~\ref{sg:global-degree}.
Theorem~\ref{sc:finite-relative-construction} constructs the
relative successors, and Theorem~\ref{sc:ordinary-interface}
attaches them at the ordinary root. Its outer cofactor degree is
\[
 b_i=\sum_j k_j-k_i\le M-k_i=K_i,
\]
so the cleared products have the required surplus.
We obtain a finite correspondence $\pi':Y\to V$, a holomorphic
map $F$, and a compatible family of cones, with
\[
                         F^{-1}(0)=\pi'^{-1}(0).
\]
Their normalized source limits hold for every sufficiently long
complete Taylor preparation realizing the fixed coefficients.

In either case put $\pi=G\circ\pi'$. Shrink the original base
$U$ so that $G^{-1}(U)\subset V$, and restrict $Y$ accordingly.
The composite is finite and surjective and every retained
component dominates $U$. Since $G^{-1}(0)=\{0\}$, its zero fiber
is still $F^{-1}(0)$. Lemma~\ref{sp:energy-power-bound}, applied
to this composite map, gives
\[
 \|F(y)\|^D\ge c_0\|\pi(y)\|^\ell
\]
for some integer $\ell$.

Choose an integer $N>\ell$ with $2N$ beyond all determining
orders of the covered construction. Make the single actual
normal change on the original base
\[
 r_N(z,w)=r(z,w+h_N(z)),\qquad h_N=j_Nh.
\]
Set
\[
 a_N(z)=r_N(z,0),\qquad A_N=j_Na_N,\qquad T_N=a_N-A_N.
\]
Then $A_N=j_N\widehat A$ and $T_N=O(\|z\|^{N+1})$.
The quadratic homogeneity of $G$ gives
\[
 j_{2N}(h\circ G)=h_N\circ G,\qquad
 j_{2N}(a_N\circ G)=A_N\circ G.
\]
Thus $A_N\circ G$ is a complete tangential Taylor
polynomial upstairs, with all intervening terms retained.
The normal coordinate change has not been chosen separately
on different sheets.

In either case we have $N_F\le4$ by the construction of the final
map (or $N_F=2$ in the case without exceptional lines).
Theorem~\ref{sg:relative-assembly} gives a homogeneous ambient
$B\in C^2(\C^{N_F})$ of degree $D$, with an
ambient homogeneous Levi bound and a strict homogeneous gap below every
function on the cone. Apply Lemma~\ref{sp:sequential-comparison} to
the correspondence $\pi'$ and the complete polynomial $A_N\circ G$,
using the normalized source limits already established. We obtain
\begin{equation}
 A_N\circ\pi-B(F)\ge c\|F\|^D
 \label{sp:final-comparison}
\end{equation}
on every sheet over a full neighborhood of zero.

Since $N>\ell$, one has $T_N\circ\pi=o(\|F\|^D)$.
Adding this remainder to \eqref{sp:final-comparison} and shrinking
gives
\[
 a_N\circ\pi-B(F)\ge\tfrac12c\|F\|^D.
\]
Finally, Lemma~\ref{sp:normal-remainder} in the original coordinates
after $h_N$ gives
\[
 r_N(z,w)=\Ree w+a_N(z)+R_N(z,w),\qquad
 R_N=O(|w|\|z\|+|w|^2).
\]
These are the required value gap and normal error. The zero-fiber
condition and ambient homogeneous Levi bound have already been established.
Restricting to one irreducible component of $Y$, with its reduced
structure, preserves every inequality. Its finite map still
surjects onto $U$, since the component dominates $U$. This gives
the source required in the statement.
\end{proof}

\section{Holomorphic support and finite descent}
\label{sa:foundation:section-support}

We have reduced the problem to a homogeneous function with strictly
positive Levi form away from the origin. We now use the construction
of Bedford and Forn{\ae}ss \cite[Theorem~4.1 and Lemma~4.3,
pp.~565--566]{BF78}, as extended in the homogeneous setting by Noell
\cite{Noell93}; see also \cite[Sections~4 and~6]{Noell08}.
The idea is to pass from a domain with a power of the normal variable
to the space of negative sectors on complex lines. Triviality of a
line bundle over this Stein space gives a nonvanishing homogeneous
holomorphic function. A suitable root, after descent, has positive
real part. We give the argument for the $C^2$ functions and enlarged
models needed here.

\begin{theorem}[Support on an enlarged homogeneous domain]
\label{sa:foundation:homogeneous-support}
Let \(q\ge1\), let \(D>2\) be even, and let
\(Q\in C^2(\C^q;\mathbb R)\) be homogeneous of degree \(D\). Suppose
\[
 \Lcal_Q(z;v)\ge\kappa\|z\|^{D-2}\|v\|^2,\qquad \kappa>0.
\]
For every sufficiently small \(\delta>0\), the domain
\[
 \Omega_\delta(Q)=
 \{(z,w):\Ree w+Q(z)<\delta(|w|+\|z\|^D)\}
\]
admits a holomorphic function \(h\) and constants \(c,C>0\),
\(N\in\mathbb N\), such that
\[
 c(|w|+\|z\|^D)^{1/N}
 \le\Ree h(z,w)\le|h(z,w)|
 \le C(|w|+\|z\|^D)^{1/N}.
\]
The function extends continuously by \(h(0)=0\) and holomorphically
to a neighborhood of each nonzero point of
\(\overline{\Omega_\delta(Q)}\). The inequalities hold on that closure.
\end{theorem}

\subsection{The space of negative sectors}

The sectors are points of a complex manifold over projective space.
The base of this manifold is a projective space of dimension $q$;
there is no reduction to a Riemann surface when $q>1$. An unramified
domain over a complex manifold
means a Hausdorff complex manifold with a locally
biholomorphic projection to the base; it need not be
a covering space.

\begin{lemma}[Steinness of the sector space]
\label{sa:foundation:sector-space}
Choose \(\epsilon>0\) sufficiently small that
\[
 Q_-(z)=Q(z)-\epsilon\|z\|^D
\]
has a positive homogeneous Levi bound, and put
\[
 T_-(z,\zeta)=\Ree\zeta^D+Q_-(z).
\]
Let \(\mathcal S\) consist of pairs \((L,I)\), where
\(L\in\mathbb P^q\) is a complex line through zero and \(I\) is a
connected component of \(\{T_-<0\}\cap L\). Then \(\mathcal S\) is
an unramified domain over \(\mathbb P^q\), every connected component
of \(\mathcal S\) is Stein, and the pullback of the tautological
line bundle to \(\mathcal S\) is holomorphically trivial.
\end{lemma}

\begin{proof}
The homogeneous Levi bound for \(Q_-\) makes its restriction to
every complex line \(z=\lambda a\), \(a\ne0\), strictly subharmonic
away from zero. Fix a unit vector \(v\) on a line in \(\C^{q+1}\)
and write
\[
                  T_-(re^{i\theta}v)=r^Dg_v(\theta).
\]
If the \(z\)-component of \(v\) is nonzero, then
\(g_v''+D^2g_v>0\). At a zero where \(g_v'=0\), one therefore
has \(g_v''>0\). Such a zero is a strict local minimum and cannot
be an endpoint of a negative interval. All endpoints are consequently
simple. Zeros cannot accumulate: an accumulation point would have
both value and first derivative zero, and its positive second
derivative would make it the only zero in a sufficiently small neighborhood. Integration around the circle gives
\(\int g_v>0\), so the whole punctured line cannot be a negative
component. If \(v\) is purely normal, \(g_v\) is a translate of a
nonzero multiple of \(\cos D\theta\); its negative intervals also
have simple endpoints. Thus every component \(I\) is a sector
bounded by two simple angular zeros.

The endpoints of a fixed sector vary \(C^2\) with the line by the
implicit function theorem in a projective chart. Continuing the
sector gives local charts for \(\mathcal S\), with holomorphic
transition maps given by the projective coordinates. Its projection
is therefore locally biholomorphic. The space is Hausdorff. Distinct
sectors on one line have separating positive angular intervals;
they cannot merge under small changes of the line, since a nonsimple
zero is a strict local minimum and is not a boundary point of a
negative interval. Sectors over distinct lines are separated in the
base. A countable base for the projective charts, together with
rational angular intervals, gives second countability.

To prove Steinness, we minimize a logarithmic defining function
over the angular interval of a sector. The minimization is a local
form of the minimum principle of Kiselman \cite[Section~2]{Kiselman78}.
In the present situation the minimum is unique and the Levi inequality
can be checked directly.

Choose a projective coordinate chart \(U\) and a nonzero holomorphic
representative \(e(\xi)\) of its lines. Write
\[
 T_-(e^{-i\tau}e(\xi))
       =e^{D\Imm\tau}g(\xi,\Ree\tau).
\]
On a negative angular interval the function
\[
 u(\xi,\tau)
 =-\log\bigl[-T_-(e^{-i\tau}e(\xi))\bigr]+D\Imm\tau
 =-\log[-g(\xi,\Ree\tau)]
\]
is \(C^2\) and plurisubharmonic: \(-\log(-s)\) is increasing and
convex for \(s<0\), and the added term is pluriharmonic. It is
independent of \(\Imm\tau\). The inequality
\(g_{\theta\theta}+D^2g\ge0\), including equality on a purely
normal line, gives
\[
 u_{\theta\theta}
   =-\frac{g_{\theta\theta}}g+\frac{g_\theta^2}{g^2}
   \ge D^2>0.
\]
Since \(u\) tends to \(+\infty\) at both endpoints, it has a unique
minimum on each interval. The \(C^1\) implicit function theorem
applied to \(u_\theta=0\) gives a \(C^1\) minimizing angle
\(a(\xi)\). Put
\[
 \phi(\xi,I)=u(\xi,a(\xi))
 =-\log\max_{\theta\in I}
       \bigl[-T_-(e^{-i\theta}e(\xi))\bigr].
\]
The identity \(\phi_j=u_j(\xi,a(\xi))\) shows that \(\phi\) is
\(C^2\). Differentiating it and \(u_\theta=0\) gives
\[
 \phi_{j\bar k}
   =u_{j\bar k}
     -\frac{u_{j\theta}u_{\theta\bar k}}{u_{\theta\theta}}.
\]
The Levi matrix of \(u\) has lower-right entry
\(u_{\theta\theta}/4\) and mixed entries \(u_{j\theta}/2\).
Its Schur complement is precisely the displayed matrix, which is
therefore nonnegative. Thus \(\phi\) is plurisubharmonic. Translating
an angular interval by \(2\pi\) does not change it, so it is defined
on all sector sheets over \(U\).

Normalize this minimum by the Euclidean norm of the representative.
The intrinsic function
\[
 \Phi(L,I)
   =-\log\max_{\substack{v\in I\\ \|v\|=1}}[-T_-(v)]
\]
has the local expression
\[
                         \Phi=\phi+D\log\|e(\xi)\|.
\]
If \(e'=\alpha e\), with \(\alpha\) holomorphic and nonzero, then
\(\phi'=\phi-D\log|\alpha|\); hence the local expressions agree.
Moreover,
\[
 i\partial\bar\partial\Phi
   =i\partial\bar\partial\phi
     +\frac D2\,i\partial\bar\partial\log\|e\|^2>0.
\]
The second term is a positive multiple of the Fubini--Study form,
pulled back by the locally biholomorphic projection. Thus \(\Phi\)
is a global \(C^2\) strictly plurisubharmonic function.

It is an exhaustion. It is bounded below because \(T_-\) is bounded
on the unit sphere. Given a sequence with \(\Phi(L_j,I_j)\le A\),
choose its maximizing unit vectors \(v_j\). A subsequence converges
to a unit vector \(v\), and
\[
                         T_-(v)\le-e^{-A}<0.
\]
The limit lies in the interior of a negative sector. The local
continuation of that sector then gives convergence of
\((L_j,I_j)\) in \(\mathcal S\). Every sublevel is therefore
compact. The characterization by a strictly plurisubharmonic
exhaustion proves that each component is Stein. One may first
apply Richberg regularization to obtain a smooth strictly
plurisubharmonic exhaustion between \(\Phi\) and \(\Phi+1\);
see \cite[Chapter~I, Theorem~5.21, pp.~43--44, and
Section~6.C, p.~51]{Demailly12}.

Let \(E_{\mathcal S}\) be the pulled-back tautological line bundle.
The unique maximizing unit vector is locally
\[
              v_*(L,I)=e^{-ia(\xi)}e(\xi)/\|e(\xi)\|.
\]
Uniqueness makes this independent of the representative, and its
\(C^1\) dependence gives a nowhere-zero continuous section of
\(E_{\mathcal S}\). The bundle is therefore topologically trivial.
Cartan's theorem~B \cite[Exp.~19, Section~5,
pp.~19-14--19-15]{Cartan52B} and the exponential sequence give,
componentwise,
\[
 H^1(\mathcal S,\Ocal^*)\simeq H^2(\mathcal S,\mathbb Z).
\]
Thus \(E_{\mathcal S}\) is holomorphically trivial. Equivalently,
there is a holomorphic function \(G\) on \(E_{\mathcal S}\), linear
on each fiber, whose zero set is exactly the zero section.
\end{proof}

\subsection{Enlargement and descent of the support}

The fiber-linear function obtained above has no zero on a negative
sector. We use compactness on a smaller family of sectors to control
both its size and its argument, and then descend through the power
map in the normal variable.

\begin{proof}[Proof of
Theorem~\ref{sa:foundation:homogeneous-support}]
Retain the notation of
Lemma~\ref{sa:foundation:sector-space}, and set
\[
 T(z,\zeta)=\Ree\zeta^D+Q(z).
\]
The compact set
\[
 K=\{(z,\zeta):T(z,\zeta)\leq0,\ 
                         \|(z,\zeta)\|=1\}
\]
has a continuous lift \(\widetilde K\) to the unit
circle bundle of \(E_{\mathcal S}\).
If \(z\ne0\), then
\[
 T_-(z,\zeta)=T(z,\zeta)-\epsilon\|z\|^D<0,
\]
so the point determines a unique sector.
At a purely normal point with
\(\Ree\zeta^D<0\), use the same rule.
At a purely normal point with
\(\Ree\zeta^D=0\), choose the unique
negative sector adjacent to that
endpoint.  The endpoint is a simple
zero of the cosine.  In a fixed
small angular neighborhood it
continues as one simple endpoint,
with exactly one negative side.
All nearby points of \(K\) for
which \(z\ne0\) have \(T_-<0\)
and lie on that side.  This
proves continuity of the lift
also at these normal boundary
points.

The blowdown
\[
 b:E_{\mathcal S}\setminus\{\text{zero section}\}
       \longrightarrow\C^{q+1}\setminus\{0\}
\]
is locally biholomorphic and injective on
\(\widetilde K\).  It is injective on a
neighborhood of \(\widetilde K\) in the
unit circle bundle.  Indeed, otherwise
two distinct points with the same
image could be chosen in arbitrarily
small neighborhoods of
\(\widetilde K\).  Compactness gives
limiting points in \(\widetilde K\).
Injectivity on that set makes the
two limits equal, contradicting
local injectivity near the limit.
Take all positive real dilates of
a sufficiently small such
neighborhood.  Blowdown remains
injective, because equality of
images forces equality of their
Euclidean norms, and hence
reduces to injectivity on the
unit circle bundle.

We obtain an open cone
\(V\subset\C^{q+1}\setminus\{0\}\)
containing \(\{T\leq0\}\setminus\{0\}\),
on which the fiber-linear function
\(G\) descends to a nonvanishing
holomorphic function \(g\).
Choose the lifted spherical
neighborhood with compact closure
inside the region of injectivity.
Compactness and the
nonvanishing of \(G\) give,
after one further shrinking,
\[
 g(tz,t\zeta)=t\,g(z,\zeta)\quad(t>0),
 \qquad
 c_1\|(z,\zeta)\|\leq|g(z,\zeta)|
       \leq C_1\|(z,\zeta)\|.
\]
The compactness of the ordinary
unit sphere now provides
\(0<\delta_0<1\) for which this
cone contains
\[
 C_{\delta_0}
  =\{(z,\zeta):
        T(z,\zeta)
           <\delta_0(|\zeta|^D+\|z\|^D)\}.
\]
For if no such \(\delta_0\)
existed, unit vectors outside
the neighborhood would have a
limit with \(T\leq0\), contrary
to its containment.  This
gives an enlargement in the
normal direction, including
near the purely normal
boundary points.

The cone \(C_{\delta_0}\)
is invariant under
\(\zeta\mapsto\omega\zeta\),
\(\omega^D=1\).  Define
\[
 \widehat f(z,\zeta)
    =\prod_{\omega^D=1}g(z,\omega\zeta).
\]
It is invariant and
nonvanishing.  It descends
under \(w=\zeta^D\) to a
nonvanishing holomorphic
function \(f\) on
\(\Omega_{\delta_0}(Q)\).
This descent also holds at
the branch locus:
in a power series in
\(\zeta\), invariance
removes every exponent
not divisible by \(D\).
The estimates for \(g\)
and equivalence of
homogeneous norms give
\[
 c_2(|w|+\|z\|^D)
      \leq|f(z,w)|
      \leq C_2(|w|+\|z\|^D),
 \qquad
 f(tz,t^Dw)=t^D f(z,w).
\]

Write \(w=x+iy\).  Since
\(\delta_0<1\), for each
fixed \(y\) the function
\[
 x\longmapsto
       x-\delta_0\sqrt{x^2+y^2}
\]
is strictly increasing
from \(-\infty\) to
\(+\infty\).
Its inverse varies
continuously with
the other variables.
Consequently
\(\Omega_{\delta_0}(Q)\)
is the region below
a continuous graph
\(x=\beta(z,y)\), and
is homeomorphic to
\(\C^q\times\R\times(-\infty,0)\).
It is contractible.
The function \(f\)
therefore has a
holomorphic logarithm
\(\ell\).
Its homogeneity gives
\[
 \ell(tz,t^Dw)
     =\ell(z,w)+D\log t
       \qquad(t>0).
\]
Indeed, the difference
of the two sides is
an integral multiple
of \(2\pi i\),
continuous in \(t\)
and zero at \(t=1\).

Fix \(0<\delta<\delta_0\).
The weighted unit link
\[
 \{(z,w):|w|+\|z\|^D=1,\
             \Ree w+Q(z)\leq\delta\}
\]
is a compact subset of
\(\Omega_{\delta_0}(Q)\).
Hence \(\Imm\ell\) is
bounded on it.
The scaling identity
shows that the same
bound holds on
\(\cl{\Omega_\delta(Q)}
       \setminus\{0\}\).
Choose \(N\in\N\)
sufficiently large
that
\(|\Imm\ell|/N<\pi/4\)
there, and put
\[
 h=\exp(\ell/N).
\]
Then \(\Ree h\geq|h|/\sqrt2\),
and the bounds for
\(f\) give all the
asserted estimates.
The upper bound
implies continuity
at zero with
\(h(0)=0\).
Every nonzero point
of the smaller
closed domain lies
inside the larger
domain, where \(h\)
is holomorphic.
\end{proof}

\subsection{Finite trace, H\"older continuity and globalization}

The right half-plane is convex. Thus taking the normalized trace of
functions with positive real part preserves the support inequality.
This simple observation is the reason for using a finite correspondence
in Theorem~\ref{sp:finite-comparison}. To obtain H\"older continuity,
we use the strict comparison not only on the boundary but also on
an explicitly enlarged source neighborhood. The last step is the
classical cutoff and $\bar\partial$ argument for passing from local
to global peaking.

\begin{proposition}[Finite descent and globalization]
\label{sp:finite-support-descent}
\label{sp:globalization}
Let \(U\subset\C^2\) be a neighborhood of zero and
\(\pi:Y\to U\) a finite surjective holomorphic map from a reduced
pure two-dimensional complex space, every component of which dominates
\(U\). Let \(F:Y\to\C^{N_F}\) be holomorphic, with
\[
 F^{-1}(0)=\pi^{-1}(0).
\]
Suppose \(B\in C^2(\C^{N_F})\) is homogeneous of an even degree \(D>2\) and
\[
 \Lcal_B(Z;v)\ge\beta\|Z\|^{D-2}\|v\|^2,\qquad\beta>0.
\]
Let a smooth defining germ be
\[
 r(z,w)=\Ree w+a(z)+R(z,w),\qquad R=o(|w|).
\]
If, uniformly on every sheet near zero,
\[
 a\circ\pi-B(F)\ge c\|F\|^D,\qquad c>0,
\]
then its local domain admits a holomorphic function \(h\), with
\(h(0)=0\) and \(\Ree h>0\) on the punctured local closure, which
belongs to \(C^{0,\alpha}\) on that local closure for some
\(\alpha\in(0,1)\). It extends holomorphically through the nearby
boundary away from zero. In particular \(1/(1+h)\) is a local peak
of the same H\"older class.

More generally, any local positive-real-part support of class
\(C^{0,\alpha}\), extending holomorphically through the punctured
nearby boundary, at a boundary point \(p\) of a bounded smooth
pseudoconvex domain \(\Omega\subset\C^n\), gives a peak at \(p\)
in \(A^\alpha(\Omega)\).
\end{proposition}

\begin{proof}
Theorem~\ref{sa:foundation:homogeneous-support}, applied to \(B\),
gives a holomorphic support \(H\) on an enlarged target
\[
 \mathcal V_\delta=
 \{(Z,w):\Ree w+B(Z)<\delta(|w|+\|Z\|^D)\}.
\]
Write $x=(z,w)$ and set
\[
 S(y,w)=|w|+\|F(y)\|^D,\qquad \pi(y)=z.
\]
By Lemma~\ref{sp:energy-power-bound} there are positive integers
$k,l$ for which \eqref{sp:coordinate-power-bounds} holds. Put
\[
 M=kD,\qquad s=\min\{1,D/l\},\qquad \gamma=s/N,
\]
where $N$ is the integer in
Theorem~\ref{sa:foundation:homogeneous-support}. For $x$ sufficiently
near zero, uniformly on its full fiber, we have
\begin{equation}
 c_0\|x\|^M\le S(y,w)\le C_0\|x\|^s.
 \label{sp:source-size-two-sided}
\end{equation}
Indeed, $S\ge |w|+c'\|z\|^{kD}$ and
$S\le |w|+C'\|z\|^{D/l}$; since $M\ge1$ and $0<s\le1$, these
imply the two bounds in a sufficiently small unit ball.

\smallskip\noindent\emph{Quantitative extension of the finite trace.}
Shrink the source so that $|R(z,w)|\le\eta|w|$ for some
$0<\eta<\delta$. Using the strict comparison, for every $y$ over $z$,
\begin{align*}
 \delta S(y,w)-\Ree w-B(F(y))
 &=\delta S(y,w)-r(z,w)+a(z)-B(F(y))+R(z,w)\\
 &\ge (\delta-\eta)|w|+(\delta+c)\|F(y)\|^D-r(z,w)\\
 &\ge c_1\|x\|^M-r(x),
\end{align*}
where $c_1=c_0\min\{\delta-\eta,\delta+c\}>0$. Fix a small radius
$\epsilon>0$ for which these estimates hold, with its tangential
projection contained in the base of the finite correspondence. Set
\begin{equation}
 E=\{x:0<\|x\|<\epsilon,\ r(x)<(c_1/2)\|x\|^M\}.
 \label{sp:holder-extension-domain}
\end{equation}
At every point of $E$, all points of the finite fiber satisfy
$(F(y),w)\in\mathcal V_\delta$. In particular $E$ contains the
punctured local closed domain inside this ball. The support estimates
on the enlarged target and \eqref{sp:source-size-two-sided} give
\begin{equation}
 c_2\|x\|^{M/N}\le \Ree H(F(y),w)
 \le |H(F(y),w)|\le C_2\|x\|^\gamma
 \qquad(x\in E),
 \label{sp:holder-sheet-estimates}
\end{equation}
with constants independent of the sheet.

We take the normalized trace on $E$. After shrinking to a connected
base neighborhood, $\Pi=\pi\times\mathrm{id}$ is finite with every
component dominating the base. Off a proper analytic subset of that
base it is an unramified covering of fixed degree $q$. On the
complement of this subset in $E$, define
\[
 h(z,w)=\frac1q\sum_{\pi(y)=z}H(F(y),w).
\]
The sum is invariant under permutations of the inverse branches and
is holomorphic there. By \eqref{sp:holder-sheet-estimates} it is locally
bounded on $E$. The removable singularity theorem on the smooth base
extends it uniquely to a holomorphic function on $E$. The same estimates,
now for $h$, hold throughout $E$ by continuity from the complement of
the branch set:
\begin{equation}
 c_2\|x\|^{M/N}\le\Ree h(x)\le |h(x)|\le C_2\|x\|^\gamma.
 \label{sp:holder-trace-estimates}
\end{equation}
In particular $h(0)=0$ defines a continuous extension to the origin
along the closed domain. The positive real part is strict at every
other point of the local closure, and the function already extends
holomorphically through these points by construction of $E$.

\smallskip\noindent\emph{A two-point H\"older estimate.}
Choose the radius $\epsilon$ smaller if needed so that $r$ is Lipschitz
on the ball of that radius, with Lipschitz constant $L_r$. There is
$\kappa>0$ such that for every $x$ in the local closed domain with
$0<\|x\|<\epsilon/2$,
\begin{equation}
 \mathbb B(x,2\kappa\|x\|^M)\subset E.
 \label{sp:holder-extension-balls}
\end{equation}
In fact, choose $\kappa$ so small that $2\kappa(\epsilon/2)^{M-1}<1/2$
and $2L_r\kappa<(c_1/2)2^{-M}$. For any $\xi$ in the indicated ball,
we then have $\|x\|/2<\|\xi\|<3\|x\|/2<\epsilon$ and
\[
 r(\xi)\le r(x)+L_r\|\xi-x\|
 \le 2L_r\kappa\|x\|^M<(c_1/2)\|\xi\|^M.
\]
This is precisely the inclusion in \eqref{sp:holder-extension-domain}.
By \eqref{sp:holder-trace-estimates}, the modulus of $h$ on the larger
ball in \eqref{sp:holder-extension-balls} is bounded by $C_3\|x\|^\gamma$.
The Cauchy estimates, applied on complex lines in these balls, imply
\begin{equation}
 \sup_{\xi\in\mathbb B(x,\kappa\|x\|^M)}\|dh(\xi)\|
 \le C_4\|x\|^{\gamma-M}.
 \label{sp:holder-cauchy}
\end{equation}

Let $x,x'$ be any two points in the closed domain inside the ball of
radius $\epsilon/2$. Put $\rho=\max\{\|x\|,\|x'\|\}$ and
$d=\|x-x'\|$, and assume without loss of generality that $\rho=\|x\|$.
The case $d=0$ is trivial, so assume $d>0$. If $d\ge\kappa\rho^M$,
\eqref{sp:holder-trace-estimates} (including the assigned value at zero)
gives
\[
 |h(x)-h(x')|\le 2C_2\rho^\gamma
 \le 2C_2\kappa^{-\gamma/M}d^{\gamma/M}.
\]
If $d<\kappa\rho^M$, the segment from $x$ to $x'$ lies in the smaller
ball of \eqref{sp:holder-cauchy}, whether or not the segment lies in the
original closed domain. Integrating the derivative of the extended
function along it, and using $0<\gamma/M<1$, gives
\begin{align*}
 |h(x)-h(x')|&\le C_4\rho^{\gamma-M}d\\
 &\le C_4\rho^{\gamma-M}d^{\gamma/M}
                (\kappa\rho^M)^{1-\gamma/M}
 = C_4\kappa^{1-\gamma/M}d^{\gamma/M}.
\end{align*}
Thus $h$ is H\"older continuous on the whole local closed domain with
exponent
\begin{equation}
 \alpha=\frac{\gamma}{M}=\frac{\min\{1,D/l\}}{NkD}>0.
 \label{sp:holder-exponent}
\end{equation}
Since $\Ree h\ge0$ on this set, the map $h\mapsto 1/(1+h)$ preserves
the H\"older estimate (its difference quotient is bounded in modulus
by one). This proves the asserted local peak. Returning to the original
holomorphic coordinates preserves the exponent, since the coordinate
map and its inverse are Lipschitz on smaller neighborhoods.

\smallskip\noindent\emph{Globalization.}
For the global assertion, let \(h\) be such a local support at \(p\).
Choose a real smooth cutoff \(0\le\chi\le1\), supported in its
coordinate neighborhood and equal to one near \(p\). The form
\[
 \varphi=\frac{\bar\partial\chi}{h},
\]
extended by zero, is smooth and \(\bar\partial\)-closed on
\(\overline\Omega\). Indeed, its numerator is supported away from
\(p\), where \(h\) is nonzero and holomorphic through the boundary.
By Kohn \cite[Theorem~(1.4), p.~274]{Kohn73}, on a bounded
pseudoconvex domain in $\C^n$ with smooth boundary, a smooth
$\bar\partial$-closed $(0,1)$-form on the closure has a solution of
any prescribed finite regularity on the closure; see also
\cite{Kohn73Sem}. Our form $\varphi$ satisfies the compatibility
condition $\bar\partial\varphi=0$, so we may choose a solution
$u\in C^1(\overline\Omega)$ of $\bar\partial u=\varphi$.
Only this fixed amount of boundary regularity is needed. In
particular we use no assertion about global regularity of the
unweighted $\bar\partial$-Neumann operator, and no finite-type
assumption at the other boundary points.

Choose \(C>1+\|\Ree u\|_\infty\), and set
\[
 G=\frac{\chi}{h}-u+C,\qquad F_p=\frac{G}{1+G}.
\]
Interpret \(\chi/h\) as zero off its support. Then \(G\) is
holomorphic and \(\Ree G>1\), because \(\Ree(1/h)>0\) wherever it
is used. Hence \(|F_p|<1\) on
\(\overline\Omega\setminus\{p\}\), and \(F_p\) is continuous there.
Near $p$, where $\chi=1$, the formula can be written as
\begin{equation}
 F_p=1-\frac{h}{1+(1+C-u)h}.
 \label{sp:global-holder-formula}
\end{equation}
Here $h$ is H\"older continuous of exponent $\alpha$ and $u$ is of
class $C^1$ on the closure, hence locally Lipschitz there (use a smooth
boundary chart). The denominator tends to one at $p$ and is bounded
away from zero on a sufficiently small closed neighborhood of $p$
relative to $\overline\Omega$. Products and quotients by a function
bounded away from zero preserve the H\"older class. Therefore
\eqref{sp:global-holder-formula}, with the value $F_p(p)=1$, gives a
H\"older estimate of exponent $\alpha$ near $p$. Away from $p$, the
function is $C^1$ up to the boundary, and in particular locally
Lipschitz on the closure. Cover the compact set $\overline\Omega$
by finitely many relative neighborhoods with H\"older estimates and
use a Lebesgue number for this cover. Pairs of points closer than
that number lie in one of these neighborhoods; for pairs farther
apart the boundedness of $F_p$ gives the same estimate with a larger
constant. Thus $F_p\in A^\alpha(\Omega)$, with the required peak
properties. This is the regularity-preserving globalization described
in \cite[Remark~2.4(1)]{Noell08}; the preceding calculation verifies
it for the support constructed here.
\end{proof}

\begin{samepage}
\begin{proof}[Proof of Theorems~\ref{thm:peak-C3} and \ref{sp:local-peak}]
Apply Theorem~\ref{sp:finite-comparison} in local coordinates at $p$.
Proposition~\ref{sp:finite-support-descent} gives a holomorphic
function $h$ of class $C^{0,\alpha}$ on the local closed domain,
with $h(p)=0$ and $\Ree h>0$ on its punctured part. It extends
holomorphically through the nearby boundary away from $p$. Thus
$1/(1+h)$ proves Theorem~\ref{sp:local-peak}. The regularity-preserving
globalization assertion of the same proposition proves
Theorem~\ref{thm:peak-C3}, with the exponent in
\eqref{sp:holder-exponent}.
\end{proof}
\end{samepage}

\section{Counterexamples in dimensions \texorpdfstring{$n\geq4$}{n >= 4}}\label{ce:sec:domains}

We turn to the negative result. At strictly pseudoconvex boundary
points both invariant metrics have the familiar normal growth of
order $1/\delta$ (Graham \cite{Graham75}). Catlin \cite{Cat89}
obtained quantitative estimates for the invariant metrics on
finite-type domains in $\C^2$; for estimates of the Carath\'eodory
distance when the Levi form has corank at most one, see Herbort
\cite{Herbort13}. Our examples separate the two distances at
finite-type points with three complex tangential variables.

We shall arrange that the inward normal has finite length for the
infinitesimal Carath\'eodory metric. This is a condition on every
holomorphic map to the disc, not a condition on one particular peak
function. The construction uses three base variables and an arbitrary
positive number of fiber variables. It suffices to prove the analytic
estimate in dimension four; holomorphic retractions then give the
same obstruction in all higher dimensions.

\subsection{The defining polynomial}

Write a point of $\C^n$, $n\ge4$, as $(z,w)$, where
\[
 z=(z_1,z_2,z_3)\in\C^3,\qquad
 w=(w_1,\ldots,w_{n-3})\in\C^{n-3}.
\]
In dimension four we regard $w$ as a scalar. The norm $\|\cdot\|$ is Euclidean.

The polynomial in the base variables is independent of $n$. Put
\[
 \begin{aligned}
 A(z)&=z_1^2-z_2^2,\\
 B(z)&=(|z_1|^2-|z_2|^2)(|z_1|^2-|z_3|^2),\\
 C(z)&=z_1^4-z_3^4 .
 \end{aligned}
\]
For $\eta,t\in\C$ set
\[
 \Phi_\eta(t)=|t|^2\bigl(9(\Ree(\eta t))^2-(\Imm(\eta t))^2\bigr).
\]
Fix $\lambda=10^{-50}$. Suppressing the argument $z$ on the right, define
\begin{equation}\label{ce:eq:P}
 \begin{aligned}
 P_0(z)&=\|z\|^2\bigl[(|z_2 A|^2+\|z\|^{10})^2+|z_3 C|^2\bigr],\\
 P(z)&=P_0(z)+(|A|^2-B)\Phi_A(z_2)+B\Phi_A(z_2+\lambda z_1A).
 \end{aligned}
\end{equation}
Both quartics in \eqref{ce:eq:P} have the same parameter $A(z)$.
The term $P_0$ supplies a positive part of the Levi form and controls
the behavior at infinity. The polynomial $\Phi_1$ is subharmonic but takes negative
values on the imaginary axis. The factor $B$ makes it possible to
replace its argument near one of the common zero lines of $z_2A$
and $z_3C$, while leaving the other lines fixed. The displacement
is of higher order than the linear equations of the lines.
We define
\begin{equation}\label{ce:eq:domains}
 R_n(z,w)=\|w\|^2+P(z)-1,\qquad
              \Omega_n=\{(z,w)\in\C^n:R_n(z,w)<0\}.
\end{equation}

We use local peak function in the sense of
Section~\ref{sp:descent-section}.

\begin{theorem}\label{ce:th:main}
For every $n\ge4$, the polynomial $R_n$ is plurisubharmonic on
$\C^n$ and has degree $22$. The Hartogs domain $\Omega_n$ is
bounded and pseudoconvex with nonsingular real algebraic boundary.
Its Kobayashi distance is complete and its Carath\'eodory distance
is incomplete.

The set of boundary points admitting no local peak function is
precisely the sphere
\[
 \Gamma_n=\{0\}\times\partial\mathbb B^{n-3}\simeq S^{2n-7}.
\]
The D'Angelo one-type equals $22$ on $\Gamma_n$. The boundary is
strictly pseudoconvex and of type $2$ at every other point.
\end{theorem}

\subsubsection{The fifteen lines}
The common zero set of $z_2A(z)$ and $z_3C(z)$ consists of the lines
\[
 L_{a,b}=\C(1,a,b),\qquad
 a\in S_2=\{0,\pm1\},\qquad b\in S_3=\{0,\pm1,\pm i\}.
\]
On $L_{0,0}$ we have $B=|A|^2$ and the displacement $\lambda z_1A$
equals $\lambda z_1^3$. On the other fourteen lines $B=0$. The displacement therefore singles out one of the fifteen lines.
This asymmetry will be used in the coefficient argument below. Put
$\chi_{0,0}=1$ and $\chi_{a,b}=0$ for all other pairs.
The factor $A$ in the displacement also controls the Levi form.
Along $z_2=\pm z_1$ the difference of the quartics in \eqref{ce:eq:P}
vanishes to order at least three. Multiplication by $B$ raises this
order to at least four.

\subsubsection{The estimate to be proved}
In $\Omega_4$ let $p_\delta=(0,1-\delta)$, so that $p_0=(0,1)$.
For every sufficiently small ball $U$ centered at $p_0$ we shall find
$K_0,\alpha,\delta_*>0$ such that every holomorphic
$f\colon\Omega_4\cap U\to\D$ satisfies
\begin{equation}\label{ce:eq:normal}
 \frac{|\partial_w f(p_\delta)|}{1-|f(p_\delta)|^2}
       \le K_0\delta^{-1+\alpha}\qquad(0<\delta<\delta_*).
\end{equation}
The right-hand side is integrable at zero. Integration gives a
Carath\'eodory Cauchy sequence tending to $p_0$. More locally, the
image under every holomorphic map to the disc of this normal segment
has finite Poincar\'e length, so it cannot tend to the unit circle.
In particular there is no local peak at $p_0$.
In Subsection~\ref{ce:sec:retract} we transfer both conclusions to every
point of $\Gamma_n$ by holomorphic retractions.

\subsection{The Levi estimate}\label{ce:sec:levi}

To prove plurisubharmonicity it is not enough to treat the displacement
as a uniformly small perturbation: the unperturbed Levi form has
small eigenvalues near the distinguished lines. We estimate the
perturbation in terms of the same quantities that control the positive
part of the Levi form. This gives a uniform estimate also at those
lines.

With the convention of Section~\ref{sp:descent-section}, $\Lcal_T(z;X)$ is the
coefficient of $\tau\bar\tau$ in the second-order expansion of
$T(z+\tau X)$. For a holomorphic map $H$ we write $D_X H(z)=dH(z)[X]$.
The identity $|\eta|^2\Phi_\eta(t)=\Phi_1(\eta t)$ gives two
decompositions of $P$. For either $\chi=0$ or $\chi=1$ we have
\begin{equation}\label{ce:eq:split}
 \begin{aligned}
 P&=P_0+\Phi_1(z_2A+\chi\lambda z_1A^2)+E_\chi,\\
 E_\chi&=(B-\chi|A|^2)\bigl(\Phi_A(z_2+\lambda z_1A)-\Phi_A(z_2)\bigr).
 \end{aligned}
\end{equation}
Near $L_{a,b}$ we will take $\chi=\chi_{a,b}$, since $B-\chi|A|^2$
then vanishes on this line. The estimate for the first two terms in
\eqref{ce:eq:split} will be uniform in $\chi$.

\begin{proposition}\label{ce:prop:levi}
For all $z,X\in\C^3$ we have
$\Lcal_P(z;X)\ge\|z\|^{20}\|X\|^2$.
\end{proposition}

\begin{proof}
We may assume $\|X\|=1$ and $z\ne0$. Write $z=r\xi$ with
$r=\|z\|_\infty$ and $\|\xi\|_\infty=1$.
Every term in the expansion of $P_0$ is a squared norm of a
holomorphic map. In particular, $\Lcal_{P_0}(z;X)\ge11\|z\|^{20}$
by the term $\|z\|^{22}$. Since $\Delta\Phi_1(x+iy)=124x^2+4y^2$,
we also have
\[
 \Lcal_{\Phi_1\circ H}(z;X)\ge |H(z)|^2|D_X H(z)|^2
\]
for every scalar holomorphic $H$.

The terms of $E_\chi$ have degrees $14,16,18,20$. The sum of the
moduli of their coefficients in $z,\bar z$ is at most
$8\cdot36(3^4-1)\lambda<10^5\lambda$. Indeed,
\[
 \Phi_\eta(t)=4|\eta|^2|t|^4+5\Ree(\eta^2t^3\bar t),
\]
and the coefficient sums of $A$ and $B-\chi|A|^2$ are at most $2$ and $8$,
respectively. In the difference in \eqref{ce:eq:split} at least one of
the four factors $z_2,\bar z_2$ is replaced by the displacement
or its conjugate. For $r\ge1$ it follows that
$|\Lcal_{E_0}(z;X)|\le20^2\cdot10^5\lambda r^{18}$, which proves
the assertion in this range.

\smallskip
\noindent\emph{The positive terms for $0<r\le1$.}
At the normalized point $\xi$ put
\[
 \begin{aligned}
 M_2&=|\xi_2 A(\xi)|, & D_2&=|D_X(z_2 A)(\xi)|,\\
 M_3&=|\xi_3 C(\xi)|, & D_3&=|D_X(z_3 C)(\xi)|.
 \end{aligned}
\]
Let $M=\max\{M_2,M_3,r^2\}$.
Fix either value of $\chi$ and put
$N^2=r^{-12}\Lcal_{P-E_\chi}(z;X)$, $N\ge0$. We show that
\begin{equation}\label{ce:eq:energy}
 M(M+D_2+D_3)\le100N .
\end{equation}
Choose $i$ with $|\xi_i|=1$. In $P_0$ retain the squared norms of
$z(z_2 A)^2$, $z_i^6 z_2 A$ and $z(z_3 C)$, together with $\|z\|^{22}$.
The second squared norm occurs in $2\|z\|^{12}|z_2 A|^2$.
Differentiating at $r\xi$, dividing the norms of the derivatives
by $r^6$ and using $\|\xi\|\le2$, we obtain
\begin{equation}\label{ce:eq:basic}
 \begin{aligned}
 M_2^2&\le N+4M_2D_2, &
 r^2D_2&\le N+6r^2M_2,\\
 \|\xi_3 C(\xi)X+\xi D_X(z_3 C)(\xi)\|&\le rN, &
 r^4&\le N .
 \end{aligned}
\end{equation}
The two terms $z_2 A$ and $z_1 A^2$ are homogeneous of degrees
three and five. Applying the Levi estimate for $\Phi_1$ at $r\xi$
and dividing by $r^5$ after taking square roots gives
\[
 \bigl|\xi_2 A(\xi)+\chi\lambda r^2\xi_1 A(\xi)^2\bigr|\,
 \bigl|D_X(z_2 A+\chi\lambda r^2 z_1 A^2)(\xi)\bigr|\le rN .
\]
Here $|\xi_1 A(\xi)^2|\le4$ and $\|d(z_1 A^2)(\xi)\|\le20$.
Thus \eqref{ce:eq:basic} gives
\[
 M_2D_2\le N+4\lambda r^2D_2+20\lambda r^2(M_2+4\lambda r^2)
          \le 2N+130\lambda M^2 .
\]
Apply $d(z_3 C)(\xi)$ and $d(z_2 A)(\xi)$ to the vector in \eqref{ce:eq:basic}.
Their norms are at most $9$ and $5$, respectively, so Euler's
identity yields
\[
 6M_3D_3\le9N,\qquad M_3D_2\le5N+3M_2D_3 .
\]
Moreover $M_3^2\le M_3N+2M_3D_3\le5N$ and $D_3\le N+M_3$.
Hence $M^2\le9N+520\lambda M^2$, giving $M^2\le10N$.
As $M\le2$, we obtain $MD_3\le12N$ and
$MD_2=\max\{M_2D_2,M_3D_2,r^2D_2\}\le61N$.
This proves \eqref{ce:eq:energy}.

\smallskip
\noindent\emph{Choice of the line.}
On $y=y(\tau)=\xi+\tau X$ we use the weighted coefficient norm
\[
 \|T\|_h=\sum_{j,k}|c_{jk}|h^{j+k},\qquad
 T(\tau)=\sum_{j,k}c_{jk}\tau^j\bar\tau^k,\qquad
 h=\frac{M}{M+D_2+D_3}.
\]
This norm is submultiplicative and $\|y_j\|_h\le2$.
We can choose $a\in S_2$, $b\in S_3$ such that
\begin{equation}\label{ce:eq:factors}
 \|y_2-a y_1\|_h\le10^7 M,\qquad
 \|y_3-b y_1\|_h\le10^7 M .
\end{equation}
Indeed, if $|\xi_1|<1/2$ then $M\ge3/4$. Otherwise use
\[
 y_2 A(y)=-\prod_{a\in S_2}(y_2-a y_1),\qquad
 y_3 C(y)=-\prod_{b\in S_3}(y_3-b y_1).
\]
For $j=2,3$ write the corresponding product, including its sign,
as $\ell Q$, choosing a linear factor $\ell$ of smallest modulus at $\xi$.
Distinct roots in $S_j$ are at least one unit apart, so the remaining
factors have modulus at least $1/4$ at $\xi$. Their product, up to
sign, satisfies $|Q(\xi)|\ge1/256$ and $\|dQ(\xi)\|\le64$.
It follows that $|\ell(\xi)|\le256M$. Since $hD_j\le M$, we obtain
$h|D_X\ell(\xi)|\le256(M+64\cdot256M)$, proving \eqref{ce:eq:factors}.

\smallskip
\noindent\emph{The error term.}
Take $\chi=\chi_{a,b}$ for the pair just chosen. Then
\begin{equation}\label{ce:eq:small}
 \|B(y)-\chi|A(y)|^2\|_h\le10^{10}M,\qquad
 \|A(y)\|_h\|y_2\|_h\le2\cdot10^8 M .
\end{equation}
For the first bound use the vanishing of $B-\chi|A|^2$ on $L_{a,b}$
and replace $y_2,y_3$ and their conjugates one factor at a time in
each monomial.
The resulting constant is at most $8\cdot4\cdot2^3\cdot10^7$.
For the second bound use $A(y)=(y_1-y_2)(y_1+y_2)$ and
\eqref{ce:eq:factors}.

Replacing the four factors $t,\bar t$ one at a time gives
\begin{equation}\label{ce:eq:quartic}
 \|\Phi_\eta(t+s)-\Phi_\eta(t)\|_h
 \le36\|\eta\|_h^2\|s\|_h(\|t\|_h+\|s\|_h)^3 .
\end{equation}
This holds for polynomials in $\tau,\bar\tau$ and in particular
for constants. In $E_\chi(ry)$ factor out $r^{12}$ and apply
\eqref{ce:eq:quartic} with $\eta=A(y)$, $t=y_2$ and
$s=\lambda r^2y_1A(y)$. Since $\|A(y)\|_h\le8$,
\begin{align*}
 \|E_\chi(ry)\|_h
 &\le72\lambda r^{14}\|B(y)-\chi|A(y)|^2\|_h
      \bigl(\|A(y)\|_h\|y_2\|_h+128\lambda r^2\bigr)^3\\
 &\le10^{38}\lambda r^{14}M^4
\end{align*}
by \eqref{ce:eq:small}. The coefficient of $\tau\bar\tau$ in
$E_\chi(ry)$ equals $r^2\Lcal_{E_\chi}(z;X)$. Hence \eqref{ce:eq:energy}
gives
\[
 |\Lcal_{E_\chi}(z;X)|
 \le10^{38}\lambda r^{12}M^2(M+D_2+D_3)^2
 \le10^{42}\lambda r^{12}N^2 .
\]
Since $10^{42}\lambda=10^{-8}$ and $r^{12}N^2\ge11\|z\|^{20}$,
the desired estimate follows.
\end{proof}

\subsection{Boundary geometry and the distinguished curves}\label{ce:sec:geometry}

\subsubsection{Regularity and pseudoconvexity}
The highest homogeneous term of $P$ is $\|z\|^{22}$. Write
$\mathcal R P(z)=\left.\frac{d}{dt}P(tz)\right|_{t=1}$ for the
real radial derivative. The terms of degree $12$ drop out of
$(\mathcal R-12)P$. All higher degree terms of $P_0$ are nonnegative,
so \eqref{ce:eq:split} with $\chi=0$ and the coefficient bound for $E_0$
in the proof of Proposition~\ref{ce:prop:levi} give
\[
 (\mathcal R-12)P(z)\ge10\|z\|^{22}-10^6\lambda\max\{1,\|z\|^{20}\}.
\]
On $\{P=1\}$ this gives
\[
 \mathcal R P\ge 12+10\|z\|^{22}
       -10^{-44}\max\{1,\|z\|^{20}\}>0.
\]
For $\|z\|\le1$ the final inequality is immediate, and for
$\|z\|\ge1$ it follows from $\|z\|^{20}\le\|z\|^{22}$.
Since $P(0)=0$ and $P$ is coercive, every positive real ray crosses
this level. At every crossing its radial derivative is positive;
there cannot be a second crossing, since the first crossing is
from below to above and any return to the level would require a
crossing with nonpositive derivative. Hence each ray crosses the
level exactly once. Hence $\{P<1\}$
is bounded and star-shaped. Over this set the fibers of $\Omega_n$ are balls
centered at zero with uniformly bounded radii $\sqrt{1-P(z)}$.
Thus $\Omega_n$ is bounded, and contracting the fibers to their
centers shows that it is connected.

On $\{R_n=0\}$ the differential of $R_n$ is nonzero, by the
$w$ derivative for $w\ne0$ and the radial derivative for $w=0$.
Hence $\partial\Omega_n=\{R_n=0\}$ is nonsingular and real algebraic.
By Proposition~\ref{ce:prop:levi},
\begin{equation}\label{ce:eq:levin}
 \Lcal_{R_n}((z,w);(X,Y))\ge \|z\|^{20}\|X\|^2+\|Y\|^2 .
\end{equation}
In particular $-\log(-R_n)$ is a plurisubharmonic exhaustion of
$\Omega_n$. The Levi form is positive definite for $z\ne0$.
On $\Gamma_n$ the directions $(X,0)$ are complex tangent and the
Levi form vanishes on them, since $P$ vanishes to order $12$ at zero.

\subsubsection{Type and local peak functions}
Suppose $p=(0,\omega)\in\Gamma_n$ and $\gamma(t)=(z(t),w(t))$.
Put $\nu_z=\ord_0 z$ and $\nu_w=\ord_0(w-\omega)$, with
order $+\infty$ for an identically zero germ. Since $\gamma$ is
nonconstant at least one of these orders is finite. In the following
lower bound omit an identically zero term and use the minimum over
the remaining finite orders. By \eqref{ce:eq:levin},
\[
 \partial_t\partial_{\bar t}(R_n\circ\gamma)
 \ge \|z(t)\|^{20}\|z'(t)\|^2+\|w'(t)\|^2
 \ge c|t|^{\min\{22\nu_z,2\nu_w\}-2}
\]
for small $t$ and some $c>0$. Hence $\ord_0(R_n\circ\gamma)$ is at
most $\min\{22\nu_z,2\nu_w\}$. Division by $\min\{\nu_z,\nu_w\}$
gives the upper bound $22$. Equality is attained on a complex line, since
\[
 R_n((t,t,0),\omega)=2^{11}|t|^{22}.
\]
If $p\in\partial\Omega_n\setminus\Gamma_n$, the positive definite
Levi form gives the same argument with upper bound $2$. Any complex
tangent line gives equality. To exhibit a peak function, let
$T_p$ be the holomorphic polynomial of degree at most two with
$T_p(0)=0$ in the Taylor expansion
\[
 R_n(p+V)=2\Ree T_p(V)+\Lcal_{R_n}(p;V)+O(\|V\|^3).
\]
For $p+V\in\overline{\Omega_n}$ near $p$ this gives
$\Ree T_p(V)\le-c_p\|V\|^2$ with $c_p>0$. Thus
$p+V\mapsto\exp T_p(V)$ peaks locally at $p$.

\subsubsection{Curves in the base}

The polynomial is small near the fifteen distinguished lines, after
one of them is displaced by a term of order three. The following
estimate makes this assertion quantitative and will allow us to use
Cauchy's inequalities on discs whose rescaled radii tend to infinity.

For $(a,b)\in S_2\times S_3$ perturb $L_{a,b}$ by setting
\begin{equation}\label{ce:eq:curvedef}
 \gamma_{a,b}(\zeta,s)=\zeta(1,a+s-\chi_{a,b}\lambda\zeta^2,b).
\end{equation}
We show that for some $K>0$ and all sufficiently small $\zeta,s\in\C$,
\begin{equation}\label{ce:eq:curves}
 |P(\gamma_{a,b}(\zeta,s))|
 \le K\bigl(|\zeta|^{12}|s|^4+|\zeta|^{22}\bigr).
\end{equation}
Write $\chi=\chi_{a,b}$, $x=a+s-\chi\lambda\zeta^2$ and
$T=|s|+|\zeta|^2$. At $z=\zeta(1,x,b)$ we have
\[
 z_3 C=\zeta^5 b(1-b^4)=0,\qquad
 z_2 A=\zeta^3 x(1-x^2)=O(|\zeta|^3T).
\]
Hence $P_0=O(|\zeta|^{14}T^4)$. If $\chi=0$, then $x=a+s$ and
$\Phi_1(z_2 A)=O(|\zeta|^{12}|s|^4)$. If $\chi=1$, then
\[
 z_2 A+\lambda z_1 A^2=\zeta^3(1-x^2)(s-\lambda\zeta^2 x^2),
 \qquad |\zeta|^2|x|^2\le K T^3 .
\]
Thus $\Phi_1(z_2 A+\lambda z_1 A^2)=O(|\zeta|^{12}(|s|^4+T^{12}))$.

Finally $B-\chi|A|^2=O(|\zeta|^4T)$ by vanishing on $L_{a,b}$.
Since $|z_1||A|^2=O(|\zeta|^5)$, applying \eqref{ce:eq:quartic}
to the difference in \eqref{ce:eq:split} gives
\[
 |E_\chi|\le36\lambda \bigl|B-\chi|A|^2\bigr|\,|z_1|
 \bigl(|z_2 A|+\lambda |z_1||A|^2\bigr)^3
 =O(|\zeta|^{14}T^4).
\]
Using $T^4\le8(|s|^4+|\zeta|^8)$ and
$T^{12}\le2^{11}(|s|^{12}+|\zeta|^{24})$ proves \eqref{ce:eq:curves}.

\subsection{A coefficient estimate in dimension four}\label{ce:sec:coeff}

The first part of the analytic argument concerns Taylor coefficients
in the three base variables. Bounds near the distinguished lines give
bounds on restrictions of the homogeneous Taylor polynomials. To
recover a coefficient in the second coordinate, we combine these
restrictions by one-variable residue formulas. The displacement of
one line supplies the additional relation when the degree is divisible
by three.

\subsubsection{The two scales}
Throughout this subsection and the next, $f\colon\Omega_4\cap U\to\D$
is as in \eqref{ce:eq:normal}. Constants denoted by $K$ are uniform in
$f$ and may increase from line to line. For $\delta>0$ and $r>0$
write
\[
 \Delta_\delta(r)=\{w\in\C:|w-(1-\delta)|<r\delta\}.
\]
We use $\eps$ for the scale in $z$ and $\delta=\eps^{12}$ for the
depth along the normal. Take $\eps>0$ small and fix
$w\in\Delta_\delta(1/4)$. Then $|w|\le1-3\delta/4$ and
$|w|^2-1\le-\delta$.

Define the degree $m$ homogeneous polynomials $H_m$ by expanding
at $t=0$,
\[
 f(\eps t z,w)=\sum_{m\ge0} t^m H_m(z).
\]
We suppress the dependence of $H_m$ on $\eps,w$. For
$(a,b)\in S_2\times S_3$ put
\[
 c_{m,j}(a,b)=[s^j]H_m(1,a+s,b),
 \qquad 0\le j\le m,
\]
where $[s^j]$ denotes coefficient extraction. Set $c_{m,j}=0$
for $j>m$. Since $P(z)=O(\|z\|^{12})$, the functions
$f(\eps t(1,a+s,b),w)$ are defined on a fixed small bidisc in
$(t,s)$. Thus $|c_{m,j}(a,b)|\le K^{m+1}$ by Cauchy's inequalities.

\subsubsection{Estimates along the curves}
Put $\beta=2/9$ and $T_\eps=\eps^{-2\beta}$. By \eqref{ce:eq:curves},
\[
 (t,s)\longmapsto f\bigl(\gamma_{a,b}(\eps t,s),w\bigr)
\]
is defined and bounded by one on $|t|<T_\eps$, $|s|<cT_\eps^{-3}$, for a
fixed sufficiently small $c>0$. Indeed,
\[
 |P(\gamma_{a,b}(\eps t,s))|
 \le K\delta\bigl(c^4+\eps^{22(1-2\beta)-12}\bigr),
 \qquad 22(1-2\beta)-12=2/9>0,
\]
and $\eps T_\eps\to0$. Substituting $s-\chi_{a,b}\lambda\eps^2t^2$
for $s$ in the expansion on the straight line and applying Cauchy's
inequalities to the coefficient of $t^m s^j$ gives
\begin{equation}\label{ce:eq:cauchy}
 \left|\sum_{\nu=0}^{\lfloor m/2\rfloor}
 (-\chi_{a,b}\lambda\eps^2)^\nu\binom{j+\nu}{\nu}
 c_{m-2\nu,j+\nu}(a,b)\right|
 \le c^{-j}\eps^{2\beta(m-3j)}.
\end{equation}
For $j\le m$ the terms with $\nu\ge1$ sum to $O(K^{m+1}\eps^2)$
and those with $\nu\ge2$ to $O(K^{m+1}\eps^4)$, by the fixed
bidisc estimate and $\binom{j+\nu}{\nu}\le2^{j+\nu}$.

Write $m=3k+\ell$ with $\ell\in\{0,1,2\}$. Since $6\beta<2$,
\eqref{ce:eq:cauchy} yields
\begin{equation}\label{ce:eq:low}
 |c_{m,j}(a,b)|\le K^{m+1}
 \begin{cases}
  \eps^{6\beta} & j<k,\\
  \eps^\beta & j=k,\quad \ell>0 .
 \end{cases}
\end{equation}

\subsubsection{The exceptional coefficient}
Let $e_2=(0,1,0)$. We denote the coefficient of $z_2^m$ in $H_m$
by $c_m$. Restricting $H_m$ and $z_2 A$ to $(1,x,0)$, we obtain
\[
 h_m(x)=H_m(1,x,0),\qquad
 c_m=[x^m]h_m(x)=H_m(e_2),\qquad
 g(x)=xA(1,x,0)=x-x^3 .
\]
The simple zeros of $g$ are precisely the elements of $S_2$.
When $m=3k$, $k\ge1$,
the estimate \eqref{ce:eq:low} stops just short of $j=k$.
We recover $c_{m,k}(0,0)$ from degree $m+2$ using the displacement
in \eqref{ce:eq:curvedef}.

Indeed, apply \eqref{ce:eq:cauchy} in degree $m+2$ with $j<k$.
Then $2\beta(m+2-3j)\ge10\beta=2+\beta$. Only at $(a,b)=(0,0)$
can the term $\nu=1$ be nonzero. For $j<k-1$ this term is
$O(K^{m+1}\eps^{2+6\beta})$ by \eqref{ce:eq:low}. Consequently
\begin{equation}\label{ce:eq:one}
 c_{m+2,j}(a,b)=
 \chi_{a,b}\mathbf 1_{\{j=k-1\}}\lambda k\eps^2 c_{m,k}(0,0)
 +O(K^{m+1}\eps^{2+\beta}).
\end{equation}
To separate the contribution of the line $L_{0,0}$, set
\[
 Q_m(x)=h_{m+2}(x)-\frac14\sum_{b^4=1}H_{m+2}(1,x,b).
\]
Only powers of $b$ with positive exponent divisible by four
contribute to this difference. Homogeneity gives $\deg Q_m\le m-2$.
By \eqref{ce:eq:one}, for $a\in S_2$ and $j<k$,
\begin{equation}\label{ce:eq:Q}
 [s^j]Q_m(a+s)=
 \mathbf 1_{\{a=0,\,j=k-1\}}\lambda k\eps^2 c_{m,k}(0,0)
 +O(K^{m+1}\eps^{2+\beta}).
\end{equation}

\begin{proposition}\label{ce:prop:coeff}
For every $m\ge1$ we have $|c_m|\le K^{m+1}\eps^\beta$.
\end{proposition}

\begin{proof}
The sum of the finite residues of a rational function equals the
coefficient of $x^{-1}$ in its expansion at infinity. At each
$a\in S_2$, the Taylor coefficients through order $k$ of
$((x-a)/g(x))^{k+1}$ are bounded by $K^{k+1}$ by Cauchy's
inequalities on fixed small circles. The same holds for the power
$k$. Thus the multipliers in the following residue formulas grow
at most exponentially in $m$.

If $m=3k+\ell$ with $\ell=1,2$, apply this observation to
\[
 \frac{x^{2-\ell}h_m(x)}{g(x)^{k+1}} .
\]
The coefficient of $x^{-1}$ at infinity is $(-1)^{k+1}c_m$.
Each finite residue involves only $c_{m,j}(a,0)$ with $j\le k$.
The assertion follows from \eqref{ce:eq:low}.

Now let $m=3k$, $k\ge1$. Applied to $h_m(x)/(xg(x)^k)$ the same
argument gives
\begin{equation}\label{ce:eq:recovery}
 (-1)^kc_m=c_{m,k}(0,0)+O(K^{m+1}\eps^{6\beta}).
\end{equation}
Indeed, only the residue at zero involves index $k$, and $g'(0)=1$.
Since $\deg Q_m\le3k-2$, the coefficient of $x^{-1}$ in $Q_m/g^k$
at infinity is zero. By \eqref{ce:eq:Q} the sum of the finite residues is
\[
 \lambda k\eps^2 c_{m,k}(0,0)+O(K^{m+1}\eps^{2+\beta}).
\]
Dividing by $\lambda k\eps^2$ and using \eqref{ce:eq:recovery} proves
the estimate, since $\lambda$ is fixed.
\end{proof}

\begin{corollary}\label{ce:cor:small}
For some $t_0>0$ we have
\[
 |f(\eps t e_2,w)-f(0,w)|\le K\eps^\beta
 \qquad (|t|\le t_0,\ w\in\Delta_\delta(1/4)).
\]
\end{corollary}
\begin{proof}
Since $P(\eps t e_2)=O(\eps^{12}|t|^{12})$ for bounded $t$, the
expansion converges on a fixed small disc. Sum the estimates for
$t^mc_m$ from Proposition~\ref{ce:prop:coeff} there with $Kt_0<1/2$.
\end{proof}

\subsection{The estimate along the normal}\label{ce:sec:normal}

The coefficient estimate says that a bounded holomorphic function
changes little when the base variable is moved a distance of order
$\epsilon$ along the imaginary second axis, at normal depth
$\epsilon^{12}$. At the displaced point the polynomial is negative,
so the disc in the normal variable extends beyond the original
tangent plane. The three-circles theorem transfers smallness of
the differences to a larger disc; a sum over dyadic scales then
controls the derivative on the normal itself.

Recall that $\delta=\eps^{12}$. Along $i e_2$ we have, for real $t$,
\[
 P(it e_2)=t^{12}\bigl(t^2(1+t^4)^2-1\bigr).
\]
Choose $t_*>0$ with $2t_*<t_0$ and fix $0<c_*<1$ so small that
$P(i\eps t_* e_2)\le-3c_*\delta$ for all sufficiently small $\eps$.
For these $\eps$ put
\[
 f_\eps(w)=f(i\eps t_* e_2,w),\qquad f_0(w)=f(0,w).
\]
The function $f_\eps$ is holomorphic and bounded by one on a
neighborhood of $\overline{\Delta_\delta(1+c_*)}$. Indeed, on this
closed disc we have $\Ree(w-1)\le c_*\delta$ and $|w-1|\le3\delta$.
Thus
\[
 |w|^2-1+P(i\eps t_*e_2)
 \le 2c_*\delta+9\delta^2-3c_*\delta<0.
\]
The discs $\Delta_\delta(1+c_*)$ increase with $\delta$ since they
are dilates about $1$ of a disc containing $1$.

Apply Corollary~\ref{ce:cor:small} at $t=it_*$ and $t=2it_*$. On
$\Delta_\delta(1/4)$ we obtain
\[
 |f_0-f_\eps|\le K\eps^\beta,\qquad
 |f_\eps-f_{2\eps}|\le K\eps^\beta .
\]
Cauchy's inequality applied to the first difference gives
\begin{equation}\label{ce:eq:first}
 |f_0'(1-\delta)-f_\eps'(1-\delta)|\le K\eps^{\beta-12}.
\end{equation}
The second difference is bounded by two on $\Delta_\delta(1+c_*)$.
Apply Hadamard's three-circles theorem with center $1-\delta$ and
radii $\delta/4,(1+c_*/2)\delta,(1+c_*)\delta$. The bounds on the
two extreme circles follow by continuity. The bound at the middle
radius is $K\eps^{\beta\theta}$, where
\[
 \theta=\frac{\log((1+c_*)/(1+c_*/2))}{\log(4(1+c_*))}\in(0,1).
\]
Cauchy's inequality on discs of radius $c_*\delta/4$ about the points
of the real interval $[1-\delta,1]$ yields
\begin{equation}\label{ce:eq:step}
 \sup_{w\in[1-\delta,1]}|f_\eps'(w)-f_{2\eps}'(w)|
 \le K\eps^{\beta\theta-12}.
\end{equation}

Fix $\eps_*>0$ small enough for these estimates. For
$0<\eps<\eps_*/2$ put $\eps_j=2^j\eps$, $\delta_j=\eps_j^{12}$
and stop at the first $J$ with $\eps_J\ge\eps_*/2$.
For each $j<J$ apply \eqref{ce:eq:step} at scale $\eps_j$ and at
the same point $1-\delta\in[1-\delta_j,1]$. The last derivative
$f_{\eps_J}'(1-\delta)$ is uniformly bounded by Cauchy's inequality
since $\eps_*/2\le\eps_J<\eps_*$. Telescoping and \eqref{ce:eq:first}
give
\[
 |\partial_w f(p_\delta)|=|f_0'(1-\delta)|
 \le K\left(1+\eps^{\beta-12}
      +\sum_{j=0}^{J-1}(2^j\eps)^{\beta\theta-12}\right)
 \le K'\eps^{\beta\theta-12}.
\]
Finally apply this estimate to $(f-f(p_\delta))/(1-\overline{f(p_\delta)}f)$.
The bound is uniform in $f$, so \eqref{ce:eq:normal} follows with
$K_0=K'$, $\alpha=\beta\theta/12$ and $\delta_*=(\eps_*/2)^{12}$.

\subsection{Holomorphic retractions and the two distances}\label{ce:sec:retract}

For each unit vector $\omega\in\C^{n-3}$ consider the maps
\begin{equation}\label{ce:eq:maps}
 \begin{aligned}
 \iota_\omega\colon\Omega_4&\longrightarrow\Omega_n,
 & (z,w)&\longmapsto(z,w\omega),\\
 \pi_\omega\colon\Omega_n&\longrightarrow\Omega_4,
 & (z,w)&\longmapsto(z,\langle w,\omega\rangle).
 \end{aligned}
\end{equation}
The Hermitian product is linear in its first argument. The maps
are well defined by \eqref{ce:eq:domains} and the Cauchy--Schwarz
inequality. Denote the Carath\'eodory and Kobayashi distances by
$c$ and $k$, respectively. Since $\pi_\omega\circ\iota_\omega=
\mathrm{id}_{\Omega_4}$, holomorphic contractivity gives
\begin{equation}\label{ce:eq:isometric}
 d_{\Omega_n}(\iota_\omega x,\iota_\omega y)=d_{\Omega_4}(x,y)
 \qquad (x,y\in\Omega_4,\ d=c\ \text{or}\ k).
\end{equation}

\subsubsection{Carath\'eodory incompleteness and failure of peaking}
The map $\iota_\omega$ takes $p_\delta$ to $(0,(1-\delta)\omega)$.
Integrating \eqref{ce:eq:normal} along the normal gives
\begin{equation}\label{ce:eq:integral}
 \rho_{\D}(f(p_s),f(p_t))
 \le \int_s^t K_0\delta^{-1+\alpha}\,d\delta
 =\frac{K_0}{\alpha}(t^\alpha-s^\alpha)
 \qquad(0<s<t<\delta_*),
\end{equation}
where $\rho_{\D}$ is the Poincar\'e distance with length element
$|dw|/(1-|w|^2)$.

Taking the supremum over holomorphic $f\colon\Omega_4\to\D$ and using
\eqref{ce:eq:isometric} gives the same bound for
$c_{\Omega_n}(\iota_\omega p_s,\iota_\omega p_t)$.
If $s_j\downarrow0$ and $s_1<\delta_*$, the sequence $\iota_\omega p_{s_j}$ is
Carath\'eodory Cauchy and tends to $(0,\omega)$ in the Euclidean
topology. Scaled coordinate functions show that any Carath\'eodory
limit would have to be this boundary point.

By \eqref{ce:eq:integral} and completeness of $\rho_{\D}$, every
holomorphic $f\colon\Omega_4\cap U\to\D$ has a normal limit in the
open disc at $p_0$. A local peak function at $(0,\omega)$ would
restrict under $\iota_\omega$ to a function with normal limit $1$,
a contradiction. Together with the local construction in
Subsection~\ref{ce:sec:geometry}, this proves the assertion about $\Gamma_n$.
In fact, a nonconstant function holomorphic on $\Omega_n$
and continuous on $\overline{\Omega_n}$ cannot attain its maximum
modulus on $\Gamma_n$. Division by its norm and restriction to the same slice
would give a unimodular limit.

\subsubsection{Kobayashi completeness}
For general results on Kobayashi completeness of finite-type and
real-analytic pseudoconvex domains see \cite{Ed}. In the present
examples there is a more direct argument which does not use a type
estimate. Plurisubharmonicity bounds the circular means of the depth
of an analytic disc; polynomial approximation then controls its
first Fourier coefficient. We prove the resulting completeness
criterion in a form independent of boundary regularity.

\begin{proposition}\label{ce:prop:polynomial-complete}
Let $r$ be a real plurisubharmonic polynomial on $\C^n$. If $\Omega$
is a bounded connected component of $\{r<0\}$, then the Kobayashi
distance of $\Omega$ is complete.
\end{proposition}
\begin{proof}
Let $d$ be the degree of $r$, let $f\in\Ocal(\D,\Omega)$, and put
$z=f(0)$ and $\delta=-r(z)>0$. Since $r\circ f$ is negative and
subharmonic, the submean inequality gives
\begin{equation}\label{ce:eq:polynomial-mean}
 \frac{1}{2\pi}\int_0^{2\pi}
          |r(f(se^{i\theta}))|\,d\theta\le\delta,
 \qquad 0\le s<1.
\end{equation}
Write $f(\zeta)=\sum_{j=0}^\infty a_j\zeta^j$ and let
$f_N(\zeta)=\sum_{j=0}^N a_j\zeta^j$. Boundedness of $\Omega$
and the Cauchy inequalities imply, with a constant independent of
$f$ and $N$,
\[
 \sup_{|\zeta|\le1/2}\|f(\zeta)-f_N(\zeta)\|\le C2^{-N}.
\]
All $f_N$ and $f$ on this disc take values in one fixed ball in
$\C^n$. Applying the mean-value inequality to the polynomial $r$
on that ball, we obtain
\[
 \sup_{|\zeta|\le1/2}|r(f(\zeta))-r(f_N(\zeta))|\le C'2^{-N}.
\]
Choose the smallest positive integer $N$ such that $C'2^{-N}\le\delta$.
Since $-r$ is bounded on $\Omega$, we can choose a fixed $A>0$ with
$\log(A/\delta)\ge1$ throughout $\Omega$, and a constant $C''$ such
that $N\le C''\log(A/\delta)$.

Consider the first angular Fourier coefficient
\[
 p_N(s)=\frac{1}{2\pi}\int_0^{2\pi}
              r(f_N(se^{i\theta}))e^{-i\theta}\,d\theta.
\]
This is a complex-valued polynomial in the real variable $s$ of
degree at most $dN$. By \eqref{ce:eq:polynomial-mean} and the
uniform estimate for the difference of the two compositions,
$|p_N(s)|\le2\delta$ for $0\le s\le1/2$. Replacing $s$ by $-s$
is equivalent to replacing $\theta$ by $\theta+\pi$, so the same
bound holds for $-1/2\le s\le1/2$. The classical Bernstein
inequality for polynomials on a real interval \cite{BE95} gives the
required linear dependence on the degree. We include an elementary
proof of the slightly weaker bound sufficient here. Let $p$ have
degree at most $m\ge1$, and let $M_p=\max_{[-1/2,1/2]}|p|$. The
function $q(\zeta)=p((\zeta+\zeta^{-1})/4)$ is a Laurent polynomial,
and $P(\zeta)=\zeta^m q(\zeta)$ is a polynomial of degree at most
$2m$, bounded by $M_p$ on the unit circle. The maximum principle,
first for $P$ and then for the reversed polynomial
$\zeta^{2m}P(1/\zeta)$, gives
\[
 |q(\zeta)|\le M_p\max\{|\zeta|^m,|\zeta|^{-m}\}\quad(\zeta\ne0).
\]
On $|\zeta-i|\le 1/(2m)$ the maximum on the right is at most
$2$, since $(1+1/(2m))^m\le e^{1/2}$ and
$(1-1/(2m))^m\ge1/2$. Cauchy's estimate at $i$ gives
$|q'(i)|\le4mM_p$. As $q'(i)=p'(0)/2$, we obtain
$|p'(0)|\le8mM_p$. Applying this with $p=p_N$ and $m=dN$ yields
\[
 |p_N'(0)|\le16dN\delta.
\]
The precise numerical constant is immaterial for completeness. Since
$N\ge1$, differentiation of the first Fourier coefficient at zero
gives
\[
 p_N'(0)=\partial r(z)[a_1]=\partial r(z)[f'(0)].
\]
Indeed the antiholomorphic linear term integrates to zero against
$e^{-i\theta}$, and the holomorphic one has exactly the displayed
coefficient. Consequently, with $C_0$ independent of $f$ and $z$,
\[
 |\partial r(z)[f'(0)]|\le C_0\delta\log(A/\delta).
\]
By the definition of the Kobayashi--Royden metric this gives, for
every $z\in\Omega$ and $X\in\C^n$,
\begin{equation}\label{ce:eq:polynomial-kappa}
 \kappa_\Omega(z;X)\ge
  c\frac{|\partial r(z)[X]|}{(-r(z))\log(A/(-r(z)))}
\end{equation}
with a fixed $c>0$.

Set $\Psi(z)=\log\log(A/(-r(z)))$. As $r$ is real-valued,
\[
 |d\Psi(z)[X]|\le
  \frac{2|\partial r(z)[X]|}{(-r(z))\log(A/(-r(z)))}
  \le (2/c)\kappa_\Omega(z;X).
\]
By infinitesimal holomorphic contractivity, integration along a
Poincar\'e geodesic in $\D$ gives
$|\Psi(f(\zeta))-\Psi(f(\eta))|\le (2/c)\rho_{\D}(\zeta,\eta)$.
Taking sums along chains of holomorphic discs and then their infimum
shows that
\[
 |\Psi(z)-\Psi(w)|\le (2/c)k_\Omega(z,w),\qquad z,w\in\Omega.
\]
Every point of $\partial\Omega$ has $r=0$: if $r<0$ there, a small
ball in the open sublevel set meeting $\Omega$ would lie in its
connected component. Hence $\Psi(z)\to+\infty$ as $z$ tends to
$\partial\Omega$. A Kobayashi-Cauchy sequence has bounded $\Psi$,
and by boundedness has a Euclidean convergent subsequence. The limit
cannot be on the boundary. On a small ball about an interior limit,
the Kobayashi distance of $\Omega$ is bounded above by that of the
ball, so this subsequence converges also in the Kobayashi distance.
The Cauchy property gives convergence of the original sequence.
\end{proof}

Applying Proposition~\ref{ce:prop:polynomial-complete} to the
polynomial $R_n$ proves the Kobayashi completeness of $\Omega_n$.
This completes the proof of Theorem~\ref{ce:th:main}. It remains to
establish the assertion about proper mappings in
Theorem~\ref{thm:counterexample}.

\subsection{Obstructions to proper holomorphic mappings}\label{ce:sec:proper}

We first record the metric argument independently of the construction.
For a complex manifold $X$ the Carath\'eodory pseudodistance is defined
by the same supremum over $\Ocal(X,\D)$ as for domains. When we speak of
Carath\'eodory completeness of a manifold below, we assume that this is a
distance inducing the manifold topology and that it is complete.

\begin{proposition}\label{ce:prop:proper}
Let $D\subset\C^n$ be a bounded domain and let $F:D\to Y$ be a proper
holomorphic map to a complex manifold $Y$.
\begin{enumerate}
\item If $Y$ is Carath\'eodory complete, then $D$ is Carath\'eodory complete.
\item If the closed balls of finite radius for the Carath\'eodory distance
of $Y$ are compact in $Y$, then $D$ is Carath\'eodory finitely compact.
\end{enumerate}
\end{proposition}
\begin{proof}
Holomorphic contractivity gives
\begin{equation}\label{ce:eq:proper-contractivity}
 c_Y(F(x),F(y))\le c_D(x,y),\qquad x,y\in D.
\end{equation}
Let $(x_j)$ be a $c_D$-Cauchy sequence. Under the first hypothesis,
$(F(x_j))$ converges in $Y$ to some point $b$. The set consisting of
$b$ and the points $F(x_j)$ is compact in $Y$. By properness its
inverse image is compact in $D$. Hence a subsequence of $(x_j)$
converges to some $a\in D$. The Carath\'eodory distance of a bounded
domain induces its Euclidean topology: suitably scaled coordinate
functions give one direction, and comparison with the Poincar\'e
or Kobayashi distance on a small ball gives the other. The subsequence
therefore converges in $c_D$, and the Cauchy property gives convergence
of the whole sequence.

Under the second hypothesis fix $a\in D$ and $R<\infty$. The closed
$c_D$-ball of radius $R$ about $a$ is, by
\eqref{ce:eq:proper-contractivity}, contained in
\[
 F^{-1}\bigl(\{y\in Y:c_Y(F(a),y)\le R\}\bigr).
\]
The latter set is compact by properness. The closed $c_D$-ball is
closed in $D$ and consequently compact. This proves the second
assertion.
\end{proof}

In particular, every bounded convex domain is an admissible target
in both assertions. Indeed, if $G\subset\C^N$ is bounded and convex
and $b\in\partial G$, a real supporting hyperplane at $b$ yields a
complex linear functional $\ell$ with
\[
 \Ree\ell(y-b)<0\quad(y\in G).
\]
Thus $\ell(\cdot-b)$ maps $G$ holomorphically to the left half-plane
$H$. For fixed $a\in G$ and $y_j\to b$, contractivity gives
\[
 c_G(a,y_j)\ge c_H(\ell(a-b),\ell(y_j-b))\longrightarrow+\infty.
\]
Here $c_H$ is the Poincar\'e distance of $H$, and $\ell(y_j-b)\to0\in\partial H$.
Boundedness of $G$ now gives Carath\'eodory finite compactness. More
generally, every $\C$-convex domain containing no complex affine line
is biholomorphic to a bounded domain and is Carath\'eodory finitely
compact, by Nikolov, Pflug and Zwonek
\cite[Proposition~3]{NPZ08}. This includes unbounded convex domains
containing no complex affine line. Notice that finite compactness
cannot in general be replaced by completeness when drawing the
second conclusion of Proposition~\ref{ce:prop:proper}; the two notions
are distinct even for bounded domains in $\C^2$ (see \cite{Ed26Car}).

\begin{corollary}\label{ce:cor:proper}
For every $n\ge4$ the domain $\Omega_n$ in \eqref{ce:eq:domains}
admits no proper holomorphic map into any Carath\'eodory complete
complex manifold (in the sense specified above). In particular,
it admits no proper holomorphic map into a ball, a polydisc, a bounded
convex domain, or more generally a $\C$-convex domain without complex
affine lines, in any finite dimension.
\end{corollary}
\begin{proof}
Theorem~\ref{ce:th:main} gives Carath\'eodory incompleteness of
$\Omega_n$, and Proposition~\ref{ce:prop:proper} applies. The assertions
about the indicated classes of targets follow from their finite
compactness. This proves the remaining assertion of
Theorem~\ref{thm:counterexample}.
\end{proof}

The estimate used to prove Carath\'eodory incompleteness actually gives
a local obstruction along the whole sphere $\Gamma_n$.

\begin{corollary}\label{ce:cor:local-proper}
Fix $p=(0,\omega)\in\Gamma_n$, and set
$x_\delta=(0,(1-\delta)\omega)$. Let $V$ be a neighborhood of $p$ and
let $D_V$ be the connected component of $\Omega_n\cap V$ containing
$x_\delta$ for all sufficiently small $\delta>0$. If $Y$ is a
Carath\'eodory complete complex manifold, every holomorphic map
$F:D_V\to Y$ has a limit in $Y$ along $x_\delta$ as $\delta\downarrow0$.
In particular, $F$ cannot be proper, or even send the inward normal
to a curve leaving every compact subset of $Y$.
\end{corollary}
\begin{proof}
Choose a sufficiently small ball $U$ about $p_0=(0,1)$ in $\C^4$ so
that the component of $\Omega_4\cap U$ containing the inward normal
maps into $D_V$ under $\iota_\omega$ in \eqref{ce:eq:maps}.
For each $g\in\Ocal(Y,\D)$ apply \eqref{ce:eq:integral} to
$g\circ F\circ\iota_\omega$. If necessary, extend this function by a
constant on the other components of $\Omega_4\cap U$. The constants
$K_0,\alpha,\delta_*$ in that estimate are independent of $g$. Taking
the supremum over $g$ gives
\[
 c_Y(F(x_s),F(x_t))\le\frac{K_0}{\alpha}(t^\alpha-s^\alpha),
 \qquad 0<s<t<\delta_*.
\]
The images therefore converge in the complete Carath\'eodory distance,
and hence in $Y$. But $x_\delta\to p\notin D_V$. For any sequence
$\delta_j\downarrow0$ the images and their limit form a compact
subset of $Y$ whose inverse image contains the sequence
$(x_{\delta_j})$ without a convergent subsequence in $D_V$. This is
incompatible with properness.
\end{proof}

Thus the obstruction to mapping into convex domains in this example
is present even locally at a boundary point of finite type. Neither
a global topological obstruction nor an analytic disc in the boundary
is needed for this argument.

\subsection{Plurisubharmonic peaking and Bergman completeness}
\label{ce:sec:pluri}

The quantitative Levi estimate gives more than hyperconvexity of
$\Omega_n$. It allows a direct construction of a family of global
plurisubharmonic peak functions, without using a general theorem on
finite-type boundaries.

\begin{proposition}\label{ce:prop:psh-peaks}
For every $p\in\partial\Omega_n$ there is a real plurisubharmonic
polynomial $\psi_p$ on $\C^n$ such that $\psi_p(p)=0$ and
$\psi_p<0$ on $\overline{\Omega_n}\setminus\{p\}$.
In particular $\Omega_n$ is $B$-regular.
\end{proposition}
\begin{proof}
Write $x=(z,w)$ and set
\[
 Q_*(x)=\|z\|^{22}+\|w\|^2,\qquad
 L_p(x)=Q_*(x)-Q_*(p)-dQ_*(p)[x-p],
\]
where the differential is taken in the real variables. The function
$Q_*$ is strictly convex, so $L_p\ge0$, with equality precisely at
$p$. Its Levi form is independent of the subtracted real affine
function and satisfies
\[
 \Lcal_{L_p}(x;(X,Y))\le 121\|z\|^{20}\|X\|^2+\|Y\|^2.
\]
Indeed, the two eigenvalues of the Levi matrix of $\|z\|^{22}$ are
$11\|z\|^{20}$ on directions orthogonal to $z$ and
$121\|z\|^{20}$ on its radial complex direction; the matrix is zero
at $z=0$. Define
\[
 \psi_p(x)=R_n(x)-\tfrac1{242}L_p(x).
\]
The lower bound \eqref{ce:eq:levin} proves that $\psi_p$ is
plurisubharmonic on all of $\C^n$. Since $R_n\le0$ on
$\overline{\Omega_n}$ and $R_n(p)=0$, it has the required strict
peak property. The characterization of $B$-regularity by continuous
plurisubharmonic peak functions at every boundary point (Sibony;
see \cite[Section~7]{Noell08}) completes the proof.
\end{proof}

Thus the phenomenon discovered by Yu \cite{Yu97} occurs even with
finite D'Angelo type and with global plurisubharmonic polynomial peaks
at all boundary points.

\begin{corollary}\label{ce:cor:bergman}
The domains $\Omega_n$ are hyperconvex, Bergman exhaustive and Bergman
complete. They are also Kobayashi finitely compact, whereas neither
the Carath\'eodory distance nor its associated inner distance is complete.
\end{corollary}
\begin{proof}
The restriction of $R_n$ to $\Omega_n$ is a negative continuous
plurisubharmonic exhaustion: for each $a<0$, the set
$\{x\in\Omega_n:R_n(x)\leq a\}$ is relatively compact in $\Omega_n$.
Thus the Bergman kernel on the diagonal tends to infinity at the
boundary by Ohsawa's theorem \cite{Ohsawa93}; Bergman completeness
follows from B\l ocki--Pflug \cite{BP98} or Herbort \cite{Herbort99}.
The proof of Proposition~\ref{ce:prop:polynomial-complete} gives a
proper real exhaustion $\Psi$ bounded on every Kobayashi ball of
finite radius, so these closed balls are compact.

For the inner distance $c^i_{\Omega_n}$ associated to $c_{\Omega_n}$,
let $x_\delta=(0,(1-\delta)\omega)$ with $\|\omega\|=1$.
Applying \eqref{ce:eq:integral} and \eqref{ce:eq:isometric} to each
subinterval of a partition of $[s,t]$, and taking the supremum of
the sums, gives an upper bound for the $c_{\Omega_n}$-length of
this normal segment. Hence
\[
 c^i_{\Omega_n}(x_s,x_t)\le\frac{K_0}{\alpha}(t^\alpha-s^\alpha),
 \qquad 0<s<t<\delta_*.
\]
This is also the bound obtained by integrating the infinitesimal
Carath\'eodory--Reiffen metric. Since $c^i_{\Omega_n}\ge c_{\Omega_n}$,
scaled coordinate functions again preclude an interior limit of a
Cauchy sequence $x_{s_j}$ with $s_j\downarrow0$. This proves both
incompleteness assertions and the failure of Carath\'eodory finite
compactness.
\end{proof}

\subsection{Comparison of invariant metrics and the squeezing function}
\label{ce:sec:squeezing}

We use $\gamma_D$ for the Carath\'eodory--Reiffen metric and $\kappa_D$
for the Kobayashi--Royden metric, with the normalization of
Section~\ref{sec:introduction}. The former is the supremum of the
infinitesimal Poincar\'e metrics pulled back by maps to $\D$. Denote
by $s_D$ the squeezing function of a bounded domain $D\subset\C^n$:
\[
 s_D(x)=\sup_F\sup\{r>0:r\mathbb B^n\subset F(D)\},
\]
where $F$ ranges over the holomorphic embeddings $D\to\mathbb B^n$
with $F(x)=0$.

\begin{proposition}\label{ce:prop:squeezing}
There are constants $C,c,A,\alpha,\delta_*>0$ such that for every
$p=(0,\omega)\in\Gamma_n$, with $x_\delta=(0,(1-\delta)\omega)$ and
$\nu=(0,\omega)$, one has
\begin{align}
 \gamma_{\Omega_n}(x_\delta;\nu)&\le C\delta^{-1+\alpha},\label{ce:eq:gamma-n}\\
 \kappa_{\Omega_n}(x_\delta;\nu)&\ge\frac{c}{\delta\log(A/\delta)},\label{ce:eq:kappa-n}\\
 \frac{\gamma_{\Omega_n}(x_\delta;\nu)}{\kappa_{\Omega_n}(x_\delta;\nu)}
 &\le C\delta^\alpha\log(A/\delta),\label{ce:eq:ratio}\\
 s_{\Omega_n}(x_\delta)&\le C\delta^\alpha\log(A/\delta),\label{ce:eq:squeeze}
\end{align}
for $0<\delta<\delta_*$. The constants may be chosen independently
of $\omega$.
\end{proposition}
\begin{proof}
The first estimate is \eqref{ce:eq:normal} after composition with
$\iota_\omega$ and taking the supremum over maps to the disc.
For the second, apply \eqref{ce:eq:polynomial-kappa} with $r=R_n$.
We have
\[
 -R_n(x_\delta)=2\delta-\delta^2,\qquad
 |\partial R_n(x_\delta)[\nu]|=1-\delta.
\]
The asserted estimate follows after adjusting constants; division
then gives \eqref{ce:eq:ratio}. For any bounded domain $D$ and
nonzero vector $X$ one has
\[
 s_D(x)\kappa_D(x;X)\le\gamma_D(x;X).
\]
Indeed, for each embedding $F$ occurring in the definition of $s_D$,
write $v=dF(x)[X]$. Biholomorphic invariance and monotonicity under
inclusion give
\[
 \gamma_D(x;X)\ge\|v\|,\qquad
 \kappa_D(x;X)\le\|v\|/r,
\]
using the metrics of the balls at their centers. Take the supremum
over $r$ to obtain the inequality, and use \eqref{ce:eq:ratio}.
All constants in the first two estimates are independent of
$\omega$, by the same four-dimensional slice and the uniform
polynomial estimate, respectively.
\end{proof}

The quotient in \eqref{ce:eq:ratio} tends to zero and the squeezing
function tends to zero along every one of these normals. This gives
a quantitative version, in the real-algebraic finite-type category,
of the noncomparability in Problem~7.3.2 of \cite{BFGK95}. It also
complements \cite{FR18}, where the failure of a uniform positive lower
bound for squeezing at smooth finite-type points was established in
$\C^3$. The decay estimate here is for the full normal segment rather
than for a selected sequence approaching the boundary. We do not claim
an optimal rate or a solution of the general asymptotic problem for
the Kobayashi metric.

For the corresponding distances, for each fixed $a\in\Omega_n$ the
numbers $c_{\Omega_n}(a,x_\delta)$ remain bounded by
\eqref{ce:eq:integral}, whereas $k_{\Omega_n}(a,x_\delta)$ tends to
infinity by Proposition~\ref{ce:prop:polynomial-complete}. Thus the
distances themselves fail to be comparable as well.

\subsection{Weak peak points, local zero sets and Gleason parts}
\label{ce:sec:algebras}

The uniform normal estimate has a consequence for the dual of the
Banach algebra of bounded holomorphic functions. We give its local
form first; it also makes precise the distinction between strong
peaking and weak peaking in Siu's question.

\begin{proposition}\label{ce:prop:weak}
Let $p=(0,\omega)\in\Gamma_n$ and $x_\delta=(0,(1-\delta)\omega)$.
Let $V$ be a neighborhood of $p$ and $D_V$ the component of
$\Omega_n\cap V$ containing the terminal part of this normal.
There are $C,\alpha,\delta_*>0$ such that each $f\in H^\infty(D_V)$
has a limit $\Lambda_p^V(f)$ along $x_\delta$, and
\begin{equation}\label{ce:eq:dual-local}
 |f(x_\delta)-\Lambda_p^V(f)|\le C\|f\|_\infty\delta^\alpha
 \qquad(0<\delta<\delta_*).
\end{equation}
Moreover, if $f$ is nonconstant on $D_V$, then
$|\Lambda_p^V(f)|<\|f\|_\infty$. In particular no point of $\Gamma_n$
is a continuous local weak peak point, or a singleton local zero set
for continuous holomorphic functions.
\end{proposition}
\begin{proof}
Use the same small ball $U$ and the restriction by $\iota_\omega$
as in Corollary~\ref{ce:cor:local-proper}. If $f$ is nonconstant,
$f/\|f\|_\infty$ maps $D_V$ into $\D$ by the maximum modulus
principle. Its restriction to the slice therefore satisfies
\eqref{ce:eq:integral}, also when that restriction is constant.
The normalized values are Poincar\'e Cauchy and converge in $\D$,
which proves the strict inequality. Since Euclidean distance on
$\D$ is bounded above by the Poincar\'e distance, letting
$s\downarrow0$ in \eqref{ce:eq:integral} proves
\eqref{ce:eq:dual-local}; constant functions satisfy the estimate
as well.

A continuous weak peak would have unimodular limit after normalization,
contradicting the strict inequality. To exclude a local zero set,
suppose $h$ is holomorphic on the local domain, continuous on its
closure near $p$, and has zero set there equal to $\{p\}$. Shrink to
a simply connected one-sided coordinate neighborhood of the smooth
boundary point and multiply $h$ by a positive constant so that
$|h|<1$ there. A holomorphic logarithm $\varphi$ of $h$ exists on
this simply connected local domain. Then $-1/\varphi$ is holomorphic
with positive real part, and tends to zero along the normal because
$\Ree\varphi=\log|h|\to-\infty$. Its Cayley transform
$(1+1/\varphi)/(1-1/\varphi)$ is a map to $\D$ with normal limit $1$,
contradicting \eqref{ce:eq:integral} on a smaller slice. This is the
local logarithm argument underlying the local zero-set implication
in \cite[Section~7]{Noell08}; the global zero-set theorem is due to
Verdera \cite{Verdera84}.
\end{proof}

In dimensions at most three every smooth finite-type boundary point
has a strong holomorphic peak by the classical planar and
two-dimensional results and Theorem~\ref{thm:peak-C3}. Such a point
is a weak local peak point and a singleton local (indeed global) zero
set, using $1-f$ for a peak function $f$. Proposition~\ref{ce:prop:weak}
therefore gives the asserted dimension threshold for these two weaker
conditions, including the finite-type version of Siu's Question~7.7.

For the global algebra put $H^\infty(\Omega_n)=\Ocal(\Omega_n)\cap
L^\infty(\Omega_n)$ with its supremum norm. Its maximal ideal space
$M(H^\infty(\Omega_n))$ consists of its nonzero complex characters.
For $a\in\Omega_n$ let $e_a$ denote the evaluation at $a$.
Recall that two characters are in the same Gleason part if their
norm distance in the dual of the algebra is strictly less than two.
The coordinate functions give a natural map from the maximal ideal
space to $\C^n$; we say a character lies over its image under this map.

\begin{corollary}\label{ce:cor:gleason}
For every $p\in\Gamma_n$ the formula
\[
 \Lambda_p(f)=\lim_{\delta\downarrow0}f(x_\delta),\qquad
 f\in H^\infty(\Omega_n),
\]
defines a character over $p$, and
\begin{equation}\label{ce:eq:dual-global}
 \|e_{x_\delta}-\Lambda_p\|_{H^\infty(\Omega_n)^*}
 \le C\delta^\alpha.
\end{equation}
It is not an evaluation at an interior point, but it belongs to the
same Gleason part as every interior evaluation. The same statements
hold for its restriction to $A(\Omega_n)$, on which $\Lambda_p$ is
precisely evaluation at $p$.
\end{corollary}
\begin{proof}
Proposition~\ref{ce:prop:weak}, or its proof with $V=\C^n$, gives the
uniform estimate \eqref{ce:eq:dual-global}. Linearity,
multiplicativity and $\Lambda_p(1)=1$ follow by taking limits of the
corresponding identities for evaluations. On each coordinate function
its value is the corresponding coordinate of $p$, so it cannot be
an interior evaluation.

Fix $a\in\Omega_n$. There is an $M<\infty$ such that
$c_{\Omega_n}(a,x_\delta)\le M$ for small $\delta$, by the triangle
inequality and \eqref{ce:eq:integral}. Put $r=\tanh M<1$. For any
nonconstant $f$ of norm at most one, pass to the limit in the
pseudohyperbolic inequality to get
\[
 |\Lambda_p(f)-f(a)|\le r|1-\overline{f(a)}\Lambda_p(f)|\le 2r.
\]
The same inequality holds for constant $f$, so
$\|\Lambda_p-e_a\|\le2r<2$. In particular, if $f(a)=0$ and
$f\in\Ocal(\Omega_n,\D)$, then $|f(x_\delta)|\le r$ uniformly
for small $\delta$. Thus any sequence of normal points tending to
$p$ in this interval also directly violates the bounded-function
criterion for Carath\'eodory finite compactness in
\cite[Remark~3.6(a)]{JP22}. The assertion for $A(\Omega_n)$ follows
by restricting to that subalgebra and using continuity on the
closure. In particular its boundary evaluation at $p$ belongs to
the interior Gleason part. Distinct points of $\Gamma_n$ give distinct
characters, again by the coordinate functions.
\end{proof}

The estimates give explicit boundary characters in the norm closure
of the interior evaluations. This assertion concerns the existence
of such characters, not the classification of all characters in
these fibers or all Gleason parts of the two algebras. We make no
claim of priority for the general phenomenon on arbitrary domains.

\section*{Use of artificial intelligence}
In the preparation of this paper, the author used ChatGPT (OpenAI)
to explore mathematical ideas, to construct and analyze various model
domains, to develop and examine proof arguments, and to draft and edit
the manuscript. The author takes responsibility for the mathematical
content of the paper.

\end{document}